\documentclass[11pt,reqno]{amsart}

\usepackage{amsmath,amssymb,amsfonts,amsthm,mathtools}
\usepackage{enumitem}
\usepackage{booktabs}
\usepackage{microtype}
\usepackage[round]{natbib}
\usepackage{graphicx}
\usepackage{caption}
\usepackage{placeins}
\usepackage{hyperref}
\usepackage{xcolor}
\hypersetup{hidelinks}

\newtheorem{theorem}{Theorem}[section]
\newtheorem{corollary}[theorem]{Corollary}
\newtheorem{lemma}[theorem]{Lemma}
\newtheorem{proposition}[theorem]{Proposition}
\newtheorem{conjecture}[theorem]{Conjecture}
\theoremstyle{definition}
\newtheorem{assumption}[theorem]{Assumption}
\newtheorem{example}[theorem]{Example}
\theoremstyle{remark}
\newtheorem{remark}[theorem]{Remark}
\numberwithin{equation}{section}

\newcommand{\R}{\mathbb R}
\newcommand{\Pp}{\mathbb P}
\newcommand{\E}{\mathbb E}
\newcommand{\Var}{\operatorname{Var}}
\newcommand{\Cov}{\operatorname{Cov}}
\newcommand{\tr}{\operatorname{tr}}
\newcommand{\1}{\mathbf 1}
\newcommand{\dd}{\,\mathrm d}

\newcommand{\eps}{\varepsilon}
\newcommand{\gv}{\boldsymbol\zeta}
\newcommand{\RV}{\mathrm{RV}}
\newcommand{\Djoint}{D^{\mathrm J}}

\title[Deviations for the Hayashi--Yoshida estimator: even--odd sampling]
{Large and Moderate Deviations for the Hayashi--Yoshida Estimator and the Correlation Estimator under Even--Odd Sampling}

\author{Hacene Djellout}
\address{Laboratoire de Math\'ematiques Blaise Pascal, CNRS--UMR 6620, Universit\'e Clermont-Auvergne, 63000 Clermont-Ferrand, France}
\email{hacene.djellout@uca.fr}

\author{Sen Yang}
\address{Institute for Advanced Study in Mathematics, Harbin Institute of Technology, 150001 Harbin , China}
\address{Laboratoire de Math\'ematiques Blaise Pascal, CNRS--UMR 6620,
Universit\'e Clermont-Auvergne, 63000 Clermont-Ferrand, France}
\email{syang8734@gmail.com}

\date{}

\begin{document}

\begin{abstract}
Let $X_1,X_2$ be two continuous diffusions with volatilities $\sigma_1,\sigma_2$ and correlation $\rho$, observed asynchronously in the even--odd design, where the second asset is observed half a step after the first. The Hayashi--Yoshida (HY) estimator $C_n$ of $\theta_0=\int_0^1\sigma_1(t)\sigma_2(t)\rho(t)\,\dd t$ sums the products of all pairs of overlapping increments; $\RV_{1,n},\RV_{2,n}$ are the realized variances and $\hat\rho_n=C_n/\sqrt{\RV_{1,n}\RV_{2,n}}$ is the HY correlation estimator. In this design $nC_n$ is an exact banded block-Toeplitz Gaussian quadratic form. Writing $q(\omega)=1+\cos\omega$, where $\omega\in[0,2\pi]$ is the frequency variable of the Toeplitz symbols, we prove a moderate deviation principle (MDP) with rate $x^2/(2V)$, $V=\int_0^1\sigma_1(t)^2\sigma_2(t)^2\big(2+\frac32\rho(t)^2\big)\dd t$, for every scale $\beta_n=o(\sqrt n)$, and a large deviation principle (LDP) at speed $n$ driven by the symbol determinant $D_t(\theta,\omega)=(1-\theta \sigma_1\sigma_2\rho q)^2-2\sigma_1^2\sigma_2^2\theta^2q$ (the upper bound always, the full LDP when the cumulant function is steep, as for constant coefficients). For $(C_n,\RV_{1,n},\RV_{2,n})$ we obtain the closed-set upper bound and the exposed-point lower bound, with a full joint LDP under steepness. For $\hat\rho_n$ we prove $|\hat\rho_n|\le2$ (sharp for $|\rho|<1$), the asymptotic variance $V_\rho=2-\frac32\rho^2+\frac12\rho^4$ (for constant coefficients), an MDP, and two-sided tail bounds from a minimax formula; for $\rho=0$ they coincide and the rate is $-\log(1-r^2/4)$, which yields the Bahadur efficiency of the HY correlation test relative to the synchronous one. We also prove a process-level MDP, and show that bounded adapted drifts do not affect the speed-$n$ deviation bounds and the MDP of $C_n$. Numerical rate functions and Monte Carlo experiments illustrate the main results. Random sampling with unbounded gaps, which behaves very differently, is treated in a companion paper.
\end{abstract}

\maketitle

\noindent\textit{2020 Mathematics Subject Classification.} 60F10, 60F05, 60F17, 62M05, 62F05, 91G70.

\noindent\textit{Key words and phrases.} Large deviations, moderate deviations, Hayashi--Yoshida estimator, asynchronous observations, correlation estimator, Bahadur efficiency, Gaussian quadratic forms, block Toeplitz matrices, joint large deviations, process-level moderate deviations.

%=====================================================================
\section{Introduction}\label{sec:intro}
%=====================================================================

\subsection{Motivation}
High-frequency data have turned the estimation of integrated (co)volatility into a nonparametric problem with a mature asymptotic theory;
see the monographs \citet{JacodProtter2012,AitJacod2014}, the surveys \citet{McAleerMedeiros2008,MyklandZhang2012}, and the econometric foundations in
\citet{ABDL2003,BNS2002,BNS2004}. For a continuous semimartingale, the realized variance---built from squared increments---is consistent and asymptotically mixed normal \citep{BNGJPS2006,Jacod2008}. For two assets, the realized covariance
requires \emph{synchronous} observations, a requirement that fails for transaction data: different assets trade at distinct, random times
\citep{Dacorogna2001,EngleRussell1998}, and ignoring this produces the Epps effect, a downward bias of the empirical correlation at high frequency \citep{Epps1979}.

Let $C_n$ denote the Hayashi--Yoshida (HY) estimator of the integrated covariation, the sum of the products of all pairs of overlapping increments (defined in Section~\ref{sec:model}, eq.~\eqref{eq:HY-def}). In applications (portfolio risk, pairs trading, contagion tests), the object of interest is rarely the covariation itself but rather the \emph{correlation}, estimated by
\begin{equation}\label{eq:rhohat}
\hat\rho_n=\frac{C_n}{\sqrt{\RV_{1,n}\,\RV_{2,n}}},\qquad\RV_{1,n}=\sum_i(\Delta_iX_1)^2,\quad\RV_{2,n}=\sum_j(\Delta_jX_2)^2,
\end{equation}
where $\Delta_iX_1,\Delta_jX_2$ are the increments over the observation intervals (Section~\ref{sec:model}).
The deviation behavior of $\hat\rho_n$ cannot be deduced from that of $C_n$ alone: $\hat\rho_n$ is a ratio of three \emph{dependent} quadratic forms of the same Gaussian vector.

\citet{HayashiYoshida2005} proposed to sum the products of all pairs of increments whose observation intervals overlap. This estimator needs neither interpolation nor
synchronization, is unbiased for the integrated covariation, and is asymptotically normal \citep{HayashiYoshida2008,HayashiYoshida2011}.
Its second-order structure under random sampling is analyzed in \citet{Bibinger2011} and \citet{DalalyanYoshida2011}; noise-robust extensions are given in \citet{BNHLS2008,BNHLS2011}.

\subsection{Why deviations?}
A central limit theorem quantifies fluctuations of order $n^{-1/2}$ and says nothing about the probability of an \emph{extreme} realized covariance,
which matters for risk management, stress testing, and for validating the asymptotic regime in applications. Large deviation principles (LDP)
give the exponential cost of such events \citep{DemboZeitouni1998,denHollander2000}; for quadratic forms of stationary Gaussian processes they go back to \citet{BercuGamboaRouault1997,BrycDembo1997,BercuGamboaLavielle2000}, and the banded Toeplitz structure exploited below belongs to this line.
Moderate deviation principles (MDP) interpolate between the CLT and the LDP \citep{Ledoux1992,DjelloutGuillinWu2006,GuillinLiptser2006}.
For realized quadratic variation and covariation these questions were studied in
\citet{DjelloutGuillinWu1999,KanayaOtsu2012,DjelloutSamoura2014,DjelloutGuillinJiangSamoura2016,DjelloutGuillinSamoura2017,DjelloutJiang2018}.
Realized correlation and regression in the synchronous case are studied in \citet{BNS2004}; see also \citet{JacodProtter2012,AitJacod2014,Fisher1915}.
\citet{DjelloutGuillinJiangSamoura2016} establish moderate deviations for the Hayashi--Yoshida estimator by means of a new moderate deviation principle for $m$-dependent variables under a Chen--Ledoux condition. The present paper goes beyond moderate deviations.

\subsection{What is classical and what is new}
The probabilistic and analytic tools used below are classical, and we claim no novelty for them: large deviations of Gaussian quadratic forms through their cumulant generating functions \citep{BercuGamboaRouault1997,BrycDembo1997,BercuGamboaLavielle2000}, Szeg\H{o}--Widom limit theorems for (block) Toeplitz determinants \citep{GrenanderSzego1958,Widom1974,Widom1976,BottcherSilbermann1999} and their extension to slowly varying coefficients \citep{Tilli1998,SerraCapizzano2003}, the G\"artner--Ellis theorem, the Laurent--Massart concentration inequality, and the delta method for moderate deviations \citep{GaoZhao2011}. What is new is the way the Hayashi--Yoshida estimator fits into this framework, and what this reveals:
\begin{itemize}
\item in the even--odd design, $nC_n$ is \emph{exactly} a banded block-Toeplitz Gaussian quadratic form, with an explicit $2\times2$ symbol and no boundary correction (Proposition~\ref{prop:HY}, Theorem~\ref{thm:LDP}); this is what makes the classical machinery applicable without approximation and produces closed forms (domain, all cumulants, the rate for $\rho=0$) and a steepness criterion that can fail for natural time-dependent coefficients;
\item the correlation estimator $\hat\rho_n$, a ratio of three dependent quadratic forms, can be analysed through the joint symbol of $(C_n,\RV_{1,n},\RV_{2,n})$; for uncorrelated assets its tail rate is exactly $-\log(1-r^2/4)=2I_{\rm sync}(r/2)$, which gives the Bahadur efficiency of the HY test of independence relative to the synchronous test;
\item the even--odd design is also the natural benchmark for random sampling. In the companion paper \citep{DY_B} we show that under Poisson sampling a \emph{single} long gap produces tails at least as heavy as $e^{-C\sqrt n}$, so that no LDP holds at speed $n$ and the Gaussian moderate deviation range stops at $\beta_n\asymp n^{1/6}$; by contrast, all results of the present paper hold at speed $n$ and over the full moderate range $\beta_n=o(\sqrt n)$, because the gaps are bounded.
\end{itemize}

\subsection{The even--odd design}
Let $X_1$ be a price recorded every minute on the minute and $X_2$ another price recorded every minute, but always $30$ seconds later.
Each one-minute return of $X_1$ overlaps exactly two returns of $X_2$, for $30$ seconds each: this is the \emph{even--odd} design.

\emph{Why the even--odd design?} It is the simplest genuinely asynchronous design, the canonical model of a constant observation lag, and, together with its constant-lag variants (Proposition~\ref{prop:shift}), as far as we know the only natural asynchronous design in which the HY estimator is \emph{exactly} a block-Toeplitz quadratic form. The whole family of constant lags $s\in(0,1)$ is covered by the same symbol calculus (Proposition~\ref{prop:shift}); the moderate deviation principle holds for every deterministic pair of grids with bounded mesh and bounded overlaps for which $n\Var(C_n)$ converges to a positive limit (Theorem~\ref{thm:MDPgen}); and for such grids exponential concentration and subsequential large deviation upper bounds hold at speed $n$, while a full LDP requires the local pattern of the grids to stabilize, as for locally periodic grids with a slowly varying lag, and may fail otherwise (Remark~\ref{rem:nonperiodic}). Random designs with unbounded gaps, such as Poisson sampling, are the opposite extreme; they are studied in \citet{DY_B}.

\subsection{Main contributions}
\begin{enumerate}[label=(\arabic*),leftmargin=2em]
\item \emph{Exact structure} (Prop.~\ref{prop:HY}): $nC_n=\sum_iU_i(V_{i-1}+V_i)$, where $U_i,V_j$ are the rescaled increments of Section~\ref{sec:eodesign}, with no boundary approximation; $\E C_n=\theta_0$ exactly.
\item \emph{Second order} (Thm.~\ref{thm:var}): $V=\int_0^1\sigma_1(t)^2\sigma_2(t)^2\big(2+\frac32\rho(t)^2\big)\dd t$, CLT, and a family of shifts with discontinuous variance at $s=0$ (Prop.~\ref{prop:shift}).
\item \emph{Moderate deviations} for all $\beta_n=o(\sqrt n)$ (Thm.~\ref{thm:MDP}) and nonasymptotic concentration (Prop.~\ref{prop:LM}).
\item \emph{Large deviations}: symbol determinant $D_t(\theta,\omega)$, where $\omega$ is the Fourier frequency of the banded Toeplitz structure, domain, closed forms, steepness criterion (Prop.~\ref{prop:steep}), and the LDP (Thm.~\ref{thm:LDP}); explicit rate functions and worked examples (Section~\ref{sec:explicit}).
\item \emph{Joint deviations} of $(C_n,\RV_{1,n},\RV_{2,n})$ with explicit joint symbol determinant and covariance matrix, a closed-set upper bound, and an exposed-point lower bound; the full joint LDP holds under steepness (Section~\ref{sec:joint}).
\item \emph{HY correlation estimator} $\hat\rho_n$: bound $|\hat\rho_n|\le2$ (Prop.~\ref{prop:bound2}), CLT variance $V_\rho=2-\frac32\rho^2+\frac12\rho^4$ (constant coefficients), MDP, and two-sided bounds on the tails from a minimax formula, which coincide for $\rho=0$, where $I_0(r)=-\log(1-r^2/4)$; for $\rho>0$ their coincidence is Conjecture~\ref{conj:lambda1}. As an application we compute the Bahadur exact slope of the HY correlation test of $\rho=0$ and its efficiency relative to the synchronous test (Section~\ref{sec:corr}).
\item \emph{Process-level MDP} (of Mogulskii type, \citealp{Mogulskii1976}) for $t\mapsto C^n_t$ in $C[0,1]$ with rate $\frac12\int_0^1\dot\gamma(t)^2/v(t)\,\dd t$ (Section~\ref{sec:process}).
\item \emph{Robustness} (Section~\ref{sec:beyond}): bounded adapted drifts are exponentially negligible, so the speed-$n$ deviation bounds (and the full LDP under steepness) and the MDP of $C_n$ in the even--odd design hold with the same rate functions (Prop.~\ref{prop:drift}); Lipschitz drifts are not covered and no LDP is claimed for them (Remark~\ref{rem:lip}); stochastic volatility is discussed heuristically.
\end{enumerate}

\subsection{Organization}
Section~\ref{sec:prelim} collects the probabilistic and matrix-analytic tools. Section~\ref{sec:model} defines the model, the estimator and the even--odd design. Sections~\ref{sec:EO}--\ref{sec:explicit} study $C_n$: exact structure and second-order theory, moderate deviations, large deviations, and worked examples. Section~\ref{sec:joint} establishes joint deviations of $(C_n,\RV_{1,n},\RV_{2,n})$, Section~\ref{sec:corr} treats the HY correlation estimator and the Bahadur efficiency of the associated test, and Section~\ref{sec:process} proves the process-level MDP. Section~\ref{sec:beyond} covers drifts, extensions and open problems, and Section~\ref{sec:conclusion} concludes. Numerical illustrations (Figures~\ref{fig:rate_functions}--\ref{fig:tail_probs}) accompany the corresponding sections. Appendix~\ref{app:proofs} contains auxiliary proofs and Appendix~\ref{app:MC} the Monte Carlo design (Table~\ref{tab:MC}).

\subsection{Notation and conventions}\label{sec:notation}
For the reader's convenience we collect here the notation used throughout. Symbols that have a purely local meaning are listed at the end.

\medskip
\noindent\textbf{Matrices and the Loewner order.} All matrices are real or complex; $M^{\mathsf T}$ is the transpose and $M^*=\bar M^{\mathsf T}$ the conjugate transpose; a matrix is \emph{Hermitian} if $M=M^*$ (symmetric in the real case). For Hermitian $M,N$ of the same size we use the \emph{Loewner (positive semidefinite) order}:
\begin{center}
\begin{tabular}{@{}p{4.7cm}p{10.3cm}@{}}
\toprule
Notation & Meaning\\
\midrule
$M\succeq N$ (also written $M\ge N$) & $M-N$ is positive semidefinite: $x^*(M-N)x\ge0$ for all $x$\\
$M\succ N$ & $M-N$ is positive definite: $x^*(M-N)x>0$ for all $x\neq0$\\
$M\succeq0$, $M\succ0$ & $M$ positive semidefinite, resp.\ positive definite\\
$\eps I\preceq M\preceq KI$ (also $\eps I\le M\le KI$) & all eigenvalues of $M$ lie in $[\eps,K]$\\
\bottomrule
\end{tabular}
\end{center}
Equivalently, $M\succeq N$ iff all eigenvalues of $M-N$ are $\ge0$, and $M\succ N$ iff they are all $>0$. For a matrix-valued function, $f(\omega)\succeq\eps I$ \emph{for all $\omega$} means that the inequality holds pointwise. We use $\ge$ and $\succeq$ interchangeably between Hermitian matrices; between real numbers $\ge$ has its usual meaning.

\begin{center}
\begin{tabular}{@{}p{4.7cm}p{10.3cm}@{}}
\toprule
Notation & Meaning\\
\midrule
$\|M\|$ & operator (spectral) norm $\max_{|x|=1}|Mx|$; for Hermitian $M$, $\max_k|\mu_k(M)|$\\
$\|M\|_F$ & Frobenius norm $(\sum_{jk}|M_{jk}|^2)^{1/2}=(\tr M^*M)^{1/2}$\\
$\|M\|_1,\ \|M\|_\infty$ & maximal absolute column sum, resp.\ row sum\\
$|\boldsymbol\theta|_1$ & $\ell^1$ norm $\sum_k|\theta_k|$ of a vector\\
$\tr M$, $\det M$, $\operatorname{rank}M$ & trace, determinant, rank\\
$\operatorname{diag}(M_1,\dots,M_m)$ & block-diagonal matrix with diagonal blocks $M_1,\dots,M_m$\\
$M\otimes N$ & Kronecker product\\
$M^{1/2}$ & the unique Hermitian $\succeq0$ square root of $M\succeq0$\\
$T_N(f)$ & block Toeplitz matrix with symbol $f$ (Section~\ref{sec:prelim})\\
$\|f\|_\infty$ & $\max_\omega\|f(\omega)\|$ for a matrix-valued symbol $f$\\
$E_1,E_2$ & $\mathrm{diag}(1,0)$, $\mathrm{diag}(0,1)$\\
\bottomrule
\end{tabular}
\end{center}

\noindent\textbf{Probability and large deviations.}
\begin{center}
\begin{tabular}{@{}p{4.7cm}p{10.3cm}@{}}
\toprule
Notation & Meaning\\
\midrule
$X\overset{d}{=}Y$; $X\sim\mu$ & equality in distribution; $X$ has law $\mu$\\
$\Rightarrow$ & convergence in distribution\\
$N(m,\sigma^2)$ & Gaussian law\\
$\gv$, $\xi_k$ & standard Gaussian vector; i.i.d.\ $N(0,1)$ variables\\
$\1_A$ or $\1\{A\}$ & indicator of the event (or set) $A$\\
speed $v_n$, rate $I$ & $\limsup\frac1{v_n}\log\Pp(Z_n\in F)\le-\inf_FI$ ($F$ closed), $\liminf\frac1{v_n}\log\Pp(Z_n\in G)\ge-\inf_GI$ ($G$ open)\\
good rate function & lower semicontinuous, with compact level sets $\{I\le M\}$\\
$\Lambda$, $\Lambda^*$ & limiting cumulant generating function; its Legendre transform $\sup_\theta\{\theta x-\Lambda(\theta)\}$\\
$\mathrm{dom}\,\Lambda$, $(\cdot)^\circ$, $\mathrm{ri}$ & $\{\Lambda<\infty\}$; interior; relative interior\\
exposed point & $x$ is exposed for $I$ with exposing hyperplane $\theta$ if $I(z)-I(x)>\langle\theta,z-x\rangle$ for $z\ne x$\\
MDP, LDP, CLT, CGF & moderate/large deviation principle, central limit theorem, cumulant generating function\\
\bottomrule
\end{tabular}
\end{center}

\noindent\textbf{Asymptotic comparison.} For positive sequences $(f_n),(h_n)$, $f_n\ll h_n$ (equivalently $f_n=o(h_n)$) means $f_n/h_n\to0$; $f_n\gg h_n$ means $h_n\ll f_n$; $f_n=O(h_n)$ means $\sup_nf_n/h_n<\infty$; $f_n\asymp h_n$ means $0<\liminf f_n/h_n\le\limsup f_n/h_n<\infty$. For functions of a continuous parameter, $f\sim g$ means $f/g\to1$ and $f\asymp g$ means that $f/g$ stays in a compact subset of $(0,\infty)$.

\medskip
\noindent\textbf{Model quantities.} The volatilities $\sigma_1,\sigma_2$ and the correlation $\rho$ are used directly in all formulas: the instantaneous variances are $\sigma_1^2,\sigma_2^2$ and the instantaneous covariance is $\sigma_1\sigma_2\rho$; $\omega\in[0,2\pi]$ is the frequency (Fourier) variable of the Toeplitz symbols, conjugate to the observation index $i$ and unrelated to the time $t$ (see Section~\ref{sec:LDP}); $q(\omega)=1+\cos\omega=\frac12|1+e^{i\omega}|^2\in[0,2]$; $\theta_0=\int_0^1\sigma_1(t)\sigma_2(t)\rho(t)\,\dd t$ (the integrated covariation, the only notation used for it); $A=\int_0^1\sigma_1(t)^2\,\dd t$, $B=\int_0^1\sigma_2(t)^2\,\dd t$; $\overline\sigma,\underline\sigma$ are the bounds of Assumption~\ref{ass:basic}; $K=2\overline\sigma^2$; $V=\int_0^1\sigma_1(t)^2\sigma_2(t)^2\big(2+\frac32\rho(t)^2\big)\dd t$. The letters $\sigma_1,\sigma_2,\rho$ (and $A,B$) are reserved for these quantities; the moderate deviation scale is denoted by $\beta_n$ ($\beta_n\to\infty$, $\beta_n=o(\sqrt n)$, speed $\beta_n^2$), and generic positive constants by $k_0,k_1,k_2,K_0,C$. Paths: $C_0[0,1]$ (resp.\ $D_0[0,1]$) is the space of continuous (resp.\ c\`adl\`ag) functions vanishing at $0$, $AC_0$ the absolutely continuous ones; $\varpi(\gamma,h)=\sup_{|t-s|\le h}|\gamma(t)-\gamma(s)|$ is the modulus of continuity.

\medskip
\noindent\textbf{Local notation.} Some letters have a purely local meaning inside a proof or a section: $\Delta_i$ (and $\Delta_kY_n$) denotes an increment; $D$ is a symbol determinant ($\Djoint_t$ for the joint one of Section~\ref{sec:joint}); $\mu_k$ is an eigenvalue (Sections~\ref{sec:prelim}--\ref{sec:process}) or a drift (Section~\ref{sec:beyond}); $\Sigma$ is a covariance matrix (Lemma~\ref{lem:quad}), $\Sigma(\omega)$ a $2\times2$ symbol and $\Sigma_\infty$ the limiting covariance of Section~\ref{sec:joint}; $\Gamma_k$ is the covariance of a half-increment (Section~\ref{sec:EO}); $S$ is the $4\times4$ covariance of Sections~\ref{sec:LDP}--\ref{sec:joint}; $T_i=U_i(V_{i-1}+V_i)$ is a summand (not to be confused with $T_N(f)$); $r$ is the level of Section~\ref{sec:corr} and $\varsigma$ the auxiliary parameter of Example~\ref{ex:rho0}, while $\varsigma_{ij}$ denotes the covariance $\Cov(U_i,V_j)$ (Proposition~\ref{prop:HY}); $\mu_r$ also denotes the moments of $q$ in~\eqref{eq:kappa-general}, while in Section~\ref{sec:corr} $\mu_0=(\theta_0,A,B)^{\mathsf T}$ is the mean vector; $C_0,C_V$ are constants (not to be confused with the path space $C_0[0,1]$); $\gv$ is a standard Gaussian vector (so that $\eps$ is always a tolerance); and $K_0,k_0,k_1,k_2,k_n,C$ are generic constants whose value may change from line to line.

%=====================================================================
\section{Mathematical preliminaries}\label{sec:prelim}
%=====================================================================

\subsection{Gaussian quadratic forms}

\begin{lemma}[Laplace transform]\label{lem:quad}
Let $Z\in\R^N$ be centered Gaussian with covariance $\Sigma$ and let $H$ be symmetric. Write $\Sigma=RR^{\mathsf T}$, $G=R^{\mathsf T}HR$ and let $\mu_1,\dots,\mu_N$ be the eigenvalues of $G$. Then $Z^{\mathsf T}HZ\overset d=\sum_k\mu_k\xi_k^2$ with $\xi_k$ i.i.d.\ $N(0,1)$, and
\[
\E e^{\theta Z^{\mathsf T}HZ}=\det(I-2\theta\Sigma H)^{-1/2}\quad\text{if }2\theta\mu_k<1\ \forall k,
\]
and $\E e^{\theta Z^{\mathsf T}HZ}=+\infty$ otherwise. Moreover, with $Q=Z^{\mathsf T}HZ$ and $\|G\|\le K_0$ for some $K_0>0$, for $|\theta|\le1/(4K_0)$,
\[
\Big|\log\E e^{\theta(Q-\E Q)}-\tfrac{\theta^2}2\Var Q\Big|\le\tfrac43K_0|\theta|^3\Var Q .
\]
\end{lemma}

\begin{lemma}[Cumulants]\label{lem:cum}
For $|2\theta|\,\|G\|<1$,
\[
\log\E e^{\theta Z^{\mathsf T}HZ}=\sum_{m\ge1}\frac{(2\theta)^m}{2m}\tr\big((\Sigma H)^m\big).
\]
In particular $\E Z^{\mathsf T}HZ=\tr(\Sigma H)$ and $\Var(Z^{\mathsf T}HZ)=2\tr((\Sigma H)^2)=2\sum_k\mu_k^2$.
\end{lemma}

\begin{lemma}[Isserlis--Wick \citealp{Isserlis1918,Wick1950,Janson1997}]\label{lem:isserlis}
For centered jointly Gaussian $X_1,\dots,X_4$, 
$$\E[X_1X_2X_3X_4]=\E[X_1X_2]\E[X_3X_4]+\E[X_1X_3]\E[X_2X_4]+\E[X_1X_4]\E[X_2X_3].$$
\end{lemma}

\begin{lemma}[Concentration, Laurent--Massart]\label{lem:LM}
With $Q=\sum_k\mu_k\xi_k^2$ as above, for every $x>0$,
\[
\Pp\big(Q-\E Q\ge2\|\mu\|_2\sqrt x+2\|\mu\|_\infty x\big)\le e^{-x},\qquad
\Pp\big(Q-\E Q\le-2\|\mu\|_2\sqrt x-2\|\mu\|_\infty x\big)\le e^{-x},
\]
where $\|\mu\|_2^2=\sum\mu_k^2=\tfrac12\Var Q$ and $\|\mu\|_\infty=\max_k|\mu_k|$. If all $\mu_k\ge0$, the lower bound holds without the linear term \citep[Lemma~1]{LaurentMassart2000}; for weights of mixed signs the linear term is needed in both tails.
\end{lemma}
\begin{proof}
Put $m=\|\mu\|_\infty$. For $0\le u<\frac12$, $-\frac12\log(1-2u)-u\le u^2/(1-2u)$, and for $u\le0$, $-\frac12\log(1-2u)-u\le u^2$. Hence $$\log\E e^{\lambda(Q-\E Q)}=\sum_k[-\frac12\log(1-2\lambda\mu_k)-\lambda\mu_k]\le\lambda^2\|\mu\|_2^2/(1-2\lambda m)$$ for $0\le\lambda<1/(2m)$. This is a sub-gamma bound with variance factor $2\|\mu\|_2^2$ and scale $2m$, and the Cram\'er--Chernoff computation of \citet[proof of Lemma~1]{LaurentMassart2000} gives the first inequality. The second follows by applying the first to $-Q$, whose weights $-\mu_k$ have the same $\|\cdot\|_2$ and $\|\cdot\|_\infty$ norms.
\end{proof}

\subsection{Large deviation tools}

\begin{theorem}[G\"artner--Ellis; \citealp{Gartner1977,Ellis1984}, \citealp{DemboZeitouni1998}, Thm.~2.3.6]\label{thm:GE}
Let $v_n\to\infty$, let $Z_n$ be random vectors in $\R^d$, define $\Lambda_n(\theta)=\frac1{v_n}\log\E e^{v_n\langle\theta,Z_n\rangle}$, and suppose that $\Lambda(\theta)=\lim_n\Lambda_n(\theta)\in(-\infty,\infty]$ exists for all $\theta\in\R^d$, with $0\in(\mathrm{dom}\,\Lambda)^\circ$. Then:\\
(a) the upper bound $\limsup_n\frac1{v_n}\log\Pp(Z_n\in F)\le-\inf_F\Lambda^*$ holds for every closed set $F$ (the laws of $Z_n$ are automatically exponentially tight at speed $v_n$ because $0\in(\mathrm{dom}\,\Lambda)^\circ$);\\
(b) for every open set $G$, $\liminf_n\frac1{v_n}\log\Pp(Z_n\in G)\ge-\inf_{G\cap\mathcal F}\Lambda^*$, where $\mathcal F$ is the set of exposed points of $\Lambda^*$ whose exposing hyperplane belongs to $(\mathrm{dom}\,\Lambda)^\circ$;\\
(c) if moreover $\Lambda$ is lower semicontinuous and essentially smooth, then $(Z_n)$ satisfies the LDP with speed $v_n$ and good rate function $\Lambda^*$.
\end{theorem}

Here $\Lambda$ is \emph{essentially smooth} if $(\mathrm{dom}\,\Lambda)^\circ$ is nonempty, $\Lambda$ is differentiable throughout $(\mathrm{dom}\,\Lambda)^\circ$, and $\Lambda$ is \emph{steep}: $|\nabla\Lambda(\theta_k)|\to\infty$ whenever $\theta_k\in(\mathrm{dom}\,\Lambda)^\circ$ converges to a boundary point of $\mathrm{dom}\,\Lambda$ (for $d=1$: $|\Lambda'(\theta_k)|\to\infty$).

In our applications the limit $\Lambda$ is only identified on an open convex set (outside of it we do not know, and do not need, the behavior of $\Lambda_n$). We therefore use the following version, whose proof only repeats the arguments of \citet[Sect.~2.3]{DemboZeitouni1998} with the cumulant generating function evaluated at points of that set.

\begin{lemma}[G\"artner--Ellis with a locally identified limit]\label{lem:localGE}
Let $Z_n\in\R^d$, $v_n\to\infty$, and let $\mathcal O\subset\R^d$ be an open convex set containing $0$. Assume that for every $\theta\in\mathcal O$, $\Lambda_n(\theta)<\infty$ for $n$ large and $\Lambda_n(\theta)\to\Lambda(\theta)\in\R$, and that $\Lambda$ is differentiable on $\mathcal O$. Put $I(x)=\sup_{\theta\in\mathcal O}\{\langle\theta,x\rangle-\Lambda(\theta)\}$. Then:
\begin{enumerate}[label=(\alph*),leftmargin=2em]
\item $I$ is a convex good rate function, the laws of $Z_n$ are exponentially tight at speed $v_n$, and $\limsup_n\frac1{v_n}\log\Pp(Z_n\in F)\le-\inf_FI$ for every closed $F$;
\item for every open $G$, $\liminf_n\frac1{v_n}\log\Pp(Z_n\in G)\ge-\inf_{G\cap\nabla\Lambda(\mathcal O)}I$;
\item if $\Lambda$ is steep on $\mathcal O$, i.e.\ $|\nabla\Lambda(\theta_k)|\to\infty$ whenever $\theta_k\in\mathcal O$ tends to a point of $\partial\mathcal O$, then $(Z_n)$ satisfies the full LDP with good rate function $I$.
\end{enumerate}
\end{lemma}

\begin{proof}
(a) $\Lambda$ is convex on $\mathcal O$ (as a pointwise limit of convex functions), hence continuous. Choose $\delta>0$ such that the closed $\ell^1$-ball of radius $\delta$ is contained in $\mathcal O$, and let $L=\max\{\Lambda(\pm\delta e_k):k\le d\}$, $e_k$ the canonical basis. By Chernoff's inequality, $\Pp(\pm\langle e_k,Z_n\rangle\ge R)\le\exp\{-v_n(\delta R-\Lambda_n(\pm\delta e_k))\}$, so $\limsup_n\frac1{v_n}\log\Pp(|Z_n|_\infty\ge R)\le L-\delta R\to-\infty$ as $R\to\infty$: this is exponential tightness. Taking $\theta=\pm\delta e_k$ in the definition of $I$ gives $I(x)\ge\delta|x|_\infty-L$, so the level sets of $I$ are bounded; $I$ is a supremum of affine continuous functions, hence convex and lower semicontinuous, so it is a good rate function. The upper bound for compact sets is proved exactly as in \citet[Thm.~2.3.6(a)]{DemboZeitouni1998}: given a compact $\Gamma$ and $\eta>0$, for each $x\in\Gamma$ pick $\theta_x\in\mathcal O$ with $\langle\theta_x,x\rangle-\Lambda(\theta_x)\ge\min(I(x),\eta^{-1})-\eta$, cover $\Gamma$ by finitely many balls $B(x,r_x)$ with $r_x|\theta_x|\le\eta$, and use $\Pp(Z_n\in B(x,r_x))\le\exp\{-v_n(\langle\theta_x,x\rangle-r_x|\theta_x|-\Lambda_n(\theta_x))\}$. Only points $\theta_x\in\mathcal O$ are used. Exponential tightness extends the bound to closed sets \citep[Lemma~1.2.18]{DemboZeitouni1998}.

(b) Let $y=\nabla\Lambda(\eta)$ with $\eta\in\mathcal O$. By the gradient inequality for the convex function $\Lambda$ on $\mathcal O$, $\langle\theta,y\rangle-\Lambda(\theta)\le\langle\eta,y\rangle-\Lambda(\eta)$ for all $\theta\in\mathcal O$, hence $I(y)=\langle\eta,y\rangle-\Lambda(\eta)$. Define the tilted laws $\dd\tilde\Pp_n=\exp\{v_n\langle\eta,Z_n\rangle-v_n\Lambda_n(\eta)\}\dd\Pp$. Their normalized cumulant generating functions $\tilde\Lambda_n(\lambda)=\Lambda_n(\eta+\lambda)-\Lambda_n(\eta)$ converge to $\tilde\Lambda(\lambda)=\Lambda(\eta+\lambda)-\Lambda(\eta)$ on the open convex set $\mathcal O-\eta\ni0$, so (a) applies to $\tilde\Pp_n$ with the rate $\tilde I(z)=\sup_{\lambda\in\mathcal O-\eta}\{\langle\lambda,z\rangle-\tilde\Lambda(\lambda)\}$. For $z\ne y$ and $\lambda=t(z-y)$, $t\downarrow0$, differentiability of $\Lambda$ at $\eta$ gives $\langle\lambda,z\rangle-\tilde\Lambda(\lambda)=t\langle z-y,z\rangle-t\langle y,z-y\rangle+o(t)=t|z-y|^2+o(t)>0$; thus $\tilde I>0$ off $\{y\}$ and, $\tilde I$ being good, $\inf\{\tilde I(z):|z-y|\ge\eps\}>0$ for every $\eps>0$. Hence $\tilde\Pp_n(|Z_n-y|<\eps)\to1$. Finally
\[
\Pp(|Z_n-y|<\eps)\ge\exp\{v_n\Lambda_n(\eta)-v_n\langle\eta,y\rangle-v_n|\eta|\eps\}\,\tilde\Pp_n(|Z_n-y|<\eps),
\]
so $\liminf_n\frac1{v_n}\log\Pp(|Z_n-y|<\eps)\ge-I(y)-|\eta|\eps$. If $G$ is open and $y\in G$, letting $\eps\downarrow0$ gives $\liminf\frac1{v_n}\log\Pp(Z_n\in G)\ge-I(y)$, and (b) follows by taking the supremum over $y\in G\cap\nabla\Lambda(\mathcal O)$.

(c) Let $\bar\Lambda=\Lambda$ on $\mathcal O$ and $+\infty$ elsewhere, and let $f$ be its lower semicontinuous hull. Then $f$ is a closed proper convex function with $(\mathrm{dom}\,f)^\circ=\mathcal O$ (as $\mathcal O$ is open and convex, $\mathcal O\subset\mathrm{dom}\,f\subset\overline{\mathcal O}$), $f=\Lambda$ on $\mathcal O$, and $f^*=\bar\Lambda^*=I$. The steepness assumption says that $f$ is essentially smooth; by \citet[Thms.~23.4, 23.5 and 26.1]{Rockafellar1970}, $\partial f(\theta)=\{\nabla\Lambda(\theta)\}$ for $\theta\in\mathcal O$ and $\partial f(\theta)=\varnothing$ otherwise, and $\mathrm{ri}(\mathrm{dom}\,I)\subset\mathrm{dom}\,\partial I=\operatorname{range}\partial f=\nabla\Lambda(\mathcal O)$. Now let $G$ be open with $\inf_GI<\infty$, $x\in G\cap\mathrm{dom}\,I$, and $x_0\in\mathrm{ri}(\mathrm{dom}\,I)$. The points $x_\lambda=(1-\lambda)x_0+\lambda x$, $\lambda\in[0,1)$, lie in $\mathrm{ri}(\mathrm{dom}\,I)$ \citep[Thm.~6.1]{Rockafellar1970}, they lie in $G$ for $\lambda$ close to $1$, and $I(x_\lambda)\to I(x)$ as $\lambda\uparrow1$ \citep[Thm.~7.5]{Rockafellar1970}. Hence $\inf_{G\cap\nabla\Lambda(\mathcal O)}I=\inf_GI$, and (b) becomes the full lower bound.
\end{proof}

\begin{lemma}[Exponential equivalence]\label{lem:expeq}
If $\Pp(|Z_n-Z_n'|>\eps)\le e^{-Mv_n}$ for every $\eps>0$ and every $M>0$ and $n\ge n_0(\eps,M)$, and if one of $(Z_n)$ and $(Z_n')$ satisfies an LDP at speed $v_n$ with good rate function $I$, then the other satisfies the same LDP with rate function $I$ \citep[Thm.~4.2.13]{DemboZeitouni1998}. More generally, under the same condition: if $(Z_n)$ satisfies $\limsup_n\frac1{v_n}\log\Pp(Z_n\in F)\le-\inf_FI$ for every closed $F$, with $I$ a good rate function, then so does $(Z_n')$; and if $\liminf_n\frac1{v_n}\log\Pp(|Z_n-y|<\delta)\ge-I(y)$ for some $y$ and every $\delta>0$, then the same holds for $(Z_n')$. Indeed, $\Pp(Z_n'\in F)\le\Pp(Z_n\in F^\delta)+\Pp(|Z_n-Z_n'|>\delta)$, with $F^\delta$ the closed $\delta$-neighbourhood of $F$, and $\inf_{F^\delta}I\to\inf_FI$ as $\delta\downarrow0$ \citep[Lemma~4.1.6]{DemboZeitouni1998}; and $\Pp(|Z_n'-y|<2\delta)\ge\Pp(|Z_n-y|<\delta)-\Pp(|Z_n-Z_n'|>\delta)$.
\end{lemma}

\subsection{Banded block Toeplitz matrices}

Let $f:[0,2\pi]\to\mathbb C^{d\times d}$ be a matrix trigonometric polynomial, and $T_N(f)$ the $Nd\times Nd$ block Toeplitz matrix with symbol $f$, whose $(j,k)$ block is $\frac1{2\pi}\int_0^{2\pi}f(\omega)e^{i(j-k)\omega}\dd\omega$ for $1\le j,k\le N$. Set $\|f\|_\infty=\max_{\omega\in[0,2\pi]}\|f(\omega)\|$.

\begin{theorem}[Szeg\H{o}--Widom, Hermitian case; \citealp{Widom1974,Widom1976}, \citealp{GrenanderSzego1958,BottcherSilbermann1999}]\label{thm:szego}
If $f(\omega)$ is Hermitian for every $\omega$, then $\|T_N(f)\|\le\|f\|_\infty$ for every $N$ ($T_N(f)$ is a compression of the operator of multiplication by $f$). If moreover $f(\omega)\ge\eps I$ for all $\omega$ ($\eps>0$), then, for every $N$, $\eps I\le T_N(f)\le\|f\|_\infty I$, and
\[
\frac1N\log\det T_N(f)\ \longrightarrow\ \frac1{2\pi}\int_0^{2\pi}\log\det f(\omega)\dd\omega .
\]
\end{theorem}

For Toeplitz-type matrices with slowly varying coefficients, one uses \emph{locally Toeplitz} sequences \citep{Tilli1998,SerraCapizzano2003} or the following elementary decoupling lemma.

\begin{lemma}[Decoupling]\label{lem:decouple}
Let $M$ be Hermitian of size $N$ with $\eps I\le M\le KI$. Cut $\{1,\dots,N\}$ into $m$ consecutive blocks, let $M_k$ be the diagonal blocks of $M$ and assume that the coupling matrix between each pair of consecutive blocks has rank $\le r$ and that blocks that are not consecutive are not coupled. Then
\[
\sum_k\log\det M_k-2(m-1)\,r\,\log(K/\eps)\ \le\ \log\det M\ \le\ \sum_k\log\det M_k .
\]
\end{lemma}

The proofs of Lemmas~\ref{lem:quad}--\ref{lem:cum} and~\ref{lem:decouple} are in Appendix~\ref{app:proofs}. (Theorems~\ref{thm:szego} and~\ref{thm:GE} are quoted from the literature; only the Hermitian case of Theorem~\ref{thm:szego} is used.)
%=====================================================================
\section{Model, estimator and the even--odd design}\label{sec:model}
%=====================================================================

Let $(X_1,X_2)$ satisfy
\begin{equation}\label{eq:model}
\dd X_{k,t}=\sigma_k(t)\dd B_{k,t}+\mu_{k,t}\dd t,\quad k=1,2,\qquad \dd\langle B_1,B_2\rangle_t=\rho(t)\dd t,\qquad X_{1,0}=X_{2,0}=0,
\end{equation}
so that the instantaneous variances are $\sigma_1^2,\sigma_2^2$ and the instantaneous covariance is $\sigma_1\sigma_2\rho$. The \emph{integrated covariation} is $\theta_0=\langle X_1,X_2\rangle_1=\int_0^1\sigma_1(t)\sigma_2(t)\rho(t)\dd t$.

\begin{assumption}\label{ass:basic}
$\sigma_1,\sigma_2,\rho$ are deterministic and continuous on $[0,1]$, with $0<\underline\sigma\le\sigma_k\le\overline\sigma<\infty$, and $|\rho|\le1$.
\end{assumption}

\begin{assumption}[Gaussian setting]\label{ass:gauss}
In addition $\mu_1=\mu_2=0$.
\end{assumption}

Under Assumption~\ref{ass:gauss}, $X_k=M_k:=\int_0^\cdot\sigma_k(s)\,\dd B_{k,s}$, $(X_1,X_2)$ is a centered Gaussian process and all identities below are exact. For bounded adapted drifts, only the speed-$n$ deviation bounds (and the full LDP under steepness) and the MDP of $C_n$ are treated (Section~\ref{sec:drift}); in particular no CLT is claimed in the presence of a drift. Lipschitz drifts are not covered (Remark~\ref{rem:lip}).

\subsection{The Hayashi--Yoshida estimator}

Let $0=\tau^{(k)}_0<\dots<\tau^{(k)}_{N_k}=1$ be the observation times of $X_k$, $I_i=(\tau^{(1)}_{i-1},\tau^{(1)}_i]$, $J_j=(\tau^{(2)}_{j-1},\tau^{(2)}_j]$, $\Delta_iX_1=X_1(I_i)$, $\Delta_jX_2=X_2(J_j)$. Then
\begin{equation}\label{eq:HY-def}
C_n=\sum_{i,j}\Delta_iX_1\,\Delta_jX_2\,\1_{\{I_i\cap J_j\neq\varnothing\}}.
\end{equation}
Every overlapping pair must be retained: dropping any would bias the estimator.

\begin{proposition}[Exact unbiasedness]\label{prop:unbiased}
Under Assumption~\ref{ass:gauss}, for any deterministic pair of grids, $\E C_n=\theta_0$.
\end{proposition}

\begin{proof}
$\Cov(\Delta_iX_1,\Delta_jX_2)=\int_{I_i\cap J_j}\sigma_1(t)\sigma_2(t)\rho(t)\,\dd t$. The nonempty sets $I_i\cap J_j$ partition $(0,1]$, so $\E C_n=\sum_{i,j}\int_{I_i\cap J_j}\sigma_1(t)\sigma_2(t)\rho(t)\,\dd t=\int_0^1\sigma_1(t)\sigma_2(t)\rho(t)\,\dd t$.
\end{proof}

\subsection{The even--odd design}\label{sec:eodesign}
$X_1$ is observed at $i/n$ for $0\le i\le n$, and $X_2$ at $0$, $\frac{2j-1}{2n}$ for $1\le j\le n$, and $1$. Put $I_i=(\frac{i-1}n,\frac in]$ ($1\le i\le n$),
$J_0=(0,\frac1{2n}]$, $J_j=(\frac{2j-1}{2n},\frac{2j+1}{2n}]$ ($1\le j\le n-1$), $J_n=(\frac{2n-1}{2n},1]$.
Let $U_i=\sqrt n\,\Delta_iX_1$, $V_j=\sqrt n\,\Delta_jX_2$.

\begin{proposition}[Exact representation]\label{prop:HY}
Under Assumptions~\ref{ass:basic}--\ref{ass:gauss} and in the even--odd design, exactly,
\begin{equation}\label{eq:HY}
nC_n=\sum_{i=1}^nT_i,\qquad T_i=U_i\,(V_{i-1}+V_i).
\end{equation}
The collection $(U_i,V_j)_{i,j}$ is jointly centered Gaussian, with $\Cov(U_i,V_j)=\varsigma_{ij}:=n\int_{I_i\cap J_j}\sigma_1(t)\sigma_2(t)\rho(t)\,\dd t$ for $j\in\{i-1,i\}$ and zero otherwise. For constant coefficients, $\varsigma_{i,i-1}=\varsigma_{ii}=\sigma_1\sigma_2\rho/2$.
\end{proposition}

\begin{proof}
In the even--odd design, $I_i$ overlaps only with $J_{i-1}$ and $J_i$, each over an interval of length $1/(2n)$. Hence $nC_n=\sum_{i=1}^nU_i(V_{i-1}+V_i)$. Since $\dd\langle X_1,X_2\rangle_t=\sigma_1(t)\sigma_2(t)\rho(t)\,\dd t$, the covariance formula for stochastic integrals gives $\Cov(U_i,V_j)=n\int_{I_i\cap J_j}\sigma_1(t)\sigma_2(t)\rho(t)\,\dd t$. This proves the stated covariance relations and the constant-coefficient values.
\end{proof}

%=====================================================================
\section{Even--odd sampling: exact structure and second-order theory}\label{sec:EO}
%=====================================================================

\subsection{Half-grid representation and moments}
Throughout Sections~\ref{sec:EO}--\ref{sec:process}, Assumptions~\ref{ass:basic}--\ref{ass:gauss} are in force and, unless stated otherwise (Theorem~\ref{thm:MDPgen}, Remark~\ref{rem:nonperiodic}), the design is the even--odd one.

The two grids are unions of half-intervals $h_k=(\frac{k-1}{2n},\frac k{2n}]$. Let $m_k=(M_1(h_k),M_2(h_k))^{\mathsf T}$ be independent, $m_k\sim N(0,\Gamma_k)$ with $\Gamma_k=\int_{h_k}\begin{psmallmatrix}\sigma_1(t)^2&\sigma_1(t)\sigma_2(t)\rho(t)\\\sigma_1(t)\sigma_2(t)\rho(t)&\sigma_2(t)^2\end{psmallmatrix}\dd t$, and put $\tilde\Gamma_k=n\Gamma_k$, $\tilde{\boldsymbol\Gamma}=\mathrm{diag}(\tilde\Gamma_1,\dots,\tilde\Gamma_{2n})$; since $|h_k|=\frac1{2n}$ and $\|\begin{psmallmatrix}\sigma_1^2&\sigma_1\sigma_2\rho\\\sigma_1\sigma_2\rho&\sigma_2^2\end{psmallmatrix}\|\le \sigma_1^2+\sigma_2^2\le2\overline\sigma^2$, $\|\tilde\Gamma_k\|\le\overline\sigma^2$.

\begin{lemma}[Half-grid representation]\label{lem:half}
$nC_n=\gv^{\mathsf T}G_n\gv$, where $\gv\sim N(0,I_{4n})$ is the standardized vector of half-increments ($m_k=\Gamma_k^{1/2}\gv_k$), $G_n=\tilde{\boldsymbol\Gamma}^{1/2}\mathbf H\tilde{\boldsymbol\Gamma}^{1/2}$ is banded, $\|G_n\|\le2\overline\sigma^2=:K$, and $G_n$ has at most $2n+1$ nonzero eigenvalues.
\end{lemma}

\begin{proof}
\textbf{Step~1: Half-grid decomposition.}

Let $h_k=\bigl(\tfrac{k-1}{2n},\tfrac k{2n}\bigr]$ for $k=1,\dots,2n$. Write $M_\ell(h_k)=\int_{h_k}\sigma_\ell(t)\,\dd B_{\ell,t}$. Since the $h_k$ are disjoint, the pairs $m_k=(M_1(h_k),M_2(h_k))^\top$ are \emph{independent} across $k$, with $m_k\sim N(0,\Gamma_k)$.

Each $U_i=\sqrt{n}(M_1(h_{2i-1})+M_1(h_{2i}))$ and each $V_j=\sqrt{n}(M_2(h_{2j})+M_2(h_{2j+1}))$ (interior), so $U_i,V_j$ are linear functions of $\gv\in\R^{4n}$, $m=\boldsymbol\Gamma^{1/2}\gv$.
Define $\boldsymbol\Gamma=\operatorname{diag}(\Gamma_1,\dots,\Gamma_{2n})$, so that $\tilde{\boldsymbol\Gamma}=n\boldsymbol\Gamma$.

\textbf{Step~2: Quadratic form.}

$nC_n=\sum_i U_i(V_{i-1}+V_i)$ is a Gaussian quadratic form in $\gv$: writing $U_i=e_i^\top\tilde{\boldsymbol\Gamma}^{1/2}\gv$ and $V_j=f_j^\top\tilde{\boldsymbol\Gamma}^{1/2}\gv$, where $e_i$ ($f_j$) is the $0/1$ vector selecting the asset-$1$ (asset-$2$) coordinates of the half-intervals composing $I_i$ ($J_j$), we get $nC_n=\gv^\top G_n\gv$ with
\[
G_n=\tilde{\boldsymbol\Gamma}^{1/2}\mathbf H\tilde{\boldsymbol\Gamma}^{1/2},\qquad
\mathbf H=\frac12\sum_i\bigl(e_i(f_{i-1}+f_i)^\top+(f_{i-1}+f_i)e_i^\top\bigr).
\]

\textbf{Step~3: Band structure, norm, and rank.}

Since $T_i=U_i(V_{i-1}+V_i)$ involves only four consecutive half-intervals, $\mathbf H$ and $G_n$ are block-banded with respect to the $2\times2$ half-interval blocks $m_k$.

Moreover $nC_n$ is a quadratic form in the $2n+1$ variables $(U_1,\dots,U_n,V_0,\dots,V_n)$, so $G_n$ has rank at most $2n+1$.

For the operator norm, reorder the coordinates by asset and let $M$ be the resulting $2n\times2n$ off-diagonal incidence matrix. Each row and column of $M$ contains at most four ones, so $\|M\|\le\sqrt{\|M\|_1\|M\|_\infty}\le4$. In this ordering, $\mathbf H=\frac12\begin{psmallmatrix}0&M\\M^{\mathsf T}&0\end{psmallmatrix}$; hence $\|\mathbf H\|\le2$ and $\|G_n\|\le2\overline\sigma^2=K$.

\end{proof}

\begin{lemma}[Independence]\label{lem:indep}
In the even--odd design, $T_i=U_i(V_{i-1}+V_i)$ and $T_{i'}$ are independent whenever $|i-i'|\ge2$.
\end{lemma}
\begin{proof}
$T_i$ is a function of $m_{2i-2},m_{2i-1},m_{2i},m_{2i+1}$ only (the half-intervals composing $I_i$, $J_{i-1}$ and $J_i$; for $i=1$ and $i=n$ some of these are absent). For $|i-i'|\ge2$ the index sets $\{2i-2,\dots,2i+1\}$ and $\{2i'-2,\dots,2i'+1\}$ are disjoint, and the $m_k$ are independent.
\end{proof}

\begin{theorem}[Variance]\label{thm:var}
Under Assumptions~\ref{ass:basic}--\ref{ass:gauss} and in the even--odd design, $n\Var(C_n)\to V$ with
\begin{equation}\label{eq:V}
V=\int_0^1\sigma_1(t)^2\sigma_2(t)^2\Big[2+\tfrac32\rho(t)^2\Big]\dd t .
\end{equation}
\end{theorem}

\begin{proof}
Write $W_i=V_{i-1}+V_i$, so $T_i=U_iW_i$. Then
\[
n\Var(C_n)=\frac1n\Bigl[\sum_{i=1}^n\Var(T_i)+2\sum_{i=1}^{n-1}\Cov(T_i,T_{i+1})\Bigr].
\]

\textbf{Step~1: Individual variances.}

Since $(U_i,W_i)$ is a centered Gaussian vector, the Isserlis--Wick formula (Lemma~\ref{lem:isserlis}) gives $\E[U_i^2W_i^2]=\E[U_i^2]\E[W_i^2]+2\bigl(\E[U_iW_i]\bigr)^2$, hence, subtracting $(\E[U_iW_i])^2$,
\[
\Var(U_iW_i)=\E[U_i^2]\,\E[W_i^2]+\bigl(\E[U_iW_i]\bigr)^2.
\]
Let $\bar\sigma^2_{1,i}=n\int_{I_i}\sigma_1(t)^2\,\dd t$, $\bar\sigma^2_{2,j}=n\int_{J_j}\sigma_2(t)^2\,\dd t$, $\bar T_i=\E[U_iW_i]=\varsigma_{i,i-1}+\varsigma_{ii}=n\int_{I_i}\sigma_1(t)\sigma_2(t)\rho(t)\,\dd t$ (the mean of $T_i$). Since $J_{i-1}\cap J_i=\varnothing$, $\E[W_i^2]=\bar\sigma^2_{2,i-1}+\bar\sigma^2_{2,i}$. Thus $\Var(T_i)=\bar\sigma^2_{1,i}(\bar\sigma^2_{2,i-1}+\bar\sigma^2_{2,i})+\bar T_i^2$.

\textbf{Step~2: Adjacent covariances.}

For $|i-i'|\ge2$, $\Cov(T_i,T_{i'})=0$ by Lemma~\ref{lem:indep}. For $i'=i+1$, the Gaussian covariance identity gives
\[
\begin{split}
\Cov(U_iW_i,U_{i+1}W_{i+1})
&=\Cov(U_i,U_{i+1})\Cov(W_i,W_{i+1})
+\Cov(U_i,W_{i+1})\Cov(W_i,U_{i+1})\\
&=\varsigma_{ii}\varsigma_{i+1,i},
\end{split}
\]
where the first product vanishes because $I_i\cap I_{i+1}=\varnothing$, and $\Cov(U_i,W_{i+1})=\Cov(U_i,V_i)=\varsigma_{ii}$, $\Cov(W_i,U_{i+1})=\Cov(V_i,U_{i+1})=\varsigma_{i+1,i}$ (Proposition~\ref{prop:HY}). The identity used is the Isserlis formula for centered Gaussian $(X_1,\dots,X_4)$: $\Cov(X_1X_2,X_3X_4)=\E X_1X_3\,\E X_2X_4+\E X_1X_4\,\E X_2X_3$.

\textbf{Step~3: Limit.}

By continuity of $\sigma_1,\sigma_2,\rho$, uniformly in $i$, $\bar\sigma^2_{1,i}=\sigma_1(\tfrac in)^2+o(1)$, $\bar\sigma^2_{2,j}=\sigma_2(\tfrac jn)^2+o(1)$ for $1\le j\le n-1$, while $\bar\sigma^2_{2,0}=\frac12\sigma_2(0)^2+o(1)$ and $\bar\sigma^2_{2,n}=\frac12\sigma_2(1)^2+o(1)$; moreover, $\bar T_i=\sigma_1(\tfrac in)\sigma_2(\tfrac in)\rho(\tfrac in)+o(1)$ and $\varsigma_{ii}=\varsigma_{i+1,i}=\frac12\sigma_1(\tfrac in)\sigma_2(\tfrac in)\rho(\tfrac in)+o(1)$.

Therefore, uniformly in $2\le i\le n-1$, $\Var(T_i)=2\sigma_1^2 \sigma_2^2+\sigma_1^2\sigma_2^2\rho^2+o(1)$ and $2\Cov(T_i,T_{i+1})=\frac12\sigma_1^2\sigma_2^2\rho^2+o(1)$ (all functions evaluated at $i/n$), while the two boundary terms $\Var(T_1),\Var(T_n)$ are bounded by $3\overline\sigma^4$. The decomposition above is an exact identity, so
\[
\begin{split}
n\Var(C_n)&=\frac1n\sum_{i=2}^{n-1}\sigma_1^2\sigma_2^2\Big[2+\tfrac32\rho^2\Big]\Big(\frac in\Big)+o(1)+O\Big(\frac1n\Big)\\
&\longrightarrow\ \int_0^1\sigma_1(t)^2\sigma_2(t)^2\Bigl[2+\rho(t)^2+\tfrac12\rho(t)^2\Bigr]\dd t=V,
\end{split}
\]
by convergence of Riemann sums of the continuous function $\sigma_1^2\sigma_2^2(2+\frac32\rho^2)$. (For constant coefficients the $o(1)$ terms vanish and $n\Var(C_n)=V+O(n^{-1})$.)

(The same value is obtained from the symbol, $\Lambda_0''(0)$, see Proposition~\ref{prop:domain}(b).)

\end{proof}

\begin{corollary}[CLT]\label{cor:CLT}
Under Assumptions~\ref{ass:basic}--\ref{ass:gauss} and in the even--odd design, $\sqrt n(C_n-\theta_0)\Rightarrow N(0,V)$.
\end{corollary}

\begin{proof}
By the cumulant bound of Lemma~\ref{lem:quad} applied to $nC_n$ (with $\|G_n\|\le K$), using $\E C_n=\theta_0$ and taking $|\lambda|\le\delta$ on a fixed neighborhood of zero, for $\tau_n=\lambda/\sqrt{n}\to0$:
\[
\begin{split}
\log\E\exp\bigl(\lambda\sqrt{n}(C_n-\theta_0)\bigr)
&=\frac{\tau_n^2}2 n^2\Var(C_n)+O\bigl(|\tau_n|^3 K\,n^2\Var(C_n)\bigr)\\
&=\frac{\lambda^2}{2}\cdot n\Var(C_n)+O(n^{-1/2})
\to\frac{\lambda^2V}2.
\end{split}
\]
The moment generating functions are finite on this common neighborhood and converge there to $\exp(\lambda^2V/2)$. Curtiss' theorem \citep[Theorem~3]{Curtiss1942} therefore yields $\sqrt{n}(C_n-\theta_0)\Rightarrow N(0,V)$.
\end{proof}

\begin{example}[Numerical values, $\sigma_1=\sigma_2=1$]\label{ex:numEO}
$V=2+\frac32\rho^2$: at $\rho=0,\frac12,1$ we have $V=2,2.375,3.5$ versus synchronous values $1,1.25,2$.
\end{example}

\subsection{A family of shifts}\label{sec:shift}

Replace the second grid by $\{0,(j+s)/n:0\le j\le n-1,1\}$ with $0<s<1$: $s=\frac12$ is the even--odd design.

\begin{proposition}[Shifted designs]\label{prop:shift}
Under Assumptions~\ref{ass:basic}--\ref{ass:gauss}, $\E C_n=\theta_0$, $n\Var C_n\to V(s)=\int_0^1\big[2\sigma_1(t)^2\sigma_2(t)^2+(1+2s(1-s))\sigma_1(t)^2\sigma_2(t)^2\rho(t)^2\big]\dd t$, and the symbol determinant (defined in Section~\ref{sec:LDP}) is
$D^{(s)}_t(\theta,\omega)=(1-\theta \sigma_1\sigma_2\rho q)^2+\theta^2\sigma_1^2\sigma_2^2\rho^2(1-2s)^2\sin^2\omega-2\sigma_1^2\sigma_2^2\theta^2q$.
For $\rho=0$, $D^{(s)}$ does not depend on $s$.
\end{proposition}

\begin{proof}
\textbf{Unbiasedness.} The nonempty intersections $I_i\cap J_j^{(s)}$ partition $[0,1]$, so $\E C_n=\sum_{i,j}\int_{I_i\cap J_j^{(s)}}\sigma_1(t)\sigma_2(t)\rho(t)\,\dd t=\theta_0$ (same as Proposition~\ref{prop:unbiased}).

\textbf{Variance.} For the shifted design, $J_j^{(s)}=\bigl(\tfrac{j-1+s}{n},\tfrac{j+s}{n}\bigr]$ for $1\le j\le n-1$, with $J_0^{(s)}=(0,s/n]$ and $J_n^{(s)}=((n-1+s)/n,1]$. The overlapping pairs are $j=i$ (intersection length $(1-s)/n$) and $j=i-1$ (intersection length $s/n$).

For constant coefficients:
\[
\varsigma_{ii}^{(s)}=\sigma_1\sigma_2\rho(1-s),\quad \varsigma_{i,i-1}^{(s)}=\sigma_1\sigma_2\rho s,\quad\bar T_i^{(s)}=\varsigma_{ii}^{(s)}+\varsigma_{i,i-1}^{(s)}=\sigma_1\sigma_2\rho.
\]
The two boundary intervals of the second grid have lengths $s/n$ and $(1-s)/n$; their effect on $n\Var(C_n)$ is $O(1/n)$. For constant coefficients, $\bar\sigma^2_{1,i}=\sigma_1^2$, $\bar\sigma^{2\,(s)}_{2,j}=\sigma_2^2$ for $1\le j\le n-1$, $\bar\sigma^{2\,(s)}_{2,0}=s\sigma_2^2$, and $\bar\sigma^{2\,(s)}_{2,n}=(1-s)\sigma_2^2$.

By Isserlis:
\[
\Var(T_i^{(s)})=\bar\sigma^2_{1,i}(\bar\sigma^{2\,(s)}_{2,i-1}+\bar\sigma^{2\,(s)}_{2,i})+(\bar T_i^{(s)})^2=\sigma_1^2\sigma_2^2(2+\rho^2) \quad(2\le i\le n-1).
\]
The first and last terms are different but bounded, and therefore vanish after division by $n$.

The adjacent covariance, via the unique shared interval $J_i^{(s)}$ meeting both $I_i$ and $I_{i+1}$:
\[
\begin{split}
\Cov(T_i^{(s)},T_{i+1}^{(s)})&=\E[U_iV_i^{(s)}]\cdot\E[U_{i+1}V_i^{(s)}]=\varsigma_{ii}^{(s)}\varsigma_{i+1,i}^{(s)}\\
&=\sigma_1\sigma_2\rho(1-s)\cdot\sigma_1\sigma_2\rho\,s=\sigma_1^2\sigma_2^2\rho^2s(1-s).
\end{split}
\]

Summing (using the decomposition at the beginning of the proof of Theorem~\ref{thm:var}, with the covariances above):
\begin{multline*}
n\Var(C_n) \to \Var(T_i^{(s)}) + 2\Cov(T_i^{(s)},T_{i+1}^{(s)})\\
= \sigma_1^2\sigma_2^2(2+\rho^2)+2\sigma_1^2\sigma_2^2\rho^2 s(1-s) = 2\sigma_1^2\sigma_2^2+(1+2s(1-s))\sigma_1^2\sigma_2^2\rho^2.
\end{multline*}
For continuous coefficients, uniformly over interior indices, $\bar\sigma^2_{1,i}=\sigma_1(i/n)^2+o(1)$, $\bar\sigma^{2\,(s)}_{2,i-1}+\bar\sigma^{2\,(s)}_{2,i}=2\sigma_2(i/n)^2+o(1)$, $\bar T_i^{(s)}=\sigma_1(i/n)\sigma_2(i/n)\rho(i/n)+o(1)$, $\varsigma_{ii}^{(s)}=(1-s)\sigma_1(i/n)\sigma_2(i/n)\rho(i/n)+o(1)$, and $\varsigma_{i+1,i}^{(s)}=s\,\sigma_1(i/n)\sigma_2(i/n)\rho(i/n)+o(1)$. The stated integral follows by Riemann sums; the boundary terms contribute $O(n^{-1})$.

(Check: $s=\tfrac12$ gives $1+2\cdot\tfrac14=\tfrac32$, recovering $V=\sigma_1^2\sigma_2^2(2+\tfrac32\rho^2)$. $s\downarrow0$ gives $\sigma_1^2\sigma_2^2(2+\rho^2)$, which differs from the synchronous value $\sigma_1^2\sigma_2^2(1+\rho^2)$, see Example~\ref{ex:disc}.)

\textbf{Symbol.} For the shifted design the off-diagonal entry of the symbol $\Sigma^{(s)}(\omega)$ is $\Sigma_{12}^{(s)}(\omega)=\sigma_1\sigma_2\rho\bigl((1-s)+se^{-i\omega}\bigr)$ (at $s=\frac12$ this is $\tfrac12\sigma_1\sigma_2\rho(1+e^{-i\omega})$, as in Lemma~\ref{lem:det}), the diagonal entries are $\sigma_1^2,\sigma_2^2$, and $H$ is unchanged. Computing $\det(I-2\theta\Sigma^{(s)}H)$ as in Lemma~\ref{lem:det}:
\begin{align*}
\tr(\Sigma^{(s)}H)&=\Re\bigl[\Sigma^{(s)}_{12}(1+e^{i\omega})\bigr]=\sigma_1\sigma_2\rho q\quad\text{(unchanged)},\\
\det(\Sigma^{(s)})&=\sigma_1^2\sigma_2^2\Big(1-\rho^2\bigl|(1-s)+se^{-i\omega}\bigr|^2\Big)=\sigma_1^2\sigma_2^2\Big(1-\rho^2\bigl(1-2s(1-s)(1-\cos\omega)\bigr)\Big),
\end{align*}
and $\det H=-q/2$ is unchanged. Hence $D^{(s)}=1-2\theta \sigma_1\sigma_2\rho q-2\theta^2q\,\det\Sigma^{(s)}$, and the identity $q^2+(1-2s)^2\sin^2\omega=2q\bigl(1-2s(1-s)(1-\cos\omega)\bigr)$ (direct expansion) gives
$D^{(s)}=(1-\theta \sigma_1\sigma_2\rho q)^2+\theta^2\sigma_1^2\sigma_2^2\rho^2(1-2s)^2\sin^2\omega-2\sigma_1^2\sigma_2^2\theta^2q$.
For $\rho=0$: $D^{(s)}=1-2\sigma_1^2\sigma_2^2\theta^2q$, independent of $s$.
\end{proof}

\begin{example}[Discontinuity at the synchronous limit]\label{ex:disc}
For $s=0$, $C_n$ is the realized covariance, with asymptotic variance $\lim_nn\Var(C_n)=$ $\int_0^1\sigma_1(t)^2\sigma_2(t)^2\big(1+\rho(t)^2\big)\dd t$. For any $s\in(0,1)$, $V(s)\ge\int_0^1\sigma_1(t)^2\sigma_2(t)^2\big(2+\rho(t)^2\big)\dd t$, so $\lim_{s\downarrow0}V(s)-V(0)=\int_0^1\sigma_1(t)^2\sigma_2(t)^2\dd t>0$.
\end{example}

\subsection{A nonasymptotic inequality}

\begin{proposition}[Concentration]\label{prop:LM}
Under Assumptions~\ref{ass:basic}--\ref{ass:gauss} and the even--odd design, for every $n$ and $x>0$, with $V_n=n\Var(C_n)$ and $K=2\overline\sigma^2$,
\[
\Pp\Big(C_n-\theta_0\ge\sqrt{\tfrac{2xV_n}n}+\tfrac{2Kx}n\Big)\le e^{-x},\qquad
\Pp\Big(C_n-\theta_0\le-\sqrt{\tfrac{2xV_n}n}-\tfrac{2Kx}n\Big)\le e^{-x}.
\]
\end{proposition}

\begin{proof}
By the half-grid representation (Lemma~\ref{lem:half}), $nC_n=\gv^\top G_n\gv$ with $\gv\sim N(0,I)$ and eigenvalues $\mu_1,\dots,\mu_m$ of $G_n$ satisfying $|\mu_k|\le K=2\overline\sigma^2$. Orthogonally diagonalizing $G_n$ and using $\E C_n=\theta_0$, hence $\tr(G_n)=n\theta_0$, gives
\[
n(C_n-\theta_0)=\gv^\top G_n\gv-\tr(G_n)=\sum_{k=1}^m\mu_k(\xi_k^2-1),\quad\xi_k\overset{\rm i.i.d.}\sim N(0,1),
\]
with $v:=\sum_{k=1}^m\mu_k^2=\|G_n\|_F^2=\tfrac12\Var(nC_n)=\tfrac n2 V_n$.

Applying Lemma~\ref{lem:LM} with $\|\mu\|_\infty\le K$ and $\|\mu\|_2^2=v=nV_n/2$ gives
\[
\Pp\Bigl(\sum_k\mu_k(\xi_k^2-1)\ge 2\sqrt{vx}+2Kx\Bigr)\le e^{-x}.
\]
Substituting $v=nV_n/2$ gives $2\sqrt{vx}=\sqrt{2nV_nx}$ and dividing by $n$ yields the first bound. The lower bound follows from the second inequality of Lemma~\ref{lem:LM}, in which the linear term $2Kx$ appears in both tails because the weights have mixed signs.
\end{proof}

%=====================================================================
\section{Moderate deviations}\label{sec:MDP}
%=====================================================================

\begin{theorem}[MDP, even--odd]\label{thm:MDP}
Under Assumptions~\ref{ass:basic}--\ref{ass:gauss}, let $\beta_n\to\infty$ with $\beta_n=o(\sqrt n)$. Then $Y_n=\frac{\sqrt n}{\beta_n}(C_n-\theta_0)$ satisfies an LDP with speed $\beta_n^2$ and good rate function $I_{\rm MDP}(x)=x^2/(2V)$.
\end{theorem}

\begin{proof}
Let $\tau_n=\lambda \beta_n/\sqrt{n}$ for fixed $\lambda\in\R$; since $\beta_n=o(\sqrt{n})$, $\tau_n\to0$.

\textbf{Step~1: CGF convergence.}

By Lemma~\ref{lem:quad} applied to the Gaussian quadratic form $nC_n$ with $\|G_n\|\le K$, using $\E C_n=\theta_0$, for $|\tau_n|\le1/(4K)$:
\[
\log\E\exp\bigl(\tau_n(nC_n-n\theta_0)\bigr)=\frac{\tau_n^2}{2}\Var(nC_n)+O(|\tau_n|^3 K\Var(nC_n)).
\]
Therefore, $\lambda \beta_n^2Y_n=\tau_n n(C_n-\theta_0)$:

\begin{align*}
\frac{1}{\beta_n^2}\log\E e^{\lambda \beta_n^2Y_n}&=\frac{1}{\beta_n^2}\log\E e^{\tau_n n(C_n-\theta_0)}\\
&=\frac{\tau_n^2}{2\beta_n^2}\Var(nC_n)+O\!\left(\frac{|\tau_n|^3Kn^2\Var(C_n)}{\beta_n^2}\right)\\
&=\frac{\lambda^2}{2}\,n\Var(C_n)+O\!\left(\frac{|\lambda|^3\beta_n}{\sqrt n}\,K\,n\Var(C_n)\right)\\
&\longrightarrow\frac{\lambda^2V}{2}.
\end{align*}

since $n\Var(C_n)\to V$ and $\beta_n/\sqrt{n}\to0$.

\textbf{Step~2: Gärtner--Ellis.}

The limit $\Phi(\lambda)=\lambda^2V/2$ is finite everywhere, real-analytic, and strictly convex. By the Gärtner--Ellis theorem (Theorem~\ref{thm:GE}), $(Y_n)$ satisfies the LDP at speed $\beta_n^2$ with good convex rate function $I_{\rm MDP}(x)=\sup_\lambda\{\lambda x-\lambda^2V/2\}=x^2/(2V)$.

\end{proof}

\begin{theorem}[MDP for bounded-mesh designs]\label{thm:MDPgen}
Under Assumptions~\ref{ass:basic}--\ref{ass:gauss}, let the two (deterministic) observation grids have mesh $\le K_0/n$, and assume that each interval of one grid meets at most $K_0$ intervals of the other. Suppose $n\Var(C_n)\to V\in(0,\infty)$. Then the conclusion of Theorem~\ref{thm:MDP} holds for every $\beta_n\to\infty$ with $\beta_n=o(\sqrt n)$.
\end{theorem}

\begin{proof}
Write $\Delta_iX_1=\langle u_i,\gv\rangle$, $\Delta_jX_2=\langle v_j,\gv\rangle$ for a standard Gaussian vector $\gv$ and deterministic vectors $u_i,v_j$. The $u_i$ are mutually orthogonal (independent increments over disjoint intervals) with $\|u_i\|^2\le\overline\sigma^2K_0/n$, and likewise the $v_j$. Let $O$ be the set of overlapping pairs, $d_i\le K_0$ the number of $j$ with $(i,j)\in O$, and $d'_j\le K_0$ the number of $i$ with $(i,j)\in O$. By Cauchy--Schwarz,
\[
|nC_n|\le n\Bigl(\sum_id_i\langle u_i,\gv\rangle^2\Bigr)^{1/2}\Bigl(\sum_jd'_j\langle v_j,\gv\rangle^2\Bigr)^{1/2}\le n\cdot\frac{K_0^2\overline\sigma^2}{n}\|\gv\|^2,
\]
because $\sum_i\langle u_i,\gv\rangle^2\le\max_i\|u_i\|^2\|\gv\|^2$ by orthogonality. Hence $nC_n=\gv^{\mathsf T}G_n\gv$ with $\|G_n\|\le K':=K_0^2\overline\sigma^2$. The cumulant expansion used in Theorem~\ref{thm:MDP} then gives
\[
 \frac1{\beta_n^2}\log\E e^{\lambda \beta_n^2Y_n}
 \longrightarrow \frac{\lambda^2V}{2}
 \qquad(\lambda\in\mathbb R),
\]
because $n\Var(C_n)\to V$ and $\beta_n/\sqrt n\to0$. The G\"artner--Ellis theorem directly yields the stated LDP.
\end{proof}

\begin{remark}[Cram{\'e}r range]\label{rem:range}
The logarithmic MDP of Theorem~\ref{thm:MDP} holds for every $\beta_n=o(\sqrt n)$. A relative Gaussian-tail approximation would require a separate Cram\'er-type result and would naturally involve $V_n=n\Var(C_n)$; replacing $V_n$ by $V$ would additionally require, for example, $\beta_n^2|V_n-V|\to0$. With $\delta_n=\beta_nx/\sqrt n$ and fixed $x>0$, the range $\beta_n\ll n^{1/6}$ is equivalent to $\delta_n\ll n^{-1/3}$. Beyond this range, higher-order cumulants may invalidate a relative approximation, whereas the logarithmic MDP retains the quadratic rate $x^2/(2V)$ for all $\beta_n=o(\sqrt n)$. A nonquadratic rate appears at the LDP scale $\beta_n\asymp\sqrt n$. For constant coefficients the relevant cumulants are given in Proposition~\ref{prop:domain}(b); for time-varying coefficients, integrated odd-order cumulants may cancel, while the fourth cumulant remains positive under the standing assumptions.
\end{remark}

%=====================================================================
\section{Large deviations for the even--odd design}\label{sec:LDP}
%=====================================================================

\subsection{The symbol determinant}

\emph{Meaning of $\omega$.} For constant coefficients the vector $(U_i,V_i)_{i}$ is a stationary Gaussian sequence indexed by the observation index $i$, and $nC_n$ is a quadratic form whose matrix is (block) Toeplitz: its entries depend only on the lag $i-j$. Such matrices are diagonalized asymptotically by the Fourier modes $(e^{ik\omega})_k$, and their \emph{symbol} is the Fourier series of the lag coefficients, a function of the frequency $\omega\in[0,2\pi]$; Theorem~\ref{thm:szego} then turns $\frac1n\log\det$ into an average over $\omega$. Thus $\omega$ has no meaning in the time variable $t\in[0,1]$: it is the frequency conjugate to the integer index $i$, with $\omega=0$ corresponding to fluctuations that vary slowly from one observation to the next and $\omega=\pi$ to fluctuations that alternate in sign. In the present design the symbol of the covariance is $\Sigma(\omega)$ (Lemma~\ref{lem:det}), where $\tfrac12\sigma_1\sigma_2\rho(1+e^{-i\omega})$ encodes the two overlaps $\Cov(U_i,V_{i-1})=\Cov(U_i,V_i)=\tfrac12\sigma_1\sigma_2\rho$; and since $T_i=U_i(V_{i-1}+V_i)$, the two-tap filter $V\mapsto V_{i-1}+V_i$ has transfer function $1+e^{i\omega}$, whence
\[
q(\omega)=1+\cos\omega=\tfrac12\,|1+e^{i\omega}|^2 .
\]
For time-dependent coefficients $t$ labels the (slowly varying) local coefficients and $\omega$ the local frequency, and the cumulant generating function is an average over both variables (Theorem~\ref{thm:LDP}). For instance, for $\rho\ge-\frac12$ the boundary $\theta_+$ of the domain is reached at $\omega=0$ ($q=2$): the cheapest way to produce a large value of $C_n$ is a smooth, low-frequency co-movement of the increments.

For $t\in[0,1]$ and $\omega\in[0,2\pi]$, $q(\omega)=1+\cos\omega\in[0,2]$ and
\begin{equation}\label{eq:D}
D_t(\theta,\omega)=\big(1-\theta \sigma_1(t)\sigma_2(t)\rho(t) q(\omega)\big)^2-2\sigma_1(t)^2\sigma_2(t)^2\,\theta^2q(\omega).
\end{equation}

\begin{lemma}[Symbol]\label{lem:det}
Assume that the coefficients $\sigma_1,\sigma_2,\rho$ of the model~\eqref{eq:model} do not depend on $t$ (or are frozen at a fixed time $t$). Then $\det\big(I-2\theta\Sigma(\omega)H(\omega)\big)=D(\theta,\omega)$, where $\Sigma(\omega)$, the symbol of the covariance of $(U_i,V_i)_i$, and $H(\omega)$, the symbol of the quadratic form $nC_n$, are
\[
\Sigma(\omega)=\begin{pmatrix}\sigma_1^2&\tfrac12\sigma_1\sigma_2\rho\,(1+e^{-i\omega})\\[1mm]\tfrac12\sigma_1\sigma_2\rho\,(1+e^{i\omega})&\sigma_2^2\end{pmatrix},\qquad
H(\omega)=\frac12\begin{pmatrix}0&1+e^{-i\omega}\\1+e^{i\omega}&0\end{pmatrix}.
\]
\end{lemma}
\begin{proof}
For any $2\times2$ matrix $M$, $\det(I-M)=1-\tr M+\det M$. We apply this with $M=2\theta\Sigma(\omega)H(\omega)$, and use $|1+e^{i\omega}|^2=(1+e^{i\omega})(1+e^{-i\omega})=2+2\cos\omega=2q(\omega)$.

\textbf{Trace.} A direct matrix multiplication gives
\[
\Sigma(\omega)H(\omega)=\frac12\begin{pmatrix}\tfrac12\sigma_1\sigma_2\rho\,|1+e^{i\omega}|^2&\sigma_1^2(1+e^{-i\omega})\\[1mm]\sigma_2^2(1+e^{i\omega})&\tfrac12\sigma_1\sigma_2\rho\,|1+e^{i\omega}|^2\end{pmatrix}
\]
so that $\tr(2\theta\Sigma H)=2\theta\,\sigma_1\sigma_2\rho\,q(\omega)$.

\textbf{Determinant.} By multiplicativity of the determinant,
\begin{align*}
\det\Sigma&=\sigma_1^2\sigma_2^2-\tfrac14\sigma_1^2\sigma_2^2\rho^2|1+e^{i\omega}|^2=\sigma_1^2\sigma_2^2\big(1-\tfrac12\rho^2q\big),\\
\det H&=-\tfrac14|1+e^{i\omega}|^2=-\tfrac{q}{2},\\
\det(2\theta\Sigma H)&=4\theta^2\det\Sigma\,\det H=-\theta^2\sigma_1^2\sigma_2^2\,q\,(2-\rho^2q).
\end{align*}

\textbf{Assembly.}
\[
\begin{split}
\det(I-2\theta\Sigma H)&=1-2\theta\sigma_1\sigma_2\rho\,q-2\theta^2\sigma_1^2\sigma_2^2\,q+\theta^2\sigma_1^2\sigma_2^2\rho^2q^2\\
&=\big(1-\theta\sigma_1\sigma_2\rho\,q\big)^2-2\sigma_1^2\sigma_2^2\theta^2q=D(\theta,\omega).
\end{split}
\]
\end{proof}

\begin{proposition}[Domain, closed form, cumulants]\label{prop:domain}
Let $\sigma_1,\sigma_2>0$ and $\rho\in[-1,1]$ be constants.
\begin{enumerate}[label=(\alph*),leftmargin=2em]
\item $\mathcal D:=\{\theta:\, D(\theta,\omega)>0\ \forall\omega\}=(\theta_-,\theta_+)$ where
\[
\theta_+=\begin{cases}\dfrac1{2\sigma_1\sigma_2\,(1+\rho)},&\rho\ge-\tfrac12,\\[2mm]\dfrac{2|\rho|}{\sigma_1\sigma_2},&\rho<-\tfrac12,\end{cases}\quad
\theta_-=\begin{cases}-\dfrac1{2\sigma_1\sigma_2\,(1-\rho)},&\rho\le\tfrac12,\\[2mm]-\dfrac{2\rho}{\sigma_1\sigma_2},&\rho>\tfrac12.\end{cases}
\]
\item $\Lambda_0(\theta):=-\frac1{4\pi}\int_0^{2\pi}\log D(\theta,\omega)\dd\omega$ is real-analytic, strictly convex on $\mathcal D$, with cumulants
\begin{align*}
\kappa_1&=\sigma_1\sigma_2\,\rho,&\kappa_2&=(\sigma_1\sigma_2)^2\big(2+\tfrac32\rho^2\big),\\
\kappa_3&=(\sigma_1\sigma_2)^3\big(18\rho+5\rho^3\big),&\kappa_4&=(\sigma_1\sigma_2)^4\big(36+180\rho^2+\tfrac{105}4\rho^4\big),\\
\kappa_5&=(\sigma_1\sigma_2)^5\big(1200\rho+2100\rho^3+189\rho^5\big).
\end{align*}
More generally, for every $m\ge1$,
\begin{equation}\label{eq:kappa-general}
\kappa_m=(m-1)!\,(\sigma_1\sigma_2)^m\sum_{j=0}^{\lfloor m/2\rfloor}\binom m{2j}\,2^j\rho^{m-2j}\,\mu_{m-j},\qquad\mu_r:=\frac1{2\pi}\int_0^{2\pi}q(\omega)^r\dd\omega=\frac{1}{2^r}\binom{2r}r .
\end{equation}
\item (Closed form.) For $\rho\ne0$ and $\theta\in\mathcal D\setminus\{0\}$, let $q_1,q_2$ be the roots (in $q$) of $\theta^2\sigma_1^2\sigma_2^2\rho^2 q^2-2\theta(\sigma_1\sigma_2\rho+\sigma_1^2\sigma_2^2\theta)q+1=0$ and $z_i$ the root of $z+z^{-1}=2(1-q_i)$ with $|z_i|\ge1$. Then
\begin{equation}\label{eq:Lambda-roots}
\Lambda_0(\theta)=-\frac12\log\Big(\frac{\theta^2\sigma_1^2\sigma_2^2\rho^2}4\,|z_1z_2|\Big).
\end{equation}
\item (Steepness.) $\Lambda_0'(\theta)\to\pm\infty$ as $\theta\to\theta_\pm$; more precisely $\Lambda_0'(\theta)\asymp(\theta_+-\theta)^{-1/2}$ as $\theta\uparrow\theta_+$ if $\rho\ne-\frac12$, and $\Lambda_0'(\theta)\asymp(\theta_+-\theta)^{-3/4}$ if $\rho=-\frac12$ (symmetrically at $\theta_-$, with $\rho\neq\frac12$ and $\rho=\frac12$).
\end{enumerate}
\end{proposition}
\begin{proof}
\textbf{(a) Domain.}
Fix $q\in(0,2]$. As a function of $\theta$, $D(\theta,q)=(\sigma_1^2\sigma_2^2\rho^2 q^2-2\sigma_1^2\sigma_2^2 q)\theta^2-2\sigma_1\sigma_2\rho q\,\theta+1$ is a quadratic polynomial with $D(0,q)=1$, leading coefficient $-q(2\sigma_1^2\sigma_2^2-\sigma_1^2\sigma_2^2\rho^2 q)\le0$ (because $\rho^2\le1$ and $q\le2$) and discriminant $4\sigma_1^2\sigma_2^2\rho^2 q^2-4(\sigma_1^2\sigma_2^2\rho^2 q^2-2\sigma_1^2\sigma_2^2 q)=8\sigma_1^2\sigma_2^2 q>0$. Since $2\sigma_1^2\sigma_2^2 q-\sigma_1^2\sigma_2^2\rho^2 q^2=(\sigma_1\sigma_2\sqrt{2q}-\sigma_1\sigma_2\rho q)(\sigma_1\sigma_2\sqrt{2q}+\sigma_1\sigma_2\rho q)$, its roots are
\[
\theta_+(q)=\frac1{\sigma_1\sigma_2\sqrt{2q}+\sigma_1\sigma_2\rho q}>0,\qquad \theta_-(q)=-\frac1{\sigma_1\sigma_2\sqrt{2q}-\sigma_1\sigma_2\rho q}<0 ,
\]
and $D(\cdot,q)>0$ exactly on $(\theta_-(q),\theta_+(q))$ (if $\rho^2q=2$, which happens only for $|\rho|=1$ and $q=2$, one root is infinite and $D(\theta,2)=1-4\sigma_1\sigma_2\rho\theta$ is positive on a half-line). For $q=0$, $D\equiv1$. Hence $\mathcal D=\bigcap_{q\in(0,2]}(\theta_-(q),\theta_+(q))$ is an open interval $(\theta_-,\theta_+)$, with
\begin{align*}
\theta_+&=\frac1{\max_{0\le q\le2}h_+(q)},&h_+(q)&=\sigma_1\sigma_2\rho q+\sqrt2\,\sigma_1\sigma_2\sqrt q;\\
\theta_-&=-\frac1{\max_{0\le q\le2}h_-(q)},&h_-(q)&=\sqrt2\,\sigma_1\sigma_2\sqrt q-\sigma_1\sigma_2\rho q=h_+(q)\big|_{\rho\to-\rho}.
\end{align*}
Put $x=\sqrt q\in[0,\sqrt2]$, so that $h_+=\sigma_1\sigma_2(\rho x^2+\sqrt2x)$ and $h_+'(x)=\sigma_1\sigma_2(2\rho x+\sqrt2)$. If $\rho\ge-\frac12$, then $2\rho x\ge-x\ge-\sqrt2$, so $h_+'\ge0$, $h_+$ is nondecreasing and $\max h_+=h_+(\sqrt2)=2\sigma_1\sigma_2(1+\rho)$, i.e.\ $\theta_+=1/(2\sigma_1\sigma_2(1+\rho))$. If $\rho<-\frac12$, $h_+$ is a concave parabola in $x$ with vertex $x^*=1/(\sqrt2|\rho|)\in(0,\sqrt2)$ (so $q^*=1/(2\rho^2)\in(0,2)$), and $\max h_+=h_+(x^*)=\sigma_1\sigma_2/(2|\rho|)$, i.e.\ $\theta_+=2|\rho|/(\sigma_1\sigma_2)$. The formulas for $\theta_-$ follow by the substitution $(\theta,\rho)\mapsto(-\theta,-\rho)$, which exchanges $h_+$ and $h_-$.

\textbf{(b) Analyticity, convexity, cumulants.}
Let $\mathcal K\subset\mathcal D$ be compact. Since $D$ is a polynomial in $\theta$ and $D\ge k_{\mathcal K}>0$ on $\mathcal K\times[0,2\pi]$, there is a complex neighbourhood $\mathcal U$ of $\mathcal K$ on which $\Re D(\theta,\omega)\ge k_{\mathcal K}/2$ for all $\omega$; hence $\theta\mapsto\log D(\theta,\omega)$ (principal branch) is holomorphic on $\mathcal U$ and bounded uniformly in $\omega$, and $\Lambda_0$ extends holomorphically to $\mathcal U$ (Fubini and Morera). This gives real-analyticity of $\Lambda_0$, and differentiation under the integral sign is justified by dominated convergence. Strict convexity: $\Lambda_0''(\theta)=\frac{1}{4\pi}\int_0^{2\pi}\bigl[(\partial_\theta D/D)^2-\partial_\theta^2D/D\bigr]\dd\omega>0$, since $\partial_\theta^2D=2q(\sigma_1^2\sigma_2^2\rho^2 q-2\sigma_1^2\sigma_2^2)\le0$ (because $\rho^2q\le2$) and $D>0$, so the integrand is nonnegative and not identically zero. 

\emph{Cumulants.} Put $\alpha_\pm(\omega)=\sigma_1\sigma_2\rho q\pm\sigma_1\sigma_2\sqrt{2q}$. Then $\alpha_++\alpha_-=2\sigma_1\sigma_2\rho q$ and $\alpha_+\alpha_-=\sigma_1^2\sigma_2^2\rho^2 q^2-2\sigma_1^2\sigma_2^2 q$, so that
\begin{equation}\label{eq:D-factor}
D(\theta,\omega)=(1-\theta\alpha_+(\omega))(1-\theta\alpha_-(\omega)).
\end{equation}
Since $|\alpha_\pm|\le2\sigma_1\sigma_2(1+|\rho|)\le4\sigma_1\sigma_2$, for $|\theta|<1/(4\sigma_1\sigma_2)$ we may expand $-\frac12\log(1-\theta\alpha_\pm)=\frac12\sum_{m\ge1}\theta^m\alpha_\pm^m/m$, the series converging uniformly in $\omega$. Integrating term by term,
\[
\Lambda_0(\theta)=\frac1{2\pi}\int_0^{2\pi}\Big(-\tfrac12\log D\Big)\dd\omega=\sum_{m\ge1}\frac{\theta^m}{2m}\cdot\frac1{2\pi}\int_0^{2\pi}\big(\alpha_+^m+\alpha_-^m\big)\dd\omega .
\]
By the binomial formula, the odd powers of $\sigma_1\sigma_2\sqrt{2q}$ cancel in $\alpha_+^m+\alpha_-^m$:
$\alpha_+^m+\alpha_-^m=2\sum_{j}\binom m{2j}(\sigma_1\sigma_2\rho q)^{m-2j}(2\sigma_1^2\sigma_2^2 q)^j=2\sum_j\binom m{2j}(\sigma_1\sigma_2\rho)^{m-2j}(2\sigma_1^2\sigma_2^2)^jq^{m-j}$. Since $\kappa_m=\Lambda_0^{(m)}(0)=m!\times(\text{coefficient of }\theta^m)$, we obtain~\eqref{eq:kappa-general}. The moments $\mu_r$ follow from $q=2\cos^2(\omega/2)$ and Wallis' formula $\frac1{2\pi}\int_0^{2\pi}\cos^{2r}(\omega/2)\dd\omega=4^{-r}\binom{2r}r$; thus $\mu_0,\dots,\mu_5=1,1,\frac32,\frac52,\frac{35}8,\frac{63}8$. For instance
\begin{align*}
\kappa_2&=(\sigma_1\sigma_2)^2\big[\rho^2\mu_2+2\mu_1\big]=(\sigma_1\sigma_2)^2\big(2+\tfrac32\rho^2\big),\\
\kappa_3&=2(\sigma_1\sigma_2)^3\big[\rho^3\mu_3+6\rho\,\mu_2\big]=(\sigma_1\sigma_2)^3\big(18\rho+5\rho^3\big),\\
\kappa_4&=6(\sigma_1\sigma_2)^4\big[\rho^4\mu_4+12\rho^2\mu_3+4\mu_2\big]=(\sigma_1\sigma_2)^4\big(36+180\rho^2+\tfrac{105}4\rho^4\big),\\
\kappa_5&=24(\sigma_1\sigma_2)^5\big[\rho^5\mu_5+20\rho^3\mu_4+20\rho\,\mu_3\big]=(\sigma_1\sigma_2)^5\big(1200\rho+2100\rho^3+189\rho^5\big),
\end{align*}
which are the values stated in (b).

\textbf{(c) Closed form.}
Expanding~\eqref{eq:D}, $D(\theta,\omega)=\theta^2\sigma_1^2\sigma_2^2\rho^2 q^2-2\theta(\sigma_1\sigma_2\rho+\sigma_1^2\sigma_2^2\theta)q+1$ is a quadratic polynomial in $q=q(\omega)$ with leading coefficient $\theta^2\sigma_1^2\sigma_2^2\rho^2\ne0$; hence $D=\theta^2\sigma_1^2\sigma_2^2\rho^2(q-q_1)(q-q_2)$, where $q_1,q_2\in\mathbb C$ are its roots (real or complex conjugate). Since $D>0$ for $q\in[0,2]$ when $\theta\in\mathcal D$, no root lies in $[0,2]$. For a root $q_i$ let $w_i=q_i-1\notin[-1,1]$ and let $z_i$ be the root of $z+z^{-1}=2w_i$ with $|z_i|>1$ (the two roots are $z_i$ and $z_i^{-1}$, and $|z_i|\ne1$ because $w_i\notin[-1,1]$). The elementary identity
\[
q(\omega)-q_i=\cos\omega-\tfrac12\big(z_i+z_i^{-1}\big)=-\frac1{2z_i}\big(z_i-e^{i\omega}\big)\big(z_i-e^{-i\omega}\big)
\]
(expand the right-hand side) and Jensen's formula $\frac1{2\pi}\int_0^{2\pi}\log|z-e^{\pm i\omega}|\dd\omega=\log\max(|z|,1)$ give
\[
\frac1{2\pi}\int_0^{2\pi}\log|q(\omega)-q_i|\dd\omega=-\log(2|z_i|)+2\log|z_i|=\log\frac{|z_i|}2 .
\]
As $D>0$, $\log D=\log(\theta^2\sigma_1^2\sigma_2^2\rho^2)+\log|q-q_1|+\log|q-q_2|$, and therefore
\[
\Lambda_0(\theta)=-\frac12\Big[\log(\theta^2\sigma_1^2\sigma_2^2\rho^2)+\log\frac{|z_1|}2+\log\frac{|z_2|}2\Big]=-\frac12\log\Big(\frac{\theta^2\sigma_1^2\sigma_2^2\rho^2}4|z_1z_2|\Big).
\]
Replacing $z_i$ by $-z_i$ shows that one may equivalently define $z_i$ through $z+z^{-1}=2(1-q_i)$, as in the statement.

\textbf{(d) Steepness.}
By symmetry it suffices to treat $\theta\uparrow\theta_+$: indeed $D(\theta,\omega)$ is unchanged under $(\theta,\rho)\mapsto(-\theta,-\rho)$, so $\Lambda_0(\theta;\rho)=\Lambda_0(-\theta;-\rho)$, and this substitution exchanges $\theta_+$ and $-\theta_-$.

\emph{Step 1: reduction to one factor.} We use the factorization~\eqref{eq:D-factor}, $D=(1-\theta\alpha_+)(1-\theta\alpha_-)$ with $\alpha_\pm(\omega)=\sigma_1\sigma_2\rho q\pm\sigma_1\sigma_2\sqrt{2q}$, $q=q(\omega)$. Two facts follow from $\rho^2\le1$ and $q\le2$:
\begin{itemize}
\item $\alpha_-\le0$: indeed $\sigma_1\sigma_2\rho q\le|\sigma_1\sigma_2\rho|q\le\sigma_1\sigma_2\sqrt{2q}$, because $\rho^2q^2\le q\cdot q\le2q$;
\item $\alpha_+=h_+(q)$, where $h_+$ is the function of part (a), so that $\alpha^*:=\max_\omega\alpha_+(\omega)=\max_{[0,2]}h_+=1/\theta_+>0$.
\end{itemize}
For $\theta\in[0,\theta_+)$ both factors of $D$ are therefore positive, and differentiating $\Lambda_0(\theta)=-\frac1{4\pi}\int_0^{2\pi}\log D(\theta,\omega)\dd\omega$ under the integral sign,
\[
\Lambda_0'(\theta)=\frac1{4\pi}\int_0^{2\pi}\frac{\alpha_+(\omega)}{1-\theta\alpha_+(\omega)}\dd\omega+\frac1{4\pi}\int_0^{2\pi}\frac{\alpha_-(\omega)}{1-\theta\alpha_-(\omega)}\dd\omega=:F(\theta)+R(\theta).
\]
Since $\alpha_-\le0$ and $\theta\ge0$, $1-\theta\alpha_-\ge1$ and $|R(\theta)|\le\frac1{4\pi}\int_0^{2\pi}|\alpha_-(\omega)|\dd\omega\le\sqrt2\,\sigma_1\sigma_2$: the second term is bounded. Everything is thus decided by $F$.

\emph{Step 2: the distance to the boundary.} Write $\delta=\theta_+-\theta$ and $g(\omega)=\alpha^*-\alpha_+(\omega)\ge0$. Since $\theta_+\alpha^*=1$,
\begin{equation}\label{eq:steep-denominator}
1-\theta\alpha_+(\omega)=1-\theta\alpha^*+\theta g(\omega)=\frac{\delta}{\theta_+}+\theta\,g(\omega).
\end{equation}
The zeros of $g$ are the maximizers $\omega^*$ of $\alpha_+$; they correspond to the maximizers $q^*$ of $h_+$ found in part (a): $q^*=2$, i.e.\ $\omega^*=0$, if $\rho\ge-\frac12$, and $q^*=1/(2\rho^2)\in(0,2)$, i.e.\ $\omega^*=\pm\arccos(q^*-1)\in(0,\pi)$ up to sign, if $\rho<-\frac12$. In all cases $q^*>0$, so near $\omega^*$ the function $\alpha_+(\omega)=\sigma_1\sigma_2\rho\,q(\omega)+\sqrt2\,\sigma_1\sigma_2\,\sqrt2\,|\cos(\omega/2)|$ is $C^\infty$ (recall $\sqrt{q(\omega)}=\sqrt2|\cos(\omega/2)|$, which is smooth away from $\omega=\pi$, where $q=0$).

\emph{Step 3: local behaviour of $g$.} Put $x(\omega)=\sqrt{q(\omega)}$, so that $\alpha_+=\sigma_1\sigma_2(\rho x^2+\sqrt2x)$ as in part (a). Let $u=\omega-\omega^*$. There are constants $0<C_1\le C_2$ and $\eta>0$ such that, for $|u|\le\eta$,
\begin{equation}\label{eq:g-local}
C_1u^{2p}\le g(\omega^*+u)\le C_2u^{2p},\qquad p=\begin{cases}1,&\rho\ne-\frac12,\\2,&\rho=-\frac12,\end{cases}
\end{equation}
and $g\ge g_0>0$ outside the $\eta$-neighbourhoods of the maximizers. Indeed:
\begin{enumerate}[label=(\roman*)]
\item $\rho>-\frac12$: here $x^*=\sqrt2$ and $\frac{\dd\alpha_+}{\dd x}(\sqrt2)=\sigma_1\sigma_2\sqrt2(1+2\rho)>0$, while $\sqrt2-x(u)=\sqrt2(1-\cos\frac u2)=\frac{\sqrt2}8u^2+O(u^4)$. Hence $g(u)=\sigma_1\sigma_2\sqrt2(1+2\rho)\frac{\sqrt2}8u^2+O(u^4)=\frac{\sigma_1\sigma_2(1+2\rho)}4u^2+O(u^4)$.
\item $\rho<-\frac12$: $\alpha_+$ is a concave parabola in $x$ with vertex $x^*\in(0,\sqrt2)$, so $g=\sigma_1\sigma_2|\rho|(x-x^*)^2$ exactly; moreover $x'(\omega^*)=-\frac{\sqrt2}2\sin\frac{\omega^*}2\ne0$ because $\omega^*\in(0,\pi)$ (or its negative). Hence $g=\sigma_1\sigma_2|\rho|x'(\omega^*)^2u^2+O(u^3)$.
\item $\rho=-\frac12$: $\alpha_+=\sigma_1\sigma_2(\sqrt2x-\frac12x^2)$ has its vertex exactly at $x^*=\sqrt2$, so $g=\frac{\sigma_1\sigma_2}2(\sqrt2-x)^2=\frac{\sigma_1\sigma_2}2\big(\frac{\sqrt2}8u^2+O(u^4)\big)^2=\frac{\sigma_1\sigma_2}{64}u^4+O(u^6)$.
\end{enumerate}
In each case the leading coefficient is positive, which gives~\eqref{eq:g-local} after shrinking $\eta$. Outside the neighbourhoods $g$ is continuous and positive on a compact set, hence bounded below.

\emph{Step 4: divergence and rate.} Choose $\eta$ so small that, in addition, $\alpha_+\ge\alpha^*/2$ on the $\eta$-neighbourhoods. Fix $\theta\in[\theta_+/2,\theta_+)$. Outside the neighbourhoods, \eqref{eq:steep-denominator} gives $1-\theta\alpha_+\ge\frac{\theta_+}2g_0$, so that part of $F$ is bounded uniformly in $\theta$. On a neighbourhood, by~\eqref{eq:steep-denominator} and~\eqref{eq:g-local},
\[
\frac{\alpha^*/2}{\delta/\theta_++\theta_+C_2u^{2p}}\ \le\ \frac{\alpha_+}{1-\theta\alpha_+}\ \le\ \frac{\alpha^*}{\delta/\theta_++\tfrac{\theta_+}2C_1u^{2p}} .
\]
For constants $L_1,L_2>0$, the substitution $u=(L_1\delta/L_2)^{1/(2p)}v$ gives
\[
\begin{split}
\int_{-\eta}^{\eta}\frac{\dd u}{L_1\delta+L_2u^{2p}}&=\frac{\delta^{\frac1{2p}-1}}{L_1^{1-\frac1{2p}}L_2^{\frac1{2p}}}\int_{|v|\le\eta(L_2/(L_1\delta))^{1/(2p)}}\frac{\dd v}{1+v^{2p}}\\
&\sim\ \frac{\delta^{\frac1{2p}-1}}{L_1^{1-\frac1{2p}}L_2^{\frac1{2p}}}\int_{\R}\frac{\dd v}{1+v^{2p}}\qquad(\delta\downarrow0),
\end{split}
\]
and $\int_\R\frac{\dd v}{1+v^2}=\pi$, $\int_\R\frac{\dd v}{1+v^4}=\frac\pi{\sqrt2}$. Since there are at most two maximizers, we conclude that there are constants $0<k_1\le k_2$ such that, as $\theta\uparrow\theta_+$,
\[
k_1\,\delta^{\frac1{2p}-1}\le\Lambda_0'(\theta)\le k_2\,\delta^{\frac1{2p}-1},\qquad\text{i.e.}\quad\Lambda_0'(\theta)\asymp\begin{cases}(\theta_+-\theta)^{-1/2},&\rho\ne-\frac12,\\(\theta_+-\theta)^{-3/4},&\rho=-\frac12.\end{cases}
\]
In particular $\Lambda_0'(\theta)\to+\infty$ as $\theta\uparrow\theta_+$, and by the symmetry noted at the beginning, $\Lambda_0'(\theta)\to-\infty$ as $\theta\downarrow\theta_-$, with the exponent $-\frac34$ exactly when $\rho=\frac12$. Hence $\Lambda_0$ is steep.

\emph{Uniformity in the coefficients.} Let $\mathcal K$ be a compact set of parameters $(\sigma_1,\sigma_2,\rho)$ with $\sigma_1,\sigma_2>0$, $|\rho|\le1$ and $|\rho+\frac12|\ge\eps_1>0$. On $\mathcal K$, the quantities $\theta_+$, $\alpha^*$, the maximizers $\omega^*$ and the leading coefficients $\frac{\sigma_1\sigma_2(1+2\rho)}4$ in (i) and $\sigma_1\sigma_2|\rho|x'(\omega^*)^2$ in (ii) are continuous and bounded away from $0$ and $\infty$, so $\eta$, $g_0$, $C_1$, $C_2$, and hence $k_1,k_2$, can be chosen uniformly over $\mathcal K$ (by compactness, the Taylor remainders in (i)--(ii) are bounded uniformly). This uniformity is used in the proof of Proposition~\ref{prop:steep}.
\end{proof}

\subsection{The LDP}

For time-dependent coefficients, let $\theta_\pm(t)$ be the endpoints of Proposition~\ref{prop:domain}(a) computed with $(\sigma_1,\sigma_2,\rho)(t)$, put
\[
\Lambda_t(\theta)=-\frac1{4\pi}\int_0^{2\pi}\log D_t(\theta,\omega)\dd\omega,\qquad \mathcal D=\Big(\max_t\theta_-(t),\ \min_t\theta_+(t)\Big),
\]
\[
\Lambda(\theta)=\int_0^1\Lambda_t(\theta)\dd t\quad(\theta\in\mathcal D).
\]
By continuity of the coefficients and the explicit formulas of Proposition~\ref{prop:domain}(a), $t\mapsto\theta_\pm(t)$ are continuous, so the max and the min are attained and $\mathcal D$ is a nonempty open interval containing $0$; for $\theta\in\mathcal D$, $D_t(\theta,\omega)>0$ for all $(t,\omega)$.

\begin{theorem}[LDP, even--odd]\label{thm:LDP}
Under Assumptions~\ref{ass:basic}--\ref{ass:gauss}:
\begin{enumerate}[label=(\roman*),leftmargin=2em]
\item for $\theta\in\mathcal D$, $\lim_n\frac1n\log\E e^{\theta nC_n}=\Lambda(\theta)$;
\item $\Lambda$ is real-analytic and strictly convex on $\mathcal D$, $\Lambda'(0)=\theta_0$, $\Lambda''(0)=V$;
\item with $I(x):=\sup_{\theta\in\mathcal D}\{\theta x-\Lambda(\theta)\}$, $(C_n)$ satisfies the large deviation upper bound for every closed set $F$, $\limsup\frac1n\log\Pp(C_n\in F)\le-\inf_FI$, and the lower bound $\liminf\frac1n\log\Pp(C_n\in G)\ge-\inf_{G\cap\Lambda'(\mathcal D)}I$ for every open set $G$; if $\Lambda$ is steep, then $\Lambda'(\mathcal D)=\R$ and the full LDP holds with good rate function $I$.
\end{enumerate}
\end{theorem}
\begin{proof}
\textbf{(i) CGF limit.}
\emph{Step~1 (exact identity).}
By Lemma~\ref{lem:half} and Lemma~\ref{lem:quad}, $nC_n=\gv^\top G_n\gv$ and, whenever $2\theta\mu_k<1$ for all eigenvalues $\mu_k$ of $G_n$,
\[
\frac{1}{n}\log\E e^{\theta nC_n}=-\frac{1}{2n}\log\det(I-2\theta G_n);
\]
the expectation is $+\infty$ otherwise.

\emph{Step~2 (constant coefficients: an exact block Toeplitz structure).}
Let $\sigma_1,\sigma_2,\rho$ be constant and $S_0=\tilde\Gamma_k=\frac12\begin{psmallmatrix}\sigma_1^2&\sigma_1\sigma_2\rho\\\sigma_1\sigma_2\rho&\sigma_2^2\end{psmallmatrix}$. Group the $4n$ coordinates of $\gv$ into $n$ blocks of four: block $i$ gathers the coordinates (asset~1, asset~2) of the two halves $h_{2i-1},h_{2i}$ of $I_i$. Put $Y=\tilde{\boldsymbol\Gamma}^{1/2}\gv$, with blocks $Y^{(i)}=\sqrt n\,(M_1(h_{2i-1}),M_2(h_{2i-1}),M_1(h_{2i}),M_2(h_{2i}))^{\mathsf T}$, whose covariance is $\mathbf S=I_n\otimes S$, $S=I_2\otimes S_0$ (the blocks are independent). Let $u=(1,0,1,0)^{\mathsf T}$ and $e_2,e_4$ the second and fourth basis vectors of $\R^4$. Then $U_i=u^{\mathsf T}Y^{(i)}$ and $V_j=e_4^{\mathsf T}Y^{(j)}+e_2^{\mathsf T}Y^{(j+1)}$, with $Y^{(0)}=Y^{(n+1)}=0$ (the boundary intervals $J_0,J_n$ consist of one half-interval). Hence
\[
nC_n=\sum_{i=1}^nu^{\mathsf T}Y^{(i)}\big(e_4^{\mathsf T}Y^{(i-1)}+(e_2+e_4)^{\mathsf T}Y^{(i)}+e_2^{\mathsf T}Y^{(i+1)}\big)=Y^{\mathsf T}H_nY,
\]
and $H_n$ is block tridiagonal with $4\times4$ blocks that do not depend on $i$ and no boundary correction: $H_n=T_n(h_4)$ exactly, where $h_4(\omega)=L(\omega)^*H(\omega)L(\omega)$, $L(\omega)=\begin{psmallmatrix}1&0&1&0\\0&e^{i\omega}&0&1\end{psmallmatrix}$ and $H(\omega)$ is the $2\times2$ symbol of Lemma~\ref{lem:det} (the rows of $L$ express $(U,V)$ in terms of $Y$). Consequently $G_n=\mathbf S^{1/2}H_n\mathbf S^{1/2}=T_n(g_4)$ exactly, with the Hermitian $4\times4$ symbol $g_4(\omega)=S^{1/2}h_4(\omega)S^{1/2}$ (of rank $\le2$), and $I-2\theta G_n=T_n(I-2\theta g_4)$. By Sylvester's identity,
\[
\det(I-2\theta g_4(\omega))=\det(I-2\theta H(\omega)\,L(\omega)SL(\omega)^*)=\det(I-2\theta\Sigma(\omega)H(\omega))=D(\theta,\omega),
\]
since $L(\omega)SL(\omega)^*=\Sigma(\omega)$ is the symbol of Lemma~\ref{lem:det}. Now let $\theta$ range over a compact subset $\mathcal K$ of $\mathcal D$. The eigenvalues of $I-2s\theta g_4(\omega)$, $s\in[0,1]$, are real, continuous in $(s,\omega)$, equal to $1$ at $s=0$, and never vanish because $\det(I-2s\theta g_4)=D(s\theta,\omega)>0$ ($s\theta\in\mathcal D$, as $\mathcal D$ is an interval containing $0$). Hence they stay positive, and by compactness there is $\eps_0>0$ with $I-2\theta g_4(\omega)\ge2\eps_0I$ for all $\omega$ and $\theta\in\mathcal K$. Theorem~\ref{thm:szego} now gives $I-2\theta G_n\ge2\eps_0I$ for every $n$ (in particular the moment generating function is finite) and
\[
-\frac{1}{2n}\log\det(I-2\theta G_n)\to-\frac{1}{4\pi}\int_0^{2\pi}\log D(\theta,\omega)\,\dd\omega=\Lambda_0(\theta).
\]

\emph{Step~3 (time-dependent coefficients).}
The half-increments remain independent, so $G_n=\mathbf S_n^{1/2}T_n(h_4)\mathbf S_n^{1/2}$ with $\mathbf S_n=\mathrm{diag}(S^{(1)},\dots,S^{(n)})$, $S^{(i)}=\mathrm{diag}(\tilde\Gamma_{2i-1},\tilde\Gamma_{2i})$: $G_n$ is block tridiagonal, with $4\times4$ blocks $G_{ij}$, $\|G_{ij}\|\le K$. Fix a compact $\mathcal K\subset\mathcal D=(\max_t\theta_-(t),\min_t\theta_+(t))$ and $\theta\in\mathcal K$, and let $M=I-2\theta G_n$. Let $\varpi_m$ be the modulus of continuity of $(\sigma_1,\sigma_2,\rho)$ at scale $2/m$. If the coefficients are frozen at $t_*$, the matrices $S^{(i)}$ are replaced by $S_*$ and, since $\|H_1^{1/2}-H_2^{1/2}\|\le\|H_1-H_2\|^{1/2}$ for $H_1,H_2\succeq0$, a window of $N$ consecutive blocks within time-distance $2/m$ of $t_*$ is modified by at most $C\varpi_m^{1/2}$ in operator norm. By Step~2 (the constants $\eps_0$ being uniform over $t_*\in[0,1]$ and $\theta\in\mathcal K$ by compactness), the frozen window matrices satisfy $T_N(I-2\theta g_4^*)\ge2\eps_0I$.

\emph{Positivity of $M$ by localization.} We show that $M=I-2\theta G_n\succeq\frac{\eps_0}2I$ for $m\ge m_0$ and $n\ge n_0(m)$; this proceeds in four steps. Below, $x=(x_i)_{1\le i\le n}$ with $x_i\in\R^4$ (one $4$-vector per block), and $M_{ij}$ denotes the $(i,j)$ block of $M$; since $G_n$ is block tridiagonal, $M_{ij}=0$ for $|i-j|\ge2$, and $\|M_{ij}\|=2|\theta|\|G_{ij}\|\le2|\theta|K$ for $i\ne j$.

\smallskip
\noindent(i) \emph{Partition of unity.} Let $\psi(u)=\cos(\pi u/2)$ for $|u|\le1$, $\psi(u)=0$ otherwise, and $\phi_\nu(i)=\psi(mi/n-\nu)$, $\nu=0,\dots,m$. If $u=mi/n\in[k,k+1]$, only $\nu=k,k+1$ contribute and $\sum_\nu\phi_\nu(i)^2=\cos^2\frac{\pi(u-k)}2+\cos^2\frac{\pi(u-k-1)}2=\cos^2\frac{\pi(u-k)}2+\sin^2\frac{\pi(u-k)}2=1$. The function $\phi_\nu$ is supported on the window $W_\nu=\{i:|mi/n-\nu|<1\}$, which has at most $2n/m+1$ blocks and lies in a time interval of length $2/m$; since $|\psi'|\le\pi/2$, $|\phi_\nu(i)-\phi_\nu(i+1)|\le\frac{\pi m}{2n}$; and for each pair $(i,i+1)$ at most three indices $\nu$ have $\phi_\nu(i)\ne0$ or $\phi_\nu(i+1)\ne0$.

\smallskip
\noindent(ii) \emph{Localization identity (IMS formula).} From $\phi_\nu(i)\phi_\nu(j)=\frac12\big(\phi_\nu(i)^2+\phi_\nu(j)^2\big)-\frac12\big(\phi_\nu(i)-\phi_\nu(j)\big)^2$ and (i), $\sum_\nu\phi_\nu(i)\phi_\nu(j)=1-\frac12\sum_\nu(\phi_\nu(i)-\phi_\nu(j))^2$. Inserting this in $x^{\mathsf T}Mx=\sum_{i,j}x_i^{\mathsf T}M_{ij}x_j$, and noting that the correction vanishes for $i=j$,
\[
x^{\mathsf T}Mx=\sum_\nu(\phi_\nu x)^{\mathsf T}M(\phi_\nu x)+\frac12\sum_{|i-j|=1}\Big[\sum_\nu(\phi_\nu(i)-\phi_\nu(j))^2\Big]x_i^{\mathsf T}M_{ij}x_j ,
\]
where $(\phi_\nu x)_i=\phi_\nu(i)x_i$.

\smallskip
\noindent(iii) \emph{The error term.} By (i), the bracket is at most $3\big(\frac{\pi m}{2n}\big)^2$; with $\|M_{ij}\|\le2|\theta|K$ and $\sum_{|i-j|=1}|x_i||x_j|\le2\|x\|^2$, the last sum is bounded in modulus by $\frac{3\pi^2}2|\theta|K\big(\frac mn\big)^2\|x\|^2$.

\smallskip
\noindent(iv) \emph{The main term.} The vector $\phi_\nu x$ is supported on $W_\nu$, so $(\phi_\nu x)^{\mathsf T}M(\phi_\nu x)=y_\nu^{\mathsf T}M_{W_\nu}y_\nu$, where $y_\nu$ is the restriction of $\phi_\nu x$ to $W_\nu$ and $M_{W_\nu}=I-2\theta G_{W_\nu}$ is the principal submatrix of $M$ on $W_\nu$. Let $t_\nu=\nu/m$ be the center of the window and $G^{\rm const}_{W_\nu}=T_{|W_\nu|}(g_4^{(t_\nu)})$ the matrix of Step~2 with coefficients frozen at $t_\nu$. Since $G_{W_\nu}=\mathbf S_{W}^{1/2}T_{|W_\nu|}(h_4)\mathbf S_{W}^{1/2}$ and $G^{\rm const}_{W_\nu}=\mathbf S_{*}^{1/2}T_{|W_\nu|}(h_4)\mathbf S_{*}^{1/2}$, with $\mathbf S_W$ the block-diagonal matrix of the $S^{(i)}$, $i\in W_\nu$, and $\mathbf S_*$ its frozen version,
\[
\begin{split}
\|G_{W_\nu}-G^{\rm const}_{W_\nu}\|&\le\|T(h_4)\|\big(\|\mathbf S_W^{1/2}\|+\|\mathbf S_*^{1/2}\|\big)\|\mathbf S_W^{1/2}-\mathbf S_*^{1/2}\|\\
&\le C\max_{i\in W_\nu}\|S^{(i)}-S_*\|^{1/2}\le C\varpi_m^{1/2},
\end{split}
\]
using $\|T(h_4)\|\le\|h_4\|_\infty$ (Theorem~\ref{thm:szego}), $\|H_1^{1/2}-H_2^{1/2}\|\le\|H_1-H_2\|^{1/2}$ for $H_1,H_2\succeq0$, and $\|S^{(i)}-S_*\|\le C\varpi_m$ because $S^{(i)}=\mathrm{diag}(\tilde\Gamma_{2i-1},\tilde\Gamma_{2i})$ with $\tilde\Gamma_k=n\int_{h_k}\begin{psmallmatrix}\sigma_1(t)^2&\sigma_1(t)\sigma_2(t)\rho(t)\\\sigma_1(t)\sigma_2(t)\rho(t)&\sigma_2(t)^2\end{psmallmatrix}\dd t$ and $h_k$ lies within time distance $2/m$ of $t_\nu$. By Step~2 (Theorem~\ref{thm:szego} applied to the frozen symbol), $I-2\theta G^{\rm const}_{W_\nu}\succeq2\eps_0I$, uniformly in $t_\nu\in[0,1]$ and $\theta\in\mathcal K$. Hence $M_{W_\nu}\succeq(2\eps_0-2|\theta|C\varpi_m^{1/2})I\succeq\eps_0I$ for $m\ge m_0$, and by (i)
\[
\sum_\nu(\phi_\nu x)^{\mathsf T}M(\phi_\nu x)\ge\eps_0\sum_\nu\|\phi_\nu x\|^2=\eps_0\sum_i\Big(\sum_\nu\phi_\nu(i)^2\Big)|x_i|^2=\eps_0\|x\|^2 .
\]

\smallskip
\noindent\emph{Conclusion.} By (ii)--(iv), $x^{\mathsf T}Mx\ge\big(\eps_0-\frac{3\pi^2}2|\theta|K(m/n)^2\big)\|x\|^2\ge\frac{\eps_0}2\|x\|^2$ for $m\ge m_0$ and $n\ge n_0(m)$; and $M\preceq(1+2|\theta|K)I$ because $\|G_n\|\le K$. Thus $\frac{\eps_0}2I\preceq M\preceq(1+2|\theta|K)I$; in particular all eigenvalues of $2\theta G_n$ are $<1$ and the moment generating function is finite.

\emph{Decoupling.} Cut the block indices into $m$ consecutive groups of $\approx n/m$ blocks, with diagonal blocks $M_\nu$ ($\nu$ now indexes groups). Consecutive groups are coupled by a single $4\times4$ block, so the coupling has rank $\le r_0:=4$, and Lemma~\ref{lem:decouple} yields
\[
\Bigl|\log\det M-\sum_{\nu=1}^m\log\det M_\nu\Bigr|\le2(m-1)r_0\log\frac{2(1+2|\theta|K)}{\eps_0}=O_m(1).
\]
Let $M_\nu^{\rm const}$ be the constant-coefficient matrix with the coefficients frozen at the left end of the time interval of group $\nu$. By the above, $\|M_\nu-M_\nu^{\rm const}\|\le C\varpi_m^{1/2}$ and both matrices are $\ge\frac{\eps_0}2I$; since $\log\det$ is Lipschitz on $\{M\ge\frac{\eps_0}2I\}$ with constant $2\eps_0^{-1}$ per dimension, $|\log\det M_\nu-\log\det M_\nu^{\rm const}|\le C\eps_0^{-1}(n/m)\varpi_m^{1/2}$. By Step~2 applied to each group (of $n/m\to\infty$ blocks), $-\frac1{2n}\log\det M_\nu^{\rm const}\to\frac1m\Lambda_{t_\nu}(\theta)$. Letting first $n\to\infty$ and then $m\to\infty$ (the error is $O(\varpi_m^{1/2})\to0$, and the Riemann sums converge because $t\mapsto\Lambda_t(\theta)$ is continuous),
\[
\lim_{n\to\infty}\frac1n\log\E e^{\theta nC_n}=\int_0^1\Lambda_t(\theta)\,\dd t=\Lambda(\theta),\qquad\theta\in\mathcal K,
\]
and $\mathcal K$ is an arbitrary compact subset of $\mathcal D$.

\textbf{(ii) Properties.}
Real-analyticity of $\Lambda$ follows as in Proposition~\ref{prop:domain}(b): on a compact subset of $\mathcal D$, $D_t(\theta,\omega)$ is bounded below uniformly in $(t,\omega)$, so $\log D_t(\cdot,\omega)$ extends holomorphically to a complex neighbourhood independent of $(t,\omega)$, with a uniform bound. Strict convexity follows from that of each $\Lambda_t$ (Proposition~\ref{prop:domain}(b)) and differentiation under the integral sign. $\Lambda'(0)=\int_0^1\Lambda_t'(0)\,\dd t=\int_0^1 \sigma_1(t)\sigma_2(t)\rho(t)\,\dd t=\theta_0$; $\Lambda''(0)=\int_0^1\kappa_2(t)\,\dd t=V$.

\textbf{(iii) LDP.}
\emph{Exponential tightness.} By Proposition~\ref{prop:LM} with $x=Mn$, $M>0$ arbitrary, $\Pp(|C_n-\theta_0|>L)\le2e^{-Mn}$ for $L=L(M)=\sup_nV_n^{1/2}\sqrt{2M}+2KM$ and all $n$, so the family is exponentially tight at speed $n$.

\emph{Upper and lower bounds.} By (i) and (ii), the hypotheses of Lemma~\ref{lem:localGE} hold with $d=1$, $v_n=n$, $Z_n=C_n$ and $\mathcal O=\mathcal D$ (an open interval containing $0$ on which $\Lambda$ is finite and differentiable). Part~(a) of that lemma gives the upper bound for closed sets with rate $I=\sup_{\theta\in\mathcal D}\{\theta x-\Lambda(\theta)\}$ (exponential tightness is also obtained directly above), and part~(b) gives the lower bound $-\inf_{G\cap\Lambda'(\mathcal D)}I$ for open $G$. Concretely, if $x=\Lambda'(\theta)$ with $\theta\in\mathcal D$ (such a $\theta$ is unique since $\Lambda'$ is strictly increasing), the proof of Lemma~\ref{lem:localGE}(b) tilts the law of $C_n$ by $e^{n\theta C_n}/\E e^{n\theta C_n}$; under the tilted laws, $C_n$ concentrates at $x$ exponentially fast, and undoing the tilt gives $\liminf_n\frac1n\log\Pp(|C_n-x|<\eps)\ge-I(x)-|\theta|\eps$.

\emph{Steep case.} If $\Lambda$ is steep, then $\Lambda'$ is a continuous increasing bijection from $\mathcal D$ onto $\R$ (it tends to $\pm\infty$ at the endpoints), so $\Lambda'(\mathcal D)=\R$ and the full LDP holds (Lemma~\ref{lem:localGE}(c)). (No claim is made on $\E e^{\theta nC_n}$ for $\theta\notin\mathcal D$; the arguments above do not need it.)
\end{proof}

\begin{proposition}[Steepness criterion]\label{prop:steep}
Assume that $\rho(t)\ne-\frac12$ whenever $\theta_+(t)=\theta_+^*:=\min_t\theta_+(t)$. Then $\Lambda'(\theta)\to+\infty$ as $\theta\uparrow\theta_+^*$ if and only if
$\int_0^1(\theta_+(t)-\theta_+^*)^{-1/2}\dd t=+\infty$.
The same criterion holds at $\theta_-^*=\max_t\theta_-(t)$ (with $\rho(t)\ne\frac12$ where $\theta_-(t)=\theta_-^*$), and $\Lambda$ is steep if and only if both hold.
Constant coefficients are always steep, including the critical cases excluded from the criterion above; if $\theta_+$ is of class $C^2$ in a neighborhood of an interior minimum point $t_0$ (for instance if the coefficients are $C^2$ there and $\rho(t_0)\ne-\frac12$), the integral of the criterion diverges, so that $\Lambda'(\theta)\to+\infty$ as $\theta\uparrow\theta_+^*$; if $\theta_+$ attains its minimum only at an endpoint, where it is differentiable with nonzero derivative, the integral is finite, $\Lambda'$ stays bounded as $\theta\uparrow\theta_+^*$, and $\Lambda$ is not steep.
\end{proposition}
\begin{proof}
Differentiation under the integral sign, as in Theorem~\ref{thm:LDP}(ii), gives
\[
\Lambda'(\theta)=\int_0^1\Lambda_t'(\theta)\,\dd t.
\]
Monotone convergence will be used below only as $\theta\uparrow\theta_+^*$.

\emph{Uniform estimate.} By Proposition~\ref{prop:domain}(d), and since the constants in its proof depend continuously on $(\sigma_1,\sigma_2,\rho)(t)$, there is a neighborhood $\mathcal N$ of $\{t:\theta_+(t)=\theta_+^*\}$ on which $\rho(t)\ne-\frac12$ and constants $0<C_1\le C_2$ such that, uniformly in $t\in\mathcal N$ and $\theta<\theta_+(t)$ close to $\theta_+(t)$,
$C_1(\theta_+(t)-\theta)^{-1/2}\le\Lambda_t'(\theta)\le C_2(\theta_+(t)-\theta)^{-1/2}$.
Outside $\mathcal N$, $\theta_+(t)-\theta_+^*$ is bounded away from $0$ and $\Lambda_t'(\theta)$ is bounded uniformly for $\theta\le\theta_+^*$. Therefore, as $\theta\uparrow\theta_+^*$,
\[
C_1J(\theta)-C\le\Lambda'(\theta)\le C_2J(\theta)+C,\qquad J(\theta):=\int_{\mathcal N}(\theta_+(t)-\theta)^{-1/2}\,\dd t.
\]
By monotone convergence the integral tends to $\int_{\mathcal N}(\theta_+(t)-\theta_+^*)^{-1/2}\dd t\in(0,\infty]$, which is $+\infty$ if and only if $\int_0^1(\theta_+(t)-\theta_+^*)^{-1/2}\dd t=+\infty$; and when it is finite, $(\theta_+(t)-\theta)^{-1/2}\le(\theta_+(t)-\theta_+^*)^{-1/2}$ keeps $\Lambda'$ bounded. The case of $\theta_-^*$ is symmetric.

\emph{Constant coefficients:} $\theta_+(t)\equiv\theta_+^*$, and Proposition~\ref{prop:domain}(d) gives $\Lambda'(\theta)\asymp(\theta_+^*-\theta)^{-1/2}$ or $(\theta_+^*-\theta)^{-3/4}$ (for $\rho=-\frac12$), in both cases $\to\infty$, and likewise at $\theta_-^*$: steep.

\emph{Interior minimum at $t_0$, $\theta_+$ of class $C^2$ near $t_0$:} then $\theta_+'(t_0)=0$, and Taylor's formula gives $\theta_+(t)\le\theta_+^*+\alpha(t-t_0)^2$ near $t_0$ with $\alpha=1+\frac12\max|\theta_+''|$ (the maximum over a neighborhood of $t_0$), and $\int_{t_0-\varepsilon}^{t_0+\varepsilon}(\theta_+(t)-\theta_+^*)^{-1/2}\,\dd t\ge\alpha^{-1/2}\int_{-\varepsilon}^{\varepsilon}\frac{\dd u}{|u|}=+\infty$: steep.

\emph{Endpoint minimum with nonzero slope:} $\theta_+(t)\ge\theta_+^*+L_0(1-t)$ for $t$ near $1$. Since the contribution away from the endpoint is bounded,
\[
\int_0^1(\theta_+(t)-\theta_+^*)^{-1/2}\,\dd t
\le C+L_0^{-1/2}\int_{1-\varepsilon}^1(1-t)^{-1/2}\,\dd t<\infty,
\]
so the endpoint is not steep.
\end{proof}

\begin{remark}[Non-periodic deterministic grids]\label{rem:nonperiodic}
Let the two grids be deterministic, with mesh $\le K_0/n$ and such that each interval of one grid meets at most $K_0$ intervals of the other, as in Theorem~\ref{thm:MDPgen}, and let Assumptions~\ref{ass:basic}--\ref{ass:gauss} hold.

(a) \emph{What always holds.} By the proof of Theorem~\ref{thm:MDPgen}, $nC_n=\gv^{\mathsf T}G_n\gv$ with $\|G_n\|\le K'=K_0^2\overline\sigma^2$, and $\E C_n=\theta_0$ (Proposition~\ref{prop:unbiased}). Moreover, by the Isserlis formula (Lemma~\ref{lem:isserlis}), writing $O$ for the set of overlapping pairs,
\[
\begin{split}
\Var(C_n)=\sum_{(i,j),(i',j')\in O}\Big[&\Cov(\Delta_iX_1,\Delta_{i'}X_1)\Cov(\Delta_jX_2,\Delta_{j'}X_2)\\
&+\Cov(\Delta_iX_1,\Delta_{j'}X_2)\Cov(\Delta_jX_2,\Delta_{i'}X_1)\Big].
\end{split}
\]
The first product vanishes unless $(i',j')=(i,j)$, and is then at most $\overline\sigma^4|I_i||J_j|$; the second is at most $\overline\sigma^4|I_i\cap J_{j'}|\,|J_j\cap I_{i'}|$. Since all intervals have length $\le K_0/n$ and each interval meets at most $K_0$ intervals of the other grid, summing first over $j$ and $i'$ and then over the pieces $I_i\cap J_{j'}$ (whose lengths add up to $1$) gives $\Var(C_n)\le CK_0^3/n$, so $\|G_n\|_F^2=\frac12\Var(nC_n)\le Cn$. Hence the concentration inequality of Proposition~\ref{prop:LM} holds with $K$ replaced by $K'$ and $V_n$ by $n\Var(C_n)$, and $C_n$ is exponentially tight at speed $n$. Writing $\Lambda_n(\theta)=\frac1n\log\E e^{\theta nC_n}=-\frac1{2n}\log\det(I-2\theta G_n)$ and using $|-\frac12\log(1-2u)-u|\le2u^2$ for $|u|\le\frac14$, we get $|\Lambda_n(\theta)-\theta\theta_0|\le\frac2n\theta^2\|G_n\|_F^2\le C\theta^2$ for $|\theta|\le1/(4K')$. The convex functions $\Lambda_n$ are thus uniformly bounded on this interval, hence equi-Lipschitz on its compact subintervals, and every subsequence has a further subsequence along which $\Lambda_n\to\tilde\Lambda$ locally uniformly. Along such a subsequence the upper bound of Lemma~\ref{lem:localGE}(a) holds with $\tilde\Lambda$ (its proof does not use differentiability), and the lower bound of Lemma~\ref{lem:localGE}(b) holds at every point $\tilde\Lambda'(\theta)$ where $\tilde\Lambda$ is differentiable.

(b) \emph{Locally periodic grids.} Suppose that, locally around each time $t$, the pair of grids is at scale $1/n$ the shifted design of Proposition~\ref{prop:shift} with lag $s(t)$, where $s:[0,1]\to[s_0,1-s_0]$ is continuous for some $s_0>0$ (for instance, $X_2$ observed at $(j+s(j/n))/n$ with $s$ Lipschitz). Freezing both the coefficients and the lag on windows of length $1/m$, the localization and decoupling argument of Step~3 of the proof of Theorem~\ref{thm:LDP} should apply, once the exact block-Toeplitz structure of the frozen shifted designs is written out, because the window matrices depend continuously on $s$ through the covariances $\varsigma^{(s)}_{ii}=(1-s)\sigma_1\sigma_2\rho$, $\varsigma^{(s)}_{i,i-1}=s\sigma_1\sigma_2\rho$; it should give $\Lambda(\theta)=\int_0^1\Lambda^{(s(t))}_t(\theta)\dd t$ with $\Lambda^{(s)}_t(\theta)=-\frac1{4\pi}\int_0^{2\pi}\log D^{(s)}_t(\theta,\omega)\dd\omega$, and the conclusions of Theorem~\ref{thm:LDP} would follow, the domain and steepness analysis of Proposition~\ref{prop:domain} being redone for $D^{(s)}$. We do not write out the details, and this is not claimed as a theorem (see (P3)).

(c) \emph{No LDP in general.} Without stabilization of the local pattern, $\Lambda_n$ need not converge. For instance, if the grids are synchronous for even $n$ and even--odd for odd $n$, then $\Lambda_n''(0)=n\Var(C_n)$ converges to $\int_0^1\sigma_1^2\sigma_2^2(1+\rho^2)\dd t$ along even $n$ and to $V=\int_0^1\sigma_1^2\sigma_2^2(2+\frac32\rho^2)\dd t$ along odd $n$. If an LDP with a good rate function $I$ held at speed $n$, Varadhan's lemma \citep[Thm.~4.3.1]{DemboZeitouni1998}, applicable since $\sup_n\Lambda_n(\gamma\theta)<\infty$ for some $\gamma>1$ and $|\theta|$ small, would force $\Lambda_n(\theta)\to\sup_x\{\theta x-I(x)\}$ for all small $\theta$; but the bound of (a) holds verbatim for complex $\theta$ with $|\theta|\le1/(4K')$, so the $\Lambda_n$ are analytic and uniformly bounded on this disc, and by Vitali's theorem pointwise convergence on a real interval implies locally uniform convergence of all derivatives; in particular $\Lambda_n''(0)$ would converge, which is not the case. (We expect, but do not prove, that a deterministic pattern whose local structure varies with $t$ in a measurable but not continuous way, such as regimes on intervals with fixed endpoints, still stabilizes and leads to $\Lambda=\int_0^1\Lambda^{\rm loc}_t\dd t$.)
\end{remark}

%=====================================================================
\section{Explicit rate functions and worked examples}\label{sec:explicit}
%=====================================================================

\begin{example}[$\rho=0$: closed-form rate function]\label{ex:rho0}
Let $\rho=0$ and $|\theta|<1/(2\sigma_1\sigma_2)$. With $\varsigma=\sqrt{1-4\sigma_1^2\sigma_2^2\theta^2}\in(0,1]$,
\begin{equation}\label{eq:Lambda-rho0}
\Lambda_0(\theta)=\log\frac{2}{1+\varsigma},\qquad
I(x)=\frac{1-\varsigma}{\varsigma}+\log\frac{1+\varsigma}{2},\quad \frac{|x|}{2\sigma_1\sigma_2}=\frac{\sqrt{1-\varsigma^2}}{\varsigma(1+\varsigma)}.
\end{equation}
\emph{Derivation.} Here $D(\theta,\omega)=p_0+p_1\cos\omega$ with $p_0=1-2\sigma_1^2\sigma_2^2\theta^2=\frac{1+\varsigma^2}2$, $p_1=-2\sigma_1^2\sigma_2^2\theta^2$, so $p_0^2-p_1^2=1-4\sigma_1^2\sigma_2^2\theta^2=\varsigma^2$. The classical formula $\frac1{2\pi}\int_0^{2\pi}\log(p_0+p_1\cos\omega)\dd\omega=\log\frac{p_0+\sqrt{p_0^2-p_1^2}}2$ ($p_0>|p_1|$) gives $\frac1{2\pi}\int_0^{2\pi}\log D(\theta,\omega)\dd\omega=\log\frac{(1+\varsigma)^2}4$, hence the formula for $\Lambda_0$. Differentiating, $\varsigma'(\theta)=-4\sigma_1^2\sigma_2^2\theta/\varsigma$ and $\Lambda_0'(\theta)=\frac{4\sigma_1^2\sigma_2^2\theta}{\varsigma(1+\varsigma)}$; the optimizer $\theta$ of $\sup_\theta\{\theta x-\Lambda_0(\theta)\}$ satisfies $x=\Lambda_0'(\theta)$, which is the parametrization of $|x|$ above (with $2\sigma_1\sigma_2|\theta|=\sqrt{1-\varsigma^2}$), and $I(x)=\theta x-\Lambda_0(\theta)=\frac{1-\varsigma^2}{\varsigma(1+\varsigma)}-\log\frac2{1+\varsigma}$, which is~\eqref{eq:Lambda-rho0}. As $|x|\to\infty$, $\varsigma\downarrow0$: $\Lambda_0$ is steep.
\end{example}

\begin{figure}[htbp]
\centering
\includegraphics[width=\textwidth]{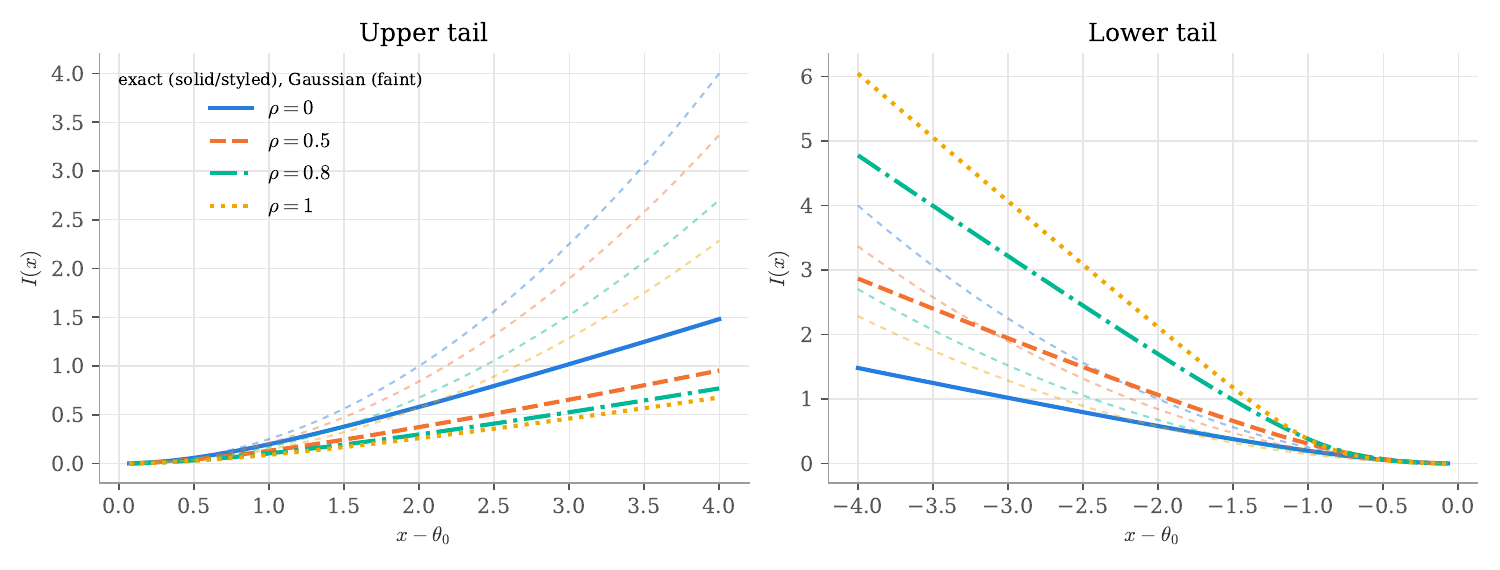}
\caption{Rate function $I(x)$ for the HY estimator $C_n$ under the even--odd design, for $\sigma_1=\sigma_2=1$ and $\rho\in\{0,0.5,0.8,1\}$. Left: upper tail ($x>\theta_0$). Right: lower tail ($x<\theta_0$). Thick curves (one line style per $\rho$): exact LDP rate via the symbol determinant $D_t(\theta,\omega)$. Faint dashed curves of the same colour: Gaussian approximation $I_{\rm gauss}(x)=(x-\theta_0)^2/(2V)$. The upper tail is heavier than Gaussian for all $\rho$; for $\rho>0$ the lower tail is lighter than Gaussian near $\theta_0$, but since $I$ grows only linearly (with slope $|\theta_-|$) as $x\to-\infty$, every lower tail is eventually heavier than Gaussian (crossing at $x-\theta_0\approx-3.13$ for $\rho=0.5$ and, outside the plotted range, at $-8.27$ and $-12.92$ for $\rho=0.8$ and $1$); for $\rho=0$ it is heavier throughout.}
\label{fig:rate_functions}
\end{figure}

\begin{figure}[htbp]
\centering
\includegraphics[width=\textwidth]{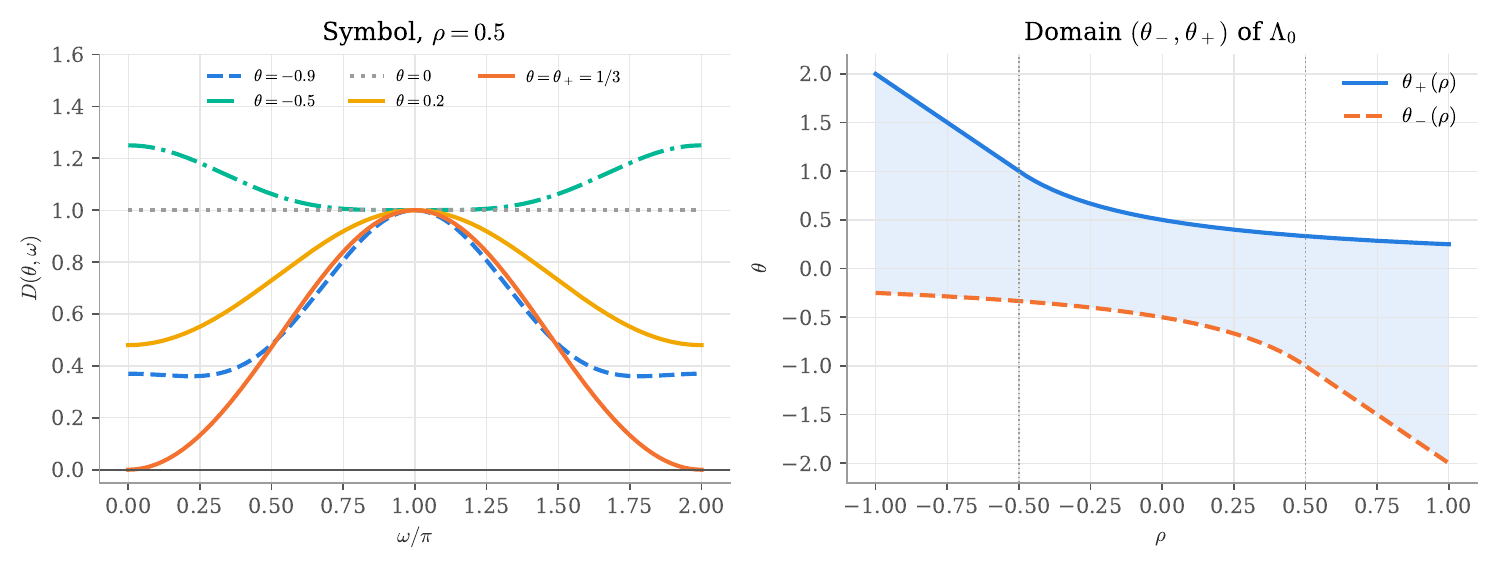}
\caption{Left: Symbol $D(\theta,\omega)$ ($\sigma_1=\sigma_2=1$) as a function of $\omega\in[0,2\pi]$ (plotted against $\omega/\pi$) for $\rho=0.5$ and several values of $\theta$. The symbol becomes zero at the domain boundary. Right: Domain $\mathcal{D}=(\theta_-(\rho),\theta_+(\rho))$ of the cumulant generating function $\Lambda(\theta)$, with $\theta_+=1/(2(1+\rho))$ for $\rho\ge-\frac12$ and $2|\rho|$ otherwise, $\theta_-=-1/(2(1-\rho))$ for $\rho\le\frac12$ and $-2\rho$ otherwise.}
\label{fig:symbol_domain}
\end{figure}

\begin{example}[$\rho=\frac12$, $\sigma_1=\sigma_2=1$]\label{ex:rho05}
$\sigma_1\sigma_2\rho=\theta_0=\frac12$, $V=\kappa_2=2.375$, $\mathcal D=(-1,\frac13)$, $\kappa_3=9.625$, $\kappa_4=82.64$. Rate function values: $I(1)=0.0404$, $I(2)=0.2446$, $I(3)=0.5108$. The rate functions for several $\rho$ are plotted in Figure~\ref{fig:rate_functions}, and the symbol and the domain $\mathcal D$ in Figure~\ref{fig:symbol_domain}.
\end{example}

\begin{example}[Nonsteep case: increasing volatility]\label{ex:nonsteep}
$\sigma_1^2=\sigma_2^2=1+t$, $\rho=0$, $\mathcal D=(-\frac14,\frac14)$, $V=\frac{14}3$. Then $\theta_+(t)=\frac1{2(1+t)}$ attains its minimum at $t=1$ with nonzero slope, so $\Lambda$ is not steep; $\Lambda'(\frac14^-)=\frac{8\pi}3-4\approx4.378=:x^*$ and the Legendre transform $\Lambda^*$ is linear for $|x|>x^*$ (the LDP lower bound of Theorem~\ref{thm:LDP}(iii) is then only proved on $(-x^*,x^*)$).
\end{example}

\FloatBarrier

%=====================================================================
\section{Joint deviations of \texorpdfstring{$C_n$}{Cn} and the realized variances}\label{sec:joint}
%=====================================================================

Recall $A=\int_0^1\sigma_1(t)^2\dd t$, $B=\int_0^1\sigma_2(t)^2\dd t$, $\theta_0=\int_0^1\sigma_1(t)\sigma_2(t)\rho(t)\dd t$. In Sections~\ref{sec:joint} and~\ref{sec:corr} we write $\RV_k:=\RV_{k,n}$ when no confusion is possible. We use the matrix $K_{\boldsymbol\theta}(\omega)=\theta_1H(\omega)+\theta_2E_1+\theta_3E_2$, $\boldsymbol\theta=(\theta_1,\theta_2,\theta_3)$, where $E_1=\mathrm{diag}(1,0)$, $E_2=\mathrm{diag}(0,1)$ in the $(U,V)$ coordinates; note that $n\RV_{1,n}=\sum_iU_i^2$ and $n\RV_{2,n}=\sum_jV_j^2$.

\begin{lemma}[Joint symbol determinant]\label{lem:jointD}
For $\boldsymbol\theta=(\theta_1,\theta_2,\theta_3)$,
\begin{equation}\label{eq:jointD}
\Djoint_t(\boldsymbol\theta,\omega):=\det\big(I-2\Sigma K_{\boldsymbol\theta}\big)=1-2\big(\sigma_1^2\theta_2+\sigma_2^2\theta_3+\sigma_1\sigma_2\rho q\,\theta_1\big)+2\sigma_1^2\sigma_2^2\big(2-\rho^2q\big)\Big(\theta_2\theta_3-\frac q2\theta_1^2\Big).
\end{equation}
Setting $\theta_2=\theta_3=0$ one recovers the scalar symbol determinant $D=(1-\theta_1\sigma_1\sigma_2\rho q)^2-2\sigma_1^2\sigma_2^2\theta_1^2q$ of~\eqref{eq:D}; setting $\theta_1=0$ one gets $(1-2\sigma_1^2\theta_2)(1-2\sigma_2^2\theta_3)-2\sigma_1^2\sigma_2^2\rho^2 q\,\theta_2\theta_3$ (the realized variances are correlated when $\rho\neq0$; for $\rho=0$ the product form is recovered).
\end{lemma}

\begin{proof}
Here $\Sigma=\Sigma(\omega)$ is the symbol of Lemma~\ref{lem:det} with the coefficients frozen at time $t$. For $2\times2$ matrices, $\det(I-X)=1-\tr X+\det X$; we apply it with $X=2\Sigma K_{\boldsymbol\theta}$, so that $\det(I-2\Sigma K_{\boldsymbol\theta})=1-2\tr(\Sigma K_{\boldsymbol\theta})+4\det\Sigma\,\det K_{\boldsymbol\theta}$. Write $\chi=1+e^{i\omega}$, so that $|\chi|^2=2q$, $\Sigma=\begin{psmallmatrix}\sigma_1^2&\tfrac12\sigma_1\sigma_2\rho\bar\chi\\\tfrac12\sigma_1\sigma_2\rho\chi&\sigma_2^2\end{psmallmatrix}$ and $K_{\boldsymbol\theta}=\begin{psmallmatrix}\theta_2&\frac{\theta_1}2\bar\chi\\\frac{\theta_1}2\chi&\theta_3\end{psmallmatrix}$.

\emph{Trace.} $\tr(\Sigma K_{\boldsymbol\theta})=\sigma_1^2\theta_2+\tfrac12\sigma_1\sigma_2\rho\bar\chi\cdot\frac{\theta_1}2\chi+\tfrac12\sigma_1\sigma_2\rho\chi\cdot\frac{\theta_1}2\bar\chi+\sigma_2^2\theta_3=\sigma_1^2\theta_2+\sigma_2^2\theta_3+\frac{\sigma_1\sigma_2\rho\theta_1}2|\chi|^2=\sigma_1^2\theta_2+\sigma_2^2\theta_3+\sigma_1\sigma_2\rho q\theta_1$.

\emph{Determinants.} $\det\Sigma=\sigma_1^2\sigma_2^2-\frac{\sigma_1^2\sigma_2^2\rho^2}4|\chi|^2=\sigma_1^2\sigma_2^2-\frac{\sigma_1^2\sigma_2^2\rho^2 q}2$ and $\det K_{\boldsymbol\theta}=\theta_2\theta_3-\frac{\theta_1^2}4|\chi|^2=\theta_2\theta_3-\frac q2\theta_1^2$.

\emph{Assembly.} $4\det\Sigma\det K_{\boldsymbol\theta}=(4\sigma_1^2\sigma_2^2-2\sigma_1^2\sigma_2^2\rho^2 q)(\theta_2\theta_3-\frac q2\theta_1^2)$, which gives~\eqref{eq:jointD}. With $\theta_2=\theta_3=0$: $1-2\sigma_1\sigma_2\rho q\theta_1-(2\sigma_1^2\sigma_2^2-\sigma_1^2\sigma_2^2\rho^2 q)q\theta_1^2=(1-\theta_1\sigma_1\sigma_2\rho q)^2-2\sigma_1^2\sigma_2^2\theta_1^2q$, as in the proof of Lemma~\ref{lem:det}. With $\theta_1=0$: $1-2\sigma_1^2\theta_2-2\sigma_2^2\theta_3+4\sigma_1^2\sigma_2^2\theta_2\theta_3-2\sigma_1^2\sigma_2^2\rho^2 q\theta_2\theta_3=(1-2\sigma_1^2\theta_2)(1-2\sigma_2^2\theta_3)-2\sigma_1^2\sigma_2^2\rho^2 q\theta_2\theta_3$.
\end{proof}

\begin{example}[Finite-$n$ validation]\label{ex:finite}
Let $\sigma_1=\sigma_2=1$, $\rho=\frac12$, $\boldsymbol\theta=(0.2,0.1,0.1)$ (which lies in $\mathcal D_3$). The exact finite-$n$ quantity $\Lambda_n(\boldsymbol\theta)=-\frac1{2n}\log\det(I-2\Sigma_nK_{\boldsymbol\theta,n})$, where $\Sigma_n$ is the covariance of $Z=(U_1,\dots,U_n,V_0,\dots,V_n)$ and $K_{\boldsymbol\theta,n}$ the matrix of the quadratic form $\theta_1nC_n+\theta_2n\RV_{1,n}+\theta_3n\RV_{2,n}$ in these coordinates, is compared in the following table with the symbol integral $\Lambda(\boldsymbol\theta)=-\frac1{4\pi}\int_0^{2\pi}\log\Djoint\dd\omega=0.57736$ of~\eqref{eq:jointD}: the error is of order $1/n$ (boundary effects), $n(\Lambda_n-\Lambda)=-0.1924$ for all $n$ shown.
\begin{center}
\begin{tabular}{@{}lcccc@{}}
\toprule
$n$ & $25$ & $50$ & $100$ & $200$\\
\midrule
$\Lambda_n(\boldsymbol\theta)$ & $0.56966$ & $0.57351$ & $0.57544$ & $0.57640$\\
$\Lambda_n(\boldsymbol\theta)-\Lambda(\boldsymbol\theta)$ & $-0.00770$ & $-0.00385$ & $-0.00192$ & $-0.00096$\\
\bottomrule
\end{tabular}
\end{center}
\end{example}

Let $\mathcal D_3$ be the connected component containing $0$ of the open set $\{\boldsymbol\theta\in\R^3:\,\Djoint_t(\boldsymbol\theta,\omega)>0\ \forall t,\omega\}$ (it is convex, see the proof of Theorem~\ref{thm:jointLDP}(i)) and
\begin{equation}\label{eq:Lambda3}
\Lambda(\boldsymbol\theta)=-\frac1{4\pi}\int_0^1\!\!\int_0^{2\pi}\log\Djoint_t(\boldsymbol\theta,\omega)\dd\omega\dd t,\qquad\boldsymbol\theta\in\mathcal D_3 .
\end{equation}

\begin{theorem}[Joint LDP]\label{thm:jointLDP}
Under Assumptions~\ref{ass:basic}--\ref{ass:gauss}:
\begin{enumerate}[label=(\roman*),leftmargin=2em]
\item for $\boldsymbol\theta\in\mathcal D_3$, $\lim_n\frac1n\log\E\exp\{\theta_1nC_n+\theta_2n\RV_{1,n}+\theta_3n\RV_{2,n}\}=\Lambda(\boldsymbol\theta)$;
\item $\Lambda$ is real-analytic and strictly convex on $\mathcal D_3$, $\nabla\Lambda(0)=(\theta_0,A,B)$ and $\nabla^2\Lambda(0)=\Sigma_\infty$ (Proposition~\ref{prop:cov});
\item with $I(x):=\sup_{\boldsymbol\theta\in\mathcal D_3}\{\langle\boldsymbol\theta,x\rangle-\Lambda(\boldsymbol\theta)\}$, $x\in\R^3$, the family $(C_n,\RV_{1,n},\RV_{2,n})$ satisfies the large deviation upper bound for every closed set $F\subset\R^3$, $\limsup\frac1n\log\Pp(\cdot\in F)\le-\inf_FI$, and the lower bound $\liminf\frac1n\log\Pp(\cdot\in G)\ge-\inf_{G\cap\nabla\Lambda(\mathcal D_3)}I$ for every open set $G$; the full LDP holds if $\Lambda$ is steep.
\end{enumerate}
\end{theorem}

\begin{proof}[Proof of Theorem~\ref{thm:jointLDP}]
(i) Replacing $H$ by $K_{\boldsymbol\theta}$ in Steps~2 and~3 of the proof of Theorem~\ref{thm:LDP}(i) gives the same block representations and $\|G_n(\boldsymbol\theta)\|\le2\overline\sigma^2|\boldsymbol\theta|_1$. For constant coefficients, $G_n(\boldsymbol\theta)=T_n(g_{4,\boldsymbol\theta})$ and
\[
\det(I-2g_{4,\boldsymbol\theta}(\omega))=\det(I-2\Sigma(\omega)K_{\boldsymbol\theta}(\omega))=\Djoint_t(\boldsymbol\theta,\omega).
\]
For variable coefficients the corresponding matrix remains block tridiagonal.

Let $g_{4,\boldsymbol\theta}(t,\omega)=S(t)^{1/2}L(\omega)^*K_{\boldsymbol\theta}(\omega)L(\omega)S(t)^{1/2}$, where $S(t)$ is the matrix $S$ of Step~2 of the proof of Theorem~\ref{thm:LDP} with the coefficients frozen at $t$, and let $\mathcal P=\{\boldsymbol\theta:\,I-2g_{4,\boldsymbol\theta}(t,\omega)\succ0\ \forall(t,\omega)\}$. Since $g_{4,\boldsymbol\theta}$ is linear in $\boldsymbol\theta$, $\mathcal P$ is convex. We claim $\mathcal P=\mathcal D_3$. If $\boldsymbol\theta\in\mathcal P$, then $I-2sg_{4,\boldsymbol\theta}\succ0$ for $s\in[0,1]$, so $\Djoint_t(s\boldsymbol\theta,\omega)>0$ along the segment and $\boldsymbol\theta\in\mathcal D_3$. Conversely $\mathcal P\cap\mathcal D_3$ is open, contains $0$, and is relatively closed in $\mathcal D_3$: if $\boldsymbol\theta_k\in\mathcal P\cap\mathcal D_3$ converge to $\boldsymbol\theta\in\mathcal D_3$, the eigenvalues of $I-2g_{4,\boldsymbol\theta}(t,\omega)$ are $\ge0$ and their product $\Djoint_t(\boldsymbol\theta,\omega)$ is $>0$, so they are $>0$, uniformly in $(t,\omega)$ by compactness. As $\mathcal D_3$ is connected, $\mathcal P\cap\mathcal D_3=\mathcal D_3$.
For $\boldsymbol\theta$ in a compact subset of $\mathcal D_3=\mathcal P$ one has $I-2g_{4,\boldsymbol\theta}\ge2\eps_0I$ uniformly in $(t,\omega)$, and Steps~2 and~3 of the proof of Theorem~\ref{thm:LDP}(i) apply verbatim (they use only the block-tridiagonal structure, the bound $\|G_n(\boldsymbol\theta)\|\le2\overline\sigma^2|\boldsymbol\theta|_1$ and this uniform positivity), which proves (i).

(ii) Analyticity of $\Lambda$ follows from $\Djoint_t>0$ on $\mathcal D_3$, as in Proposition~\ref{prop:domain}(b) and Theorem~\ref{thm:LDP}(ii) (holomorphic extension on a complex neighbourhood uniform in $(t,\omega)$). Write $\Lambda(\boldsymbol\theta)=-\frac1{4\pi}\int_0^1\!\!\int_0^{2\pi}\log\det\big(I-2\tilde g_{\boldsymbol\theta}(t,\omega)\big)\dd\omega\dd t$, where $\tilde g_{\boldsymbol\theta}(t,\omega)=\Sigma(\omega)^{1/2}K_{\boldsymbol\theta}(\omega)\Sigma(\omega)^{1/2}$ is Hermitian $2\times2$ (here $\Sigma(\omega)$ is the $2\times2$ symbol with coefficients at time $t$, which is positive definite for a.e.\ $\omega$: $\det\Sigma=\sigma_1^2\sigma_2^2-\frac{\sigma_1^2\sigma_2^2\rho^2 q}2>0$ unless $|\rho|=1$ and $\omega=0$ modulo $2\pi$). Differentiating twice in the direction $v\in\R^3$, with $P=(I-2\tilde g_{\boldsymbol\theta})^{-1}\succ0$ (the nonzero eigenvalues of $g_4$ and $\tilde g$ coincide),
\[
\nabla^2\Lambda(\boldsymbol\theta)[v,v]=\frac1\pi\int_0^1\!\!\int_0^{2\pi}\tr\big[(P^{1/2}\tilde g_vP^{1/2})^2\big]\dd\omega\dd t\ \ge0,
\]
with equality only if $\tilde g_v=0$ for a.e.\ $(t,\omega)$. Since $\Sigma(\omega)$ is invertible for a.e.\ $\omega$, this means $K_v(\omega)=v_1H(\omega)+v_2E_1+v_3E_2=\begin{psmallmatrix}v_2&\frac{v_1}2(1+e^{-i\omega})\\\frac{v_1}2(1+e^{i\omega})&v_3\end{psmallmatrix}=0$ for a.e.\ $\omega$, i.e.\ $v=0$. Hence $\nabla^2\Lambda\succ0$ on $\mathcal D_3$ and $\Lambda$ is strictly convex. Next, $\partial_{\theta_1}\Djoint=-2\sigma_1\sigma_2\rho q$, $\partial_{\theta_2}\Djoint=-2\sigma_1^2$, $\partial_{\theta_3}\Djoint=-2\sigma_2^2$ at $\boldsymbol\theta=0$, where $\Djoint=1$, so $\nabla\Lambda(0)=\frac1{4\pi}\int_0^1\!\!\int_0^{2\pi}\big(2\sigma_1(t)\sigma_2(t)\rho(t) q(\omega),2\sigma_1(t)^2,2\sigma_2(t)^2\big)\dd\omega\dd t=(\theta_0,A,B)$ because $\int_0^{2\pi}q(\omega)\dd\omega=2\pi$; and $\nabla^2\Lambda(0)=\Sigma_\infty$ is Proposition~\ref{prop:cov}.

(iii) Exponential tightness at speed $n$ in $\R^3$: for $C_n$ it is Proposition~\ref{prop:LM} with $x=Mn$; for $\RV_{k,n}=\sum_jw_j\xi_j^2$ with $0\le w_j\le\overline\sigma^2/n$ it follows from Lemma~\ref{lem:LM} with $x=Mn$, which gives $\Pp(\RV_{k,n}>\overline\sigma^2(1+2\sqrt M+2M))\le e^{-Mn}$. By (i)--(ii), $\Lambda$ is finite and differentiable on $\mathcal D_3$, which is an open convex set containing $0$ (it coincides with the convex set $\mathcal P$, see the proof of (i)). Lemma~\ref{lem:localGE}(a) gives the closed-set upper bound with rate $I$, and Lemma~\ref{lem:localGE}(b) gives the lower bound $-\inf_{G\cap\nabla\Lambda(\mathcal D_3)}I$; by (ii), $\nabla\Lambda$ is injective on $\mathcal D_3$ ($\Lambda$ is strictly convex) and every $x=\nabla\Lambda(\boldsymbol\theta)$ is an exposed point of $I$ with exposing hyperplane $\boldsymbol\theta$. If $\Lambda$ is steep on $\mathcal D_3$, Lemma~\ref{lem:localGE}(c) yields the full LDP. Steepness of $\Lambda$ at $\partial\mathcal D_3$ is not proved here (open problem~(P2)).
\end{proof}

\begin{proposition}[Covariance of $(C_n,\RV_1,\RV_2)$]\label{prop:cov}
The covariance matrix $\Sigma_\infty=\lim_n n\,\Cov\bigl((C_n,\RV_{1,n},\RV_{2,n})^{\mathsf T}\bigr)=\nabla^2\Lambda(0)$ exists and equals
\begin{equation}\label{eq:Sigmainf}
\Sigma_\infty=\int_0^1\left(\begin{smallmatrix}2\sigma_1^2\sigma_2^2+\frac32\sigma_1^2\sigma_2^2\rho^2&2\sigma_1^3\sigma_2\rho&2\sigma_1\sigma_2^3\rho\\2\sigma_1^3\sigma_2\rho&2\sigma_1^4&\sigma_1^2\sigma_2^2\rho^2\\2\sigma_1\sigma_2^3\rho&\sigma_1^2\sigma_2^2\rho^2&2\sigma_2^4\end{smallmatrix}\right)\dd t ,
\end{equation}
where $\sigma_1,\sigma_2,\rho$ inside the matrix stand for $\sigma_1(t),\sigma_2(t),\rho(t)$.
\end{proposition}
\begin{proof}
We compute each entry via the Isserlis--Wick formula (Lemma~\ref{lem:isserlis}). Local quantities are evaluated at $t=i/n$: $\sigma_{1,i}=\sigma_1(i/n)$, $\sigma_{2,i}=\sigma_2(i/n)$, $\rho_i=\rho(i/n)$; by continuity, uniformly in $i$, $\E[U_i^2]=\sigma_{1,i}^2+o(1)$, $\E[V_j^2]=\sigma_{2,j}^2+o(1)$ for $1\le j\le n-1$, $\E[U_iV_j]=\frac12\sigma_{1,i}\sigma_{2,i}\rho_i+o(1)$ for $j\in\{i-1,i\}$ and $=0$ otherwise, and $\E[U_iW_i]=\sigma_{1,i}\sigma_{2,i}\rho_i+o(1)$; the sums below are Riemann sums. The endpoint terms are uniformly bounded and contribute only $O(n^{-1})$ after normalization.

\smallskip
\noindent\emph{Entry $(1,1)$: $n\Var(C_n)$.}
This is Theorem~\ref{thm:var}: $\Var(T_i)=\sigma_{1,i}^2(\sigma_{2,i-1}^2+\sigma_{2,i}^2)+\sigma_{1,i}^2\sigma_{2,i}^2\rho_i^2+o(1)=\sigma_{1,i}^2\sigma_{2,i}^2(2+\rho_i^2)+o(1)$, $\Cov(T_i,T_{i+1})=\E[U_iV_i]\,\E[U_{i+1}V_i]=\sigma_{1,i}^2\sigma_{2,i}^2\rho_i^2/4+o(1)$ (one Wick pairing only), and $\Cov(T_i,T_{i'})=0$ for $|i-i'|\ge2$ (Lemma~\ref{lem:indep}). Hence $n\Var(C_n)\to\int_0^1\big[\sigma_1(t)^2\sigma_2(t)^2(2+\rho(t)^2)+2\cdot\frac{\sigma_1(t)^2\sigma_2(t)^2\rho(t)^2}4\big]\dd t=\int_0^1\sigma_1(t)^2\sigma_2(t)^2\big[2+\frac32\rho(t)^2\big]\dd t$.

\smallskip
\noindent\emph{Entry $(1,2)$: $n\Cov(C_n,\RV_{1,n})=\frac1n\sum_{i,j}\Cov(T_i,U_j^2)$.}
By Isserlis, $\E[U_iW_iU_j^2]=\E[U_iW_i]\E[U_j^2]+2\E[U_iU_j]\E[W_iU_j]$. For $j\ne i$, $\E[U_iU_j]=0$, so $\Cov(T_i,U_j^2)=0$. For $j=i$: $\E[U_iW_iU_i^2]=3\sigma_{1,i}^3\sigma_{2,i}\rho_i$, so $\Cov(T_i,U_i^2)=2\sigma_{1,i}^3\sigma_{2,i}\rho_i$ and $n\Cov(C_n,\RV_{1,n})\to2\int_0^1\sigma_1(t)^3\sigma_2(t)\rho(t)\,\dd t$.

\smallskip
\noindent\emph{Entry $(1,3)$: $n\Cov(C_n,\RV_{2,n})=\frac1n\sum_{i,j}\Cov(T_i,V_j^2)$.}
By Isserlis, $\E[U_iW_iV_j^2]=\E[U_iW_i]\E[V_j^2]+2\E[U_iV_j]\E[W_iV_j]$. This covariance vanishes unless $j\in\{i-1,i\}$ (then $\E[W_iV_j]=\E[V_j^2]=\sigma_{2,j}^2$, the variables $V_{i-1},V_i$ being independent), and for $j\in\{i-1,i\}$, $\Cov(T_i,V_j^2)=2\cdot\frac{\sigma_{1,i}\sigma_{2,i}\rho_i}2\cdot \sigma_{2,j}^2=\sigma_{1,i}\sigma_{2,i}\rho_i\sigma_{2,j}^2$. Summing over the two values of $j$ gives $2\sigma_{1,i}\sigma_{2,i}^3\rho_i$, hence $n\Cov(C_n,\RV_{2,n})\to2\int_0^1\sigma_1(t)\sigma_2(t)^3\rho(t)\,\dd t$.

\smallskip
\noindent\emph{Entries $(2,2)$ and $(3,3)$.}
$\Var(U_i^2)=2\sigma_{1,i}^4$, and the $U_i^2$ are independent, so $n\Var(\RV_{1,n})=\frac1n\sum_i2\sigma_{1,i}^4\to2\int_0^1\sigma_1(t)^4\dd t$. Symmetrically $n\Var(\RV_{2,n})\to2\int_0^1\sigma_2(t)^4\dd t$ (the $V_j$ are independent).

\smallskip
\noindent\emph{Entry $(2,3)$: $n\Cov(\RV_{1,n},\RV_{2,n})$.}
$\Cov(U_i^2,V_j^2)=2(\E[U_iV_j])^2$, which is nonzero only for $j\in\{i-1,i\}$, where it equals $\sigma_{1,i}^2\sigma_{2,i}^2\rho_i^2/2$. Hence $n\Cov(\RV_{1,n},\RV_{2,n})=\frac1n\sum_i[\sigma_{1,i}^2\sigma_{2,i}^2\rho_i^2/2+\sigma_{1,i}^2\sigma_{2,i}^2\rho_i^2/2]\to\int_0^1\sigma_1(t)^2\sigma_2(t)^2\rho(t)^2\dd t$.

\smallskip
The identification $\Sigma_\infty=\nabla^2\Lambda(0)$ follows by expanding the joint determinant to second order:
$\displaystyle \nabla^2\Lambda(0)=\frac1{4\pi}\int_0^1\int_0^{2\pi}\big[\bigl(\nabla_{\boldsymbol\theta}\Djoint_t\bigr)\bigl(\nabla_{\boldsymbol\theta}\Djoint_t\bigr)^{\mathsf T}-\nabla_{\boldsymbol\theta}^2\Djoint_t\big]_{\boldsymbol\theta=0}\dd\omega\dd t.$
Using $\frac{1}{2\pi}\int_0^{2\pi}q(\omega)\dd\omega=1$ and $\frac{1}{2\pi}\int_0^{2\pi}q(\omega)^2\dd\omega=\frac32$ gives exactly~\eqref{eq:Sigmainf}.
\end{proof}

%=====================================================================
\section{The Hayashi--Yoshida correlation estimator}\label{sec:corr}
%=====================================================================

Throughout this section Assumptions~\ref{ass:basic}--\ref{ass:gauss} hold and the design is the even--odd one. Let $\hat\rho_n$ be as in~\eqref{eq:rhohat}; by~\eqref{eq:HY}, $\hat\rho_n=\sum U_iW_i/\sqrt{\sum U_i^2\sum V_j^2}$ with $W_i=V_{i-1}+V_i$.

\subsection{A deterministic bound}

\begin{proposition}\label{prop:bound2}
$|\hat\rho_n|\le2$ surely (for the even--odd design).
\end{proposition}
\begin{proof}
Write $W_i=V_{i-1}+V_i$ and $nC_n=\sum_{i=1}^n U_i W_i$.
By the Cauchy--Schwarz inequality,
\begin{equation}\label{eq:CS-bound}
  \Bigl|\sum_{i=1}^n U_i W_i\Bigr|
  \;\le\; \Bigl(\sum_{i=1}^n U_i^2\Bigr)^{1/2}
          \Bigl(\sum_{i=1}^n W_i^2\Bigr)^{1/2}.
\end{equation}
We bound $\sum_{i=1}^n W_i^2$. Since $(x+y)^2\le2(x^2+y^2)$,
\[
  \sum_{i=1}^n W_i^2
  = \sum_{i=1}^n (V_{i-1}+V_i)^2
  \le 2\sum_{i=1}^n \bigl(V_{i-1}^2+V_i^2\bigr).
\]
In the double sum, every $V_j$ ($0\le j\le n$) appears at most twice
(once as $V_{i-1}$ and once as $V_i$ for adjacent indices), so
\[
  2\sum_{i=1}^n(V_{i-1}^2+V_i^2)\le4\sum_{j=0}^nV_j^2 = 4\cdot n\,\mathrm{RV}_{2,n}.
\]
Substituting into~\eqref{eq:CS-bound}:
\[
  |nC_n|\;\le\;\bigl(n\,\mathrm{RV}_{1,n}\bigr)^{1/2}
              \cdot\bigl(4\,n\,\mathrm{RV}_{2,n}\bigr)^{1/2}
  = 2n\,(\mathrm{RV}_{1,n}\,\mathrm{RV}_{2,n})^{1/2}.
\]
Dividing both sides by $n(\mathrm{RV}_{1,n}\,\mathrm{RV}_{2,n})^{1/2}$ gives $|\hat\rho_n|\le2$.
\end{proof}
\begin{remark}[Sharpness of the constant $2$]\label{rem:sharp2}
Write $\mathbf U=(U_1,\dots,U_n)^{\mathsf T}$, $\mathbf V=(V_0,\dots,V_n)^{\mathsf T}$ and let $M_n$ be the $n\times(n+1)$ bidiagonal matrix with $(M_n)_{i,i-1}=(M_n)_{i,i}=1$ (columns indexed by $0,\dots,n$). Then $nC_n=\mathbf U^{\mathsf T}M_n\mathbf V$, so $|\hat\rho_n|\le\|M_n\|$, with equality when $\mathbf U,\mathbf V$ are top singular vectors of $M_n$. Since $M_nM_n^{\mathsf T}$ is the $n\times n$ tridiagonal matrix with $2$ on the diagonal and $1$ off the diagonal, its eigenvalues are $2+2\cos\frac{k\pi}{n+1}$, $k=1,\dots,n$, and
\[
\sup|\hat\rho_n|=\|M_n\|=2\cos\frac{\pi}{2(n+1)}\ \uparrow\ 2 .
\]
The supremum is approached with positive probability, because the Gaussian vector $(\mathbf U,\mathbf V)$ has a nondegenerate covariance when $|\rho|<1$ (its support is $\R^{2n+1}$). Thus the constant $2$ in Proposition~\ref{prop:bound2} cannot be improved.
\end{remark}
Contrast with the synchronous Pearson correlation, bounded by $1$: see Section~\ref{sec:MCcorr} for simulations where $|\hat\rho_n|>1$.

\subsection{CLT and MDP}

\begin{theorem}[CLT for $\hat\rho_n$]\label{thm:rhoclt}
$\sqrt n(\hat\rho_n-\rho_*)\Rightarrow N(0,V_\rho)$, where $\rho_*=\theta_0/\sqrt{AB}$ and $V_\rho=\nabla g(\mu_0)^{\mathsf T}\Sigma_\infty\nabla g(\mu_0)$ with $\nabla g(\mu_0)=\frac1{\sqrt{AB}}\bigl(1,-\frac{\theta_0}{2A},-\frac{\theta_0}{2B}\bigr)^{\mathsf T}$ (see Step~2 below). For constant coefficients $\rho_*=\rho$ and
\[
V_\rho=2-\tfrac32\rho^2+\tfrac12\rho^4.
\]
\end{theorem}
\begin{proof}
\textbf{Step~1 (Joint CLT).}
For fixed $\lambda\in\mathbb R^3$, apply Lemma~\ref{lem:quad} to $Q_n(\lambda)=\lambda_1nC_n+\lambda_2n\RV_{1,n}+\lambda_3n\RV_{2,n}$ with the scalar parameter $\tau_n=n^{-1/2}$. Then, for all $\lambda\in\R^3$,
\[
\log\E\exp\{\lambda^\top\sqrt n(C_n{-}\theta_0,\RV_1{-}A,\RV_2{-}B)^\top\}
\to\frac{1}{2}\lambda^\top\Sigma_\infty\lambda .
\]
By the Cramér--Wold theorem, $\sqrt n(C_n{-}\theta_0,\RV_{1,n}{-}A,\RV_{2,n}{-}B)\Rightarrow N(0,\Sigma_\infty)$,
where $\Sigma_\infty$ is given by Proposition~\ref{prop:cov}.

\textbf{Step~2 (Delta method).}
Set $g(x,y_1,y_2)=x/\sqrt{y_1y_2}$ and $\mu_0=(\theta_0,A,B)^\top$.
The gradient is $\nabla g(\mu_0)=\frac{1}{\sqrt{AB}}\bigl(1,-\frac{\theta_0}{2A},-\frac{\theta_0}{2B}\bigr)^\top$, since $\partial_{y_1}g=-\frac{x}{2y_1\sqrt{y_1y_2}}$ and $\partial_{y_2}g=-\frac{x}{2y_2\sqrt{y_1y_2}}$. For $A=B=1$ the last two entries of $\sqrt{AB}\,\nabla g(\mu_0)$ equal $-\rho_*/2$.
Since $g$ is $C^2$ on a neighborhood of $\mu_0$ (note $A,B>0$), the delta method gives
$\sqrt n(\hat\rho_n-\rho_*)\Rightarrow N(0,\nabla g(\mu_0)^\top\Sigma_\infty\nabla g(\mu_0))=N(0,V_\rho)$.

\textbf{Step~3 (Computation of $V_\rho$ for constant coefficients).}
For constant coefficients $\hat\rho_n$ is invariant under $X_k\mapsto\alpha_kX_k$ with $\alpha_1,\alpha_2>0$, so we may take $\sigma_1=\sigma_2=1$, $A=B=1$, $\theta_0=\rho$. Set $w=\nabla g(\mu_0)=(1,-\rho/2,-\rho/2)^\top$; then $V_\rho=w^\top\Sigma_\infty w$.
With $\Sigma_\infty$ from~\eqref{eq:Sigmainf} (here $A=B=1$, entries
$\Sigma_{11}=2+\tfrac32\rho^2$, $\Sigma_{12}=\Sigma_{13}=2\rho$, $\Sigma_{22}=\Sigma_{33}=2$, $\Sigma_{23}=\rho^2$):
\begin{align*}
w^\top\Sigma_\infty w
&= \Sigma_{11} - \rho\Sigma_{12} - \rho\Sigma_{13}
   + \rho^2\bigl(\Sigma_{22}+\Sigma_{33}+2\Sigma_{23}\bigr)/4 \\
&= (2+\tfrac32\rho^2) - 4\rho^2 + \rho^2(2+2+2\rho^2)/4\\
&= 2+\tfrac32\rho^2 - 4\rho^2 + \rho^2+\tfrac12\rho^4
 = 2-\tfrac32\rho^2+\tfrac12\rho^4.
\end{align*}
\end{proof}

\begin{remark}[Variance at perfect correlation]\label{rem:V1}
At $\rho=1$, $V_1=1>0$ for HY, whereas the synchronous estimator is exactly $1$ with zero variance: the half-step shift does not allow the estimator to detect perfect correlation without error.
\end{remark}

\begin{theorem}[MDP for $\hat\rho_n$]\label{thm:rhomdp}
Let $\beta_n\to\infty$, $\beta_n=o(\sqrt n)$. Then $\frac{\sqrt n}{\beta_n}(\hat\rho_n-\rho_*)$ satisfies an LDP with speed $\beta_n^2$ and rate $x^2/(2V_\rho)$ ($V_\rho>0$).
\end{theorem}
\begin{proof}[Proof of Theorem~\ref{thm:rhomdp}]
The proof uses Proposition~\ref{prop:cov} for $\Sigma_\infty$ and Theorem~\ref{thm:rhoclt} for the constant-coefficient value of $V_\rho$.

\medskip
\noindent\textbf{Step~1: Joint MDP for the centered triple.}
Define the centered, rescaled triple
\[
  Z_n = \frac{\sqrt{n}}{\beta_n}
  \begin{pmatrix} C_n - \theta_0 \\ \RV_{1,n} - A \\ \RV_{2,n} - B \end{pmatrix}
  \in \R^3,
\]
where $A=\int_0^1 \sigma_1(t)^2\dd t$, $B=\int_0^1 \sigma_2(t)^2\dd t$, $\theta_0=\int_0^1 \sigma_1(t)\sigma_2(t)\rho(t)\dd t$.
Write $C_n = \mathbf{X}^\top H_n^{(C)}\mathbf{X}$ and $\RV_{k,n}=\mathbf{X}^\top H_n^{(k)}\mathbf{X}$,
where $\mathbf{X}\in\R^{2n+1}$ collects the increments $(U_1,\dots,U_n,V_0,\dots,V_n)$ of both assets.
For $\lambda=(\lambda_1,\lambda_2,\lambda_3)\in\R^3$ and $\tau=\beta_n/\sqrt{n}\to0$, the form $\lambda_1nC_n+\lambda_2n\RV_{1,n}+\lambda_3n\RV_{2,n}$ is a Gaussian quadratic form $\gv^{\mathsf T}G_n(\lambda)\gv$ with $\|G_n(\lambda)\|\le2\overline\sigma^2|\lambda|_1$ (proof of Theorem~\ref{thm:jointLDP}), and Lemma~\ref{lem:quad} gives, for $|\tau|\le1/(8\overline\sigma^2|\lambda|_1)$:
\begin{equation}\label{eq:cgf-triple-mdp}
  \frac{1}{\beta_n^2}\log\E\!\left[\exp\!\left(\beta_n^2\,\lambda^\top Z_n\right)\right]
  = \frac{\tau^2 n}{2\beta_n^2}\Var\!\bigl(\lambda^\top Z_n'\bigr)
     + O\!\left(\frac{\beta_n}{\sqrt n}\right)
  \xrightarrow{n\to\infty} \frac{1}{2}\lambda^\top\Sigma_\infty\lambda,
\end{equation}
where $Z_n'=\sqrt n(C_n{-}\theta_0,\RV_1{-}A,\RV_2{-}B)^\top$, since $\tau^2 n/\beta_n^2=1$ and $n\tau^3/\beta_n^2=\beta_n/\sqrt{n}\to0$ (because $\beta_n=o(\sqrt{n})$),
and $n\,\Cov\bigl((C_n,\RV_{1,n},\RV_{2,n})^{\mathsf T}\bigr)\to\Sigma_\infty$ by Proposition~\ref{prop:cov}.
The limiting CGF $\frac{1}{2}\lambda^\top\Sigma_\infty\lambda$ is finite and smooth on $\R^3$, hence steep.
By the Gärtner--Ellis theorem \citep[Thm.~2.3.6]{DemboZeitouni1998},
$Z_n$ satisfies an LDP at speed $\beta_n^2$ with good rate function
$I_{Z}(z)=\frac{1}{2}z^\top\Sigma_\infty^{-1}z$.
The matrix $\Sigma_\infty$ is positive definite. Indeed, the integrand in~\eqref{eq:Sigmainf} equals $F_t\Sigma_{\rho(t)}F_t$, where $F_t=\mathrm{diag}(\sigma_1(t)\sigma_2(t),\sigma_1(t)^2,\sigma_2(t)^2)$. The leading principal minors of $\Sigma_\rho$ are $2+\frac32\rho^2$, $4-\rho^2$, and $\frac12(2-\rho^2)(8-6\rho^2+3\rho^4)$, all positive for $|\rho|\le1$. Hence the integrand is positive definite for every $t$, and so is its integral $\Sigma_\infty$.

\medskip
\noindent\textbf{Step~2: Delta method for moderate deviations.}
Define $g:\R^3\to\R$ by $g(x,y_1,y_2)=x/\sqrt{y_1y_2}$, so that
$\hat\rho_n=g(C_n,\RV_{1,n},\RV_{2,n})$ and $\rho_*=g(\theta_0,A,B)$.
Set $\mu_0=(\theta_0,A,B)^\top$. The gradient of $g$ at $\mu_0$ is
\[
  \nabla g(\mu_0)
  = \frac{1}{\sqrt{AB}}\begin{pmatrix}1 \\ -\theta_0/(2A) \\ -\theta_0/(2B)\end{pmatrix},\qquad
  \rho_*=\theta_0/\sqrt{AB}.
\]
Let $\Xi_n=(C_n{-}\theta_0,\RV_1{-}A,\RV_2{-}B)^\top$. On the event $\{\|\Xi_n\|\le\delta_0\}$, where $g$ is $C^2$ on the ball of radius $\delta_0$ around $\mu_0$, Taylor's formula gives
$\hat\rho_n - \rho_* = \nabla g(\mu_0)^\top\Xi_n + R_n$ with $|R_n|\le C\|\Xi_n\|^2$ for some deterministic $C>0$; the complementary event has probability $\le e^{-k_1n}$ by Proposition~\ref{prop:LM} and Lemma~\ref{lem:LM}, hence is exponentially negligible at speed $\beta_n^2$ (because $\beta_n^2=o(n)$), and on it $|\hat\rho_n-\rho_*|\le3$ by Proposition~\ref{prop:bound2}.

\noindent\emph{Exponential negligibility of $R_n$.}
For any $\varepsilon>0$:
\[
  \Pp\!\left(\frac{\sqrt{n}}{\beta_n}|R_n|>\varepsilon\right)
  \le \Pp\!\left(\bigl\|\sqrt{n}\,\Xi_n\bigr\|^2 > \frac{\varepsilon \beta_n\sqrt{n}}{C}\right)+e^{-k_1n}.
\]
Since $\sqrt n(C_n{-}\theta_0,\ldots)$ satisfies the MDP with quadratic rate (Step~1),
it is exponentially tight, with $\Pp(\|\sqrt n\Xi_n\|>L \beta_n)\le e^{-\gamma(L)\beta_n^2}$ and $\gamma(L)\to\infty$; and $\varepsilon \beta_n\sqrt{n}/C\ge L^2\beta_n^2$ eventually for every $L$ (as $\beta_n=o(\sqrt{n})$ gives $\beta_n\sqrt{n}\gg \beta_n^2$), so the right-hand side is
$\le2e^{-\gamma(L)\beta_n^2}$ for every $L$, i.e.\ it is $\exp(-\infty\cdot \beta_n^2)$ in the limit. Hence $(\sqrt{n}/\beta_n)R_n$ is exponentially
negligible at speed $\beta_n^2$ (Lemma~\ref{lem:expeq}); this is the delta method for moderate deviations (see also \citealp{GaoZhao2011}).

\noindent\emph{Contraction principle.}
By exponential equivalence (Lemma~\ref{lem:expeq}),
$(\sqrt{n}/\beta_n)(\hat\rho_n-\rho_*)$ satisfies the same LDP as $\nabla g(\mu_0)^\top Z_n$
at speed $\beta_n^2$. The contraction principle \citep[Thm.~4.2.1]{DemboZeitouni1998} gives rate function
\[
  I_\rho(x) = \inf\bigl\{\tfrac{1}{2}z^\top\Sigma_\infty^{-1}z : \nabla g(\mu_0)^\top z = x\bigr\}
  = \frac{x^2}{2\,\nabla g(\mu_0)^\top\Sigma_\infty\,\nabla g(\mu_0)}
  = \frac{x^2}{2V_\rho}.
\]

For constant coefficients, Step~3 of the proof of Theorem~\ref{thm:rhoclt} gives $V_\rho=2-\frac32\rho^2+\frac12\rho^4$.
\end{proof}

\subsection{Large deviations of \texorpdfstring{$\hat\rho_n$}{rho-hat n}}

By scale invariance and symmetry, consider constant coefficients $\sigma_1=\sigma_2=1$, $\rho\in[0,1]$. Write $D^{r,\lambda}(s,\omega)=\Djoint_t\bigl(s,-\tfrac{s\lambda r}2,-\tfrac{sr}{2\lambda};\omega\bigr)$, where $\Djoint_t$ is the joint symbol determinant~\eqref{eq:jointD} with $\sigma_1=\sigma_2=1$ (so that $D^{r,\lambda}(s,\cdot)$ is the joint symbol along the ray $s\,w_\lambda$, $w_\lambda=(1,-\frac{\lambda r}2,-\frac r{2\lambda})$), and
\begin{equation}\label{eq:Dr}
D^{r}(s,\omega):=D^{r,1}(s,\omega)=1+2s(r-\rho q)+\tfrac{s^2}2(2-\rho^2q)(r^2-2q).
\end{equation}

\begin{theorem}[Tail rates]\label{thm:rholdp}
Let the coefficients be constant (by scale invariance, $\sigma_1=\sigma_2=1$) and $0\le\rho<1$.
\begin{enumerate}[label=(\alph*),leftmargin=2em]
\item (Upper tail.) Let $\rho<r<2$ and $J_{r,\lambda}=\sup_{s\ge0}\frac1{4\pi}\int_0^{2\pi}\log D^{r,\lambda}(s,\omega)\dd\omega$, the supremum being over the $s\ge0$ such that $sw_\lambda\in\mathcal D_3$, i.e.\ such that $D^{r,\lambda}(s',\omega)>0$ for all $s'\in[0,s]$ and all $\omega$. (Since $\mathcal D_3$ is convex and contains $0$, this is an interval $[0,\bar s_\lambda)$; values of $s$ beyond the first zero of $D^{r,\lambda}$, where the determinant may become positive again with two negative eigenvalues, are excluded.) Then
\[
\limsup_n\tfrac1n\log\Pp(\hat\rho_n\ge r)\ \le\ -\inf_{\lambda>0}J_{r,\lambda}.
\]
Assume moreover the interiority condition
\begin{equation}\label{eq:Hr}
\text{(H$_r$)}\qquad \text{the supremum defining }J_{r,1}\text{ is attained at some }s^*_r>0\text{ with }s_r^*w_1\in\mathcal D_3
\end{equation}
(equivalently, $\frac{\dd}{\dd s}\Lambda(sw_1)$ vanishes at some interior point of $\{s\ge0:sw_1\in\mathcal D_3\}$; (H$_r$) holds for $\rho=0$ by Proposition~\ref{prop:rho0} and was checked numerically for every entry of Table~\ref{tab:rhorates}). Then
\[
\liminf_n\tfrac1n\log\Pp(\hat\rho_n\ge r)\ \ge\ -J_{r,1}.
\]
Altogether, under (H$_r$),
\begin{equation}\label{eq:rho-bracket}
-J_{r,1}\ \le\ \liminf_n\tfrac1n\log\Pp(\hat\rho_n\ge r)\ \le\ \limsup_n\tfrac1n\log\Pp(\hat\rho_n\ge r)\ \le\ -\inf_{\lambda>0}J_{r,\lambda},
\end{equation}
and the two bounds coincide if and only if $\inf_{\lambda>0}J_{r,\lambda}=J_{r,1}$. This equality holds for $\rho=0$ (Proposition~\ref{prop:rho0}); for $\rho\in(0,1)$ it is the content of Conjecture~\ref{conj:lambda1} below.
\item (Lower tail.) For $0\le r<\rho$, provided the supremum below is attained at an interior point of the domain (which holds in all cases computed numerically), $\lim_n\frac1n\log\Pp(\hat\rho_n\le r)=-\sup\big\{\frac1{4\pi}\int_0^{2\pi}\log D^{r}(s,\omega)\dd\omega:\ s\le0,\ sw_1\in\mathcal D_3\big\}$.
\end{enumerate}
\end{theorem}

\begin{conjecture}[Symmetric multiplier]\label{conj:lambda1}
Let $\sigma_1=\sigma_2$, $0<\rho<1$ and $\rho<r<2$. Then $\inf_{\lambda>0}J_{r,\lambda}=J_{r,1}$, i.e.\ the infimum is attained at the symmetric multiplier $\lambda^*=1$. Consequently, under (H$_r$), $\lim_n\frac1n\log\Pp(\hat\rho_n\ge r)=-I_\rho(r)$ with $I_\rho(r):=J_{r,1}$.
\end{conjecture}

\begin{remark}[Evidence for Conjecture~\ref{conj:lambda1}]\label{rem:lambda1}
(i) Since $\sigma_1=\sigma_2$, the joint cumulant function is invariant under $\theta_2\leftrightarrow\theta_3$, and $w_{1/\lambda}$ is obtained from $w_\lambda$ by this exchange; hence $J_{r,\lambda}=J_{r,1/\lambda}$, and $\lambda\mapsto J_{r,\lambda}$ is even as a function of $\log\lambda$; hence $\lambda=1$ is a critical point whenever this function is differentiable at $1$ (e.g.\ under (H$_r$), by the envelope theorem, the maximizer in $s$ being unique and interior). The conjecture would therefore follow from quasi-convexity of $u\mapsto J_{r,e^u}$. (ii) For $\rho=0$ it is proved in Proposition~\ref{prop:rho0}, where the integrand is monotone in $\frac12(\lambda+\lambda^{-1})$; for $\rho>0$ the term $-2s\rho q$ in~\eqref{eq:Dr} destroys this monotonicity. (iii) Numerically, the minimum over $\lambda$ is attained at $\lambda^*=1$ (to three decimals) for every entry of Table~\ref{tab:rhorates}. The values $J_{r,1}$ reported there are therefore the exact rate for $\rho=0$, and for $\rho>0$ an upper bound on the rate of $\{\hat\rho_n\ge r\}$ (that is, $\Pp(\hat\rho_n\ge r)\ge e^{-n(J_{r,1}+o(1))}$) which is conjecturally exact.
\end{remark}

\begin{proof}[Proof of Theorem~\ref{thm:rholdp}]
\textbf{Step~1: Reduction to quadratic forms.}
Scale invariance allows us to work with $\sigma_1=\sigma_2=1$.
For $r>0$ and $\lambda>0$, the AM--GM inequality gives
$\sqrt{y_1y_2}=\min_{\lambda>0}\frac{1}{2}(\lambda y_1+\lambda^{-1}y_2)$,
so with $Q_{r,\lambda}:=C_n-\frac{r}{2}(\lambda\,\mathrm{RV}_{1,n}+\lambda^{-1}\,\mathrm{RV}_{2,n})$,
\[
  \{\hat\rho_n\ge r\}
  = \bigl\{C_n\ge r\sqrt{\mathrm{RV}_1\,\mathrm{RV}_2}\bigr\}
  = \bigcup_{\lambda>0}\{Q_{r,\lambda}\ge0\},
  \qquad
  \{\hat\rho_n\le r\}=\bigcap_{\lambda>0}\{Q_{r,\lambda}\le0\}.
\]
Each $Q_{r,\lambda}=w_\lambda\cdot(C_n,\mathrm{RV}_1,\mathrm{RV}_2)$ with
$w_\lambda=(1,-\frac{\lambda r}{2},-\frac{r}{2\lambda})$ is a linear combination of three
Gaussian quadratic forms of the same vector $Z$, with the joint symbol determinant
$D^{r,\lambda}(s,\omega)=\Djoint(sw_\lambda;\omega)$.
Note that $w_\lambda\cdot(\rho,1,1)=\rho-\frac{r}{2}(\lambda+\lambda^{-1})\le\rho-r<0$,
so the typical value $(\theta_0,A,B)$ lies in the halfspace $\{w_\lambda\cdot y<0\}$,
confirming that $\{Q_{r,\lambda}\ge0\}$ is a large deviation event.

\textbf{Step~2: Lower bound for the upper tail~(a).}
Since $\sqrt{y_1y_2}\le\frac{1}{2}(y_1+y_2)$ (AM--GM at $\lambda=1$),
\[
  \{Q_{r,1}>0\}\subset\{Q_{r,1}\ge0\}=\Bigl\{C_n\ge\tfrac{r}{2}(\mathrm{RV}_1+\mathrm{RV}_2)\Bigr\}
  \;\subset\;
  \{\hat\rho_n\ge r\}.
\]
Let $s^*=s^*_r$ be the interior maximizer: $J_{r,1}=-\Lambda(s^*w_1)$, and $s\mapsto\Lambda(sw_1)$ is strictly convex (Theorem~\ref{thm:jointLDP}(ii)) with its minimum at $s^*$, so that $w_1\cdot\nabla\Lambda(s^*w_1)=0$. Put $y^*=\nabla\Lambda(s^*w_1)$. Then $w_1\cdot y^*=0$ and $I(y^*)=s^*w_1\cdot y^*-\Lambda(s^*w_1)=J_{r,1}$. For $s>s^*$ close to $s^*$ (so that $sw_1\in\mathcal D_3$), $y_s:=\nabla\Lambda(sw_1)$ satisfies $w_1\cdot y_s=\frac{\dd}{\dd s}\Lambda(sw_1)>0$, so $y_s$ belongs to the open halfspace $\{w_1\cdot y>0\}$; it is an exposed point of $I$ with exposing hyperplane $sw_1\in\mathcal D_3$, and $I(y_s)=sw_1\cdot y_s-\Lambda(sw_1)\to I(y^*)=J_{r,1}$ as $s\downarrow s^*$ by continuity of $\nabla\Lambda$. The exposed-point lower bound of Theorem~\ref{thm:jointLDP}(iii) applied to the open set $\{w_1\cdot y>0\}$ gives $\liminf_n\frac1n\log\Pp(Q_{r,1}>0)\ge-I(y_s)$ for all such $s$, whence
\[
  \liminf_{n\to\infty}\tfrac{1}{n}\log\Pp(\hat\rho_n\ge r)
  \;\ge\;
  \liminf_{n\to\infty}\tfrac{1}{n}\log\Pp(Q_{r,1}>0)
  \;\ge\; -J_{r,1}.
\]
\textbf{Step~3: Upper bound for the upper tail~(a).}
By the joint LDP (Theorem~\ref{thm:jointLDP}(iii)), for the closed set
$F_\eps=\{(x,y_1,y_2):x\ge r\sqrt{y_1y_2},\;\eps\le y_k\le\eps^{-1}\}$:
\[
  \limsup_{n\to\infty}\tfrac{1}{n}\log\Pp\bigl((C_n,\mathrm{RV}_1,\mathrm{RV}_2)\in F_\eps\bigr)
  \;\le\;-\inf_{F_\eps}I.
\]
On $F_\eps$, $x\ge r\sqrt{y_1y_2}$ implies $x\ge\frac{r}{2}(\lambda y_1+\lambda^{-1}y_2)$
for the minimizing $\lambda^*(y)=\sqrt{y_2/y_1}$, so
$\inf_{F_\eps}I\ge\inf_{\lambda>0}J_{r,\lambda}$. Indeed, if $w_\lambda\cdot y\ge0$, then $I(y)\ge\sup_{s\ge0}\{-\Lambda(sw_\lambda)\}=J_{r,\lambda}$; applying this with $\lambda=\lambda^*(y)$ and taking the infimum over $F_\eps$ gives the stated inequality.
The event $\{\mathrm{RV}_k<\eps\text{ or }>\eps^{-1}\}$ has probability $\le e^{-M(\eps)n}$
with $M(\eps)\to\infty$ as $\eps\downarrow0$, so it is exponentially negligible. Indeed, $\mathrm{RV}_{k,n}=\sum_jw_j\xi_j^2$ with independent standard normals and $w_j\le\overline\sigma^2/n$. For the lower tail, using the $n-1$ interior increments, whose weights are at least $\underline\sigma^2/n$, Chernoff's inequality gives
\[
\Pp(\RV_{k,n}\le\eps)\le\exp\left\{nt\eps-\frac{n-1}{2}\log(1+2t\underline\sigma^2)\right\}.
\]
Taking $t=\eps^{-1/2}$ yields a rate tending to infinity as $\eps\downarrow0$. For the upper tail, Lemma~\ref{lem:LM} with $x=nM$ gives $\Pp(\mathrm{RV}_{k,n}\ge\overline\sigma^2(1+2\sqrt M+2M))\le e^{-nM}$. Combining,
\[
  \limsup_{n\to\infty}\tfrac{1}{n}\log\Pp(\hat\rho_n\ge r)
  \;\le\; -\inf_{\lambda>0}J_{r,\lambda}.
\]
Together with Step~2 this proves~\eqref{eq:rho-bracket}. Since trivially $\inf_{\lambda>0}J_{r,\lambda}\le J_{r,1}$, the bracket is nontrivial exactly when $\inf_{\lambda>0}J_{r,\lambda}<J_{r,1}$.

\textbf{Step~4: Lower tail~(b).}
Let $0\le r<\rho$ and $w_1=(1,-\frac r2,-\frac r2)$, so that $\{\hat\rho_n\le r\}=\bigcap_{\lambda>0}\{Q_{r,\lambda}\le0\}\subset\{Q_{r,1}\le0\}=\{w_1\cdot(C_n,\mathrm{RV}_1,\mathrm{RV}_2)\le0\}$, a closed condition. By the joint LDP upper bound (Theorem~\ref{thm:jointLDP}(iii)),
\[
\limsup_n\tfrac1n\log\Pp(\hat\rho_n\le r)\le-\inf\{I(y):w_1\cdot y\le0\}.
\]
Let $s^*$ be the maximizer of $s\mapsto-\Lambda(sw_1)=\frac1{4\pi}\int_0^{2\pi}\log D^r(s,\omega)\dd\omega$ over $s\le0$, which by assumption lies in the interior of $\mathcal D_3$ (i.e.\ $s^*w_1\in\mathcal D_3$). Since $\frac{\dd}{\dd s}\Lambda(sw)|_{s=0}=w_1\cdot(\theta_0,A,B)=\rho-r>0$ for $\sigma_1=\sigma_2=1$, one has $s^*<0$, hence $w_1\cdot\bar y=0$ for $\bar y:=\nabla\Lambda(s^*w_1)$. As $\sigma_1=\sigma_2$, $\Lambda$ is symmetric under $\theta_2\leftrightarrow\theta_3$, and so is $w_1$; hence $\bar y=(\bar x,\bar y_1,\bar y_1)$ and $\bar x=r\bar y_1$. Moreover $\bar y_1>0$: writing $\Lambda$ as in the proof of Theorem~\ref{thm:jointLDP}(ii), $\partial_{\theta_2}\Lambda(\boldsymbol\theta)=\frac1{2\pi}\int_0^1\!\!\int_0^{2\pi}\tr\big(P(t,\omega)\,\Sigma(\omega)^{1/2}E_1\Sigma(\omega)^{1/2}\big)\dd\omega\dd t>0$, since $P\succ0$ and $\Sigma^{1/2}E_1\Sigma^{1/2}\succeq0$ is not zero. Thus $\bar y$ lies on the boundary of the open set $O=\{(x,y_1,y_2):y_1>0,\ y_2>0,\ x<r\sqrt{y_1y_2}\}$, and $(C_n,\mathrm{RV}_1,\mathrm{RV}_2)\in O$ implies $\hat\rho_n<r$. Moreover $I(\bar y)=s^*w_1\cdot\bar y-\Lambda(s^*w_1)=-\Lambda(s^*w_1)$, and by weak duality, for every $y$ with $w_1\cdot y\le0$, $I(y)\ge s^*w_1\cdot y-\Lambda(s^*w_1)\ge-\Lambda(s^*w_1)$ because $s^*\le0$. Hence $\inf\{I(y):w_1\cdot y\le0\}=I(\bar y)=-\Lambda(s^*w_1)$ and the upper bound reads $\limsup\frac1n\log\Pp(\hat\rho_n\le r)\le\Lambda(s^*w_1)$. For the lower bound, $\nabla^2\Lambda(s^*w_1)\succ0$ by Theorem~\ref{thm:jointLDP}(ii), so the inverse function theorem implies that $\nabla\Lambda$ is a local diffeomorphism near $s^*w_1$: its image contains a neighborhood of $\bar y$, hence points $y\in O$ arbitrarily close to $\bar y$, each an exposed point of $I$ with exposing hyperplane in $\mathcal D_3$, and $I$ is continuous near $\bar y$. The exposed-point lower bound of Theorem~\ref{thm:jointLDP}(iii) applied to the open set $O$ gives $\liminf\frac1n\log\Pp(\hat\rho_n<r)\ge-I(y)$ for these $y$, hence $\ge-I(\bar y)$. Therefore
\[
  \lim_{n\to\infty}\tfrac{1}{n}\log\Pp(\hat\rho_n\le r)
  = -\sup_{s\le0}\tfrac{1}{4\pi}\int_0^{2\pi}\log D^r(s,\omega)\,\dd\omega.
\]
\end{proof}

\begin{proposition}[Uncorrelated assets: closed form]\label{prop:rho0}
For $\rho=0$ and $0<r<2$,
\begin{equation}\label{eq:rho0}
\lim_n\frac1n\log\Pp(\hat\rho_n\ge r)=-I_0(r)=\log\Big(1-\frac{r^2}4\Big)
\end{equation}
attained at $s^*=\frac{2r}{4-r^2}$ (an interior point of the domain), and $I_0(r)=2\,I_{\rm sync}(r/2)$ with $I_{\rm sync}(s)=-\frac12\log(1-s^2)$ the synchronous rate.
\end{proposition}

\begin{proof}[Proof of Proposition~\ref{prop:rho0}]
We work with $\rho=0$, $\sigma_1=\sigma_2=1$. By Steps~2 and~3 of the proof of Theorem~\ref{thm:rholdp},
it suffices to show that $\lambda^*=1$ is optimal and to evaluate $J_{r,1}$.

\textbf{Optimality of $\lambda=1$.}
With $\rho=0$, the symbol simplifies to
$D^{r,\lambda}(s,\omega)=(1+s\lambda r)(1+sr/\lambda)-2qs^2$.
Writing $m=\frac{1}{2}(\lambda+\lambda^{-1})\ge1$ (AM--GM),
$D^{r,\lambda}=(1+2smr+s^2r^2)-2qs^2=:p_0(m)-2qs^2$ with $p_0(m)$ strictly increasing
in $m$ for $s>0$.
Since $\log(p_0-2s^2-2s^2\cos\omega)$ is increasing in $p_0$, the integral
$\frac{1}{4\pi}\int_0^{2\pi}\log D^{r,\lambda}(s,\omega)\,\dd\omega$ is increasing in $m$, hence
$J_{r,\lambda}\ge J_{r,1}$ for all $\lambda>0$, with equality only at $\lambda=1$.
Thus $\inf_\lambda J_{r,\lambda}=J_{r,1}$: the two bounds of~\eqref{eq:rho-bracket} coincide and the rate is exact (Conjecture~\ref{conj:lambda1} holds trivially for $\rho=0$).

\textbf{Evaluation of $J_{r,1}$.}
With $\lambda=1$: $D^r(s,\omega)=(1+sr)^2-2qs^2$. Using $q=1+\cos\omega$ and
the standard formula $\frac{1}{2\pi}\int_0^{2\pi}\log(p_0+p_1\cos\omega)\,\dd\omega
=\log\frac{p_0+\sqrt{p_0^2-p_1^2}}{2}$ (valid for $p_0>|p_1|>0$)
with $p_0=(1+sr)^2-2s^2$ and $p_1=-2s^2$:
\begin{align*}
  p_0^2-p_1^2 &= \bigl[(1+sr)^2-2s^2\bigr]^2-(2s^2)^2
           = (1+sr)^2\bigl[(1+sr)^2-4s^2\bigr],
\end{align*}
so $\sqrt{p_0^2-p_1^2}=(1+sr)\sqrt{(1+sr)^2-4s^2}$ (positive for small $s>0$). Thus
\[
  f(s):=\frac{1}{4\pi}\int_0^{2\pi}\log D^r(s,\omega)\,\dd\omega
  =\frac{1}{2}\log\frac{(1+sr)^2-2s^2+(1+sr)\sqrt{(1+sr)^2-4s^2}}{2}.
\]
Write $u:=1+sr$ and $w:=\sqrt{u^2-4s^2}$. Since $\frac{(u+w)^2}{2}=u^2-2s^2+uw$, the expression above equals
\[
  f(s)=\log\frac{u+w}{2},\qquad u=1+sr,\ w=\sqrt{u^2-4s^2}.
\]

\textbf{Stationarity.}
Since $u'=r$ and $w'=(ur-4s)/w$, we get $f'(s)=\dfrac{r+(ur-4s)/w}{u+w}$, so that $f'(s)=0$ if and only if $r(u+w)=4s$. Consider $s^*=\frac{2r}{4-r^2}$ ($0<r<2$). Then $u=\frac{4+r^2}{4-r^2}$ and $u^2-4s^{*2}=\frac{(4+r^2)^2-16r^2}{(4-r^2)^2}=1$, so $w=1$, $u+w=\frac{8}{4-r^2}$ and $r(u+w)=\frac{8r}{4-r^2}=4s^*$: $s^*$ is a stationary point and it lies in the domain ($D^r>0$, i.e.\ $u>2s$). Moreover $f(s)=-\Lambda(sw_1)$ is concave, $\Lambda$ being a cumulant generating function (convex), so $s^*$ is the global maximizer over $s\ge0$.

\textbf{Optimal value.}
$J_{r,1}=f(s^*)=\log\frac{u+w}2=\log\frac{4}{4-r^2}=-\log\bigl(1-\tfrac{r^2}4\bigr)=I_0(r)$.

\textbf{Relation to synchronous rate.}
For the synchronous case (i.i.d.\ pairs), the same minimax formula applied with
$D_{\rm sync}(s,\omega)=(1+sr)^2-s^2$ gives $s^*=r/(1-r^2)$ and
$J_{\rm sync}=-\frac{1}{2}\log(1-r^2)=I_{\rm sync}(r)$ (this rate can be derived from the exact density of the sample correlation, \citealt{Fisher1915}).
Since $I_0(r)=-\log(1-r^2/4)=2\bigl(-\tfrac{1}{2}\log(1-(r/2)^2)\bigr)=2I_{\rm sync}(r/2)$,
the even--odd rate is twice the synchronous rate evaluated at half the argument.
This confirms $V_\rho|_{\rho=0}=2$ (twice the synchronous value $1$). 
\end{proof}

\begin{figure}[htbp]
\centering
\includegraphics[width=\textwidth]{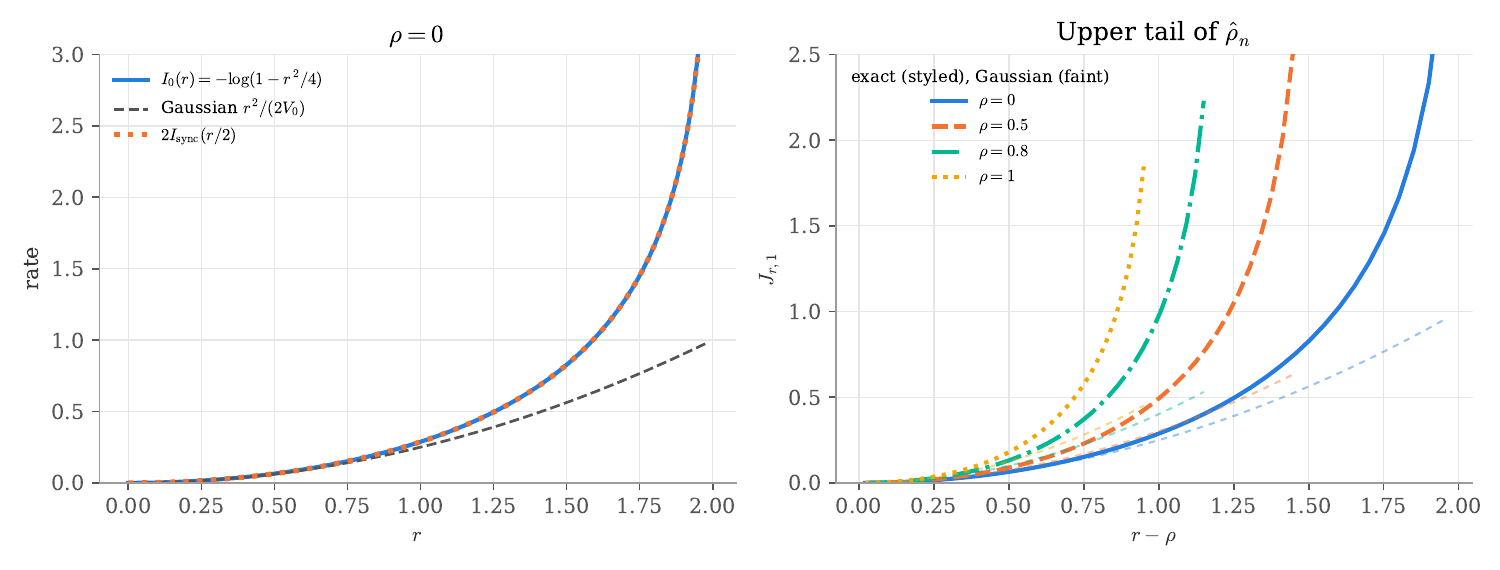}
\caption{Rate functions for the HY correlation estimator $\hat\rho_n$. Left: Closed-form rate $I_0(r)=-\log(1-r^2/4)$ for $\rho=0$ (blue), Gaussian approximation $r^2/(2V_0)$ (dashed), and the relation $I_0(r)=2I_{\rm sync}(r/2)$ (dotted). Right: Upper-tail rates $I_\rho(r)$ for $\rho\in\{0,0.5,0.8,1\}$ plotted against $r-\rho$ (thick curves: $J_{r,1}$, i.e.\ the values of Table~\ref{tab:rhorates}, exact for $\rho=0$ and conjecturally exact for $\rho>0$; faint curves: Gaussian approximation $(r-\rho)^2/(2V_\rho)$; the curve $\rho=1$ is the formal limiting case). Upper tails are lighter than Gaussian (the estimator is bounded by $2$).}
\label{fig:corr_rates}
\end{figure}

\begin{example}[Numerical rate table]\label{ex:rhotable}
Values computed by numerical maximization ($\lambda^*=1.000$ in all upper-tail cases, and in all cases the maximizer $s^*$ lies strictly inside the domain $\{D^r(s,\cdot)>0\}$) are collected in Table~\ref{tab:rhorates} and plotted in Figure~\ref{fig:corr_rates}; the rows with $\rho=1$ are the formal limiting case $\rho\to1$ of the formulas of Theorem~\ref{thm:rholdp} (stated for $\rho<1$).
\begin{table}[htbp]
\centering
\caption{Upper-tail rows: the quantity $I_\rho(r)=J_{r,1}$ (exact rate for $\rho=0$; for $\rho>0$ a bound which is the exact rate under Conjecture~\ref{conj:lambda1}); lower-tail rows: $-\inf_{s\le0}\Lambda(sw_1)$, the exact rate by Theorem~\ref{thm:rholdp}(b); for the HY correlation estimator versus its Gaussian approximation $(r-\rho)^2/(2V_\rho)$ and the optimal multiplier $s^*$.}\label{tab:rhorates}
\begin{tabular}{@{}lccccc@{}}
\toprule
$\rho$ & $r$ & $J_{r,1}$ & Gaussian $\frac{(r-\rho)^2}{2V_\rho}$ & $s^*$ & type\\
\midrule
$0$ & $0.5$ & $0.0645$ & $0.0625$ & $0.267$ & upper\\
$0$ & $1.0$ & $0.2877$ & $0.25$ & $0.667$ & upper\\
$0$ & $1.9$ & $2.328$ & $0.903$ & $9.74$ & upper\\
$0.5$ & $0.75$ & $0.0203$ & $0.0189$ & $0.158$ & upper\\
$0.5$ & $1.5$ & $0.4926$ & $0.3019$ & $1.103$ & upper\\
$0.5$ & $0.25$ & $0.0179$ & $0.0189$ & $-0.149$ & lower\\
$0.8$ & $1.3$ & $0.1316$ & $0.1004$ & $0.500$ & upper\\
$0.8$ & $0.4$ & $0.0565$ & $0.0643$ & $-0.320$ & lower\\
$1$ & $1.5$ & $0.1794$ & $0.1250$ & $0.701$ & upper\\
$1$ & $0$ & $0.3765$ & $0.5$ & $-1.207$ & lower\\
\bottomrule
\end{tabular}
\end{table}
\FloatBarrier

Upper tails are lighter than Gaussian (the estimator is bounded by $2$); lower tails are heavier than Gaussian.
\end{example}

\FloatBarrier

\subsection{Application: Bahadur efficiency of the HY test of independence}\label{sec:bahadur}

The exact rate of Proposition~\ref{prop:rho0} allows a comparison of tests that the CLT alone cannot provide. Consider constant coefficients and the problem of testing $H_0:\rho=0$ against $H_1:\rho>0$ from asynchronous even--odd data, with the test that rejects for large values of $\hat\rho_n$. Since $\hat\rho_n$ is invariant under $X_k\mapsto\alpha_kX_k$ ($\alpha_k>0$), its null distribution does not depend on $(\sigma_1,\sigma_2)$, so the test is exact. We compare it with the test based on the (uncentered) Pearson correlation
\[
r_n=\frac{\sum_{i=1}^nU_iU_i'}{\sqrt{\sum_iU_i^2\sum_iU_i'^2}},
\]
computed from $n$ \emph{synchronous} returns $U_i'=\sqrt n\,\Delta_iX_2$ over the same intervals $I_i$; both tests use $n$ returns of each asset.

\emph{Bahadur slopes.} For a test statistic $T_n$ and a fixed alternative $\rho$, let $L_n=\Pp_0(T_n'\ge t)|_{t=T_n}$ be the $p$-value, where $T_n'$ is an independent copy of $T_n$ under $H_0$. If $-\frac2n\log L_n\to \mathcal B_T(\rho)$ almost surely under $\Pp_\rho$, $\mathcal B_T(\rho)$ is the \emph{exact Bahadur slope} of $T$; it is the exponential rate at which the attained significance level decreases under the alternative, and the ratio $\mathcal B_{T}(\rho)/\mathcal B_{T'}(\rho)$ is the limiting inverse ratio of the sample sizes that the two tests need to reach the same small level with the same power \citep{Bahadur1960,Bahadur1967,Nikitin1995}. \emph{Bahadur's theorem} \citep{Bahadur1967,Nikitin1995}: if $T_n\to m(\rho)$ almost surely under $\Pp_\rho$ and $-\frac1n\log\Pp_0(T_n\ge t)\to f(t)$ for every $t$ in an open interval containing $m(\rho)$, with $f$ continuous there, then $\mathcal B_T(\rho)=2f(m(\rho))$.

\begin{proposition}[Bahadur efficiency]\label{prop:bahadur}
For constant coefficients and $0<\rho<1$,
\[
\mathcal B_{\rm HY}(\rho)=-2\log\Big(1-\frac{\rho^2}4\Big),\qquad \mathcal B_{\rm sync}(\rho)=-\log(1-\rho^2),
\]
so that the Bahadur efficiency of the HY test relative to the synchronous test is
\[
e_B(\rho)=\frac{\mathcal B_{\rm HY}(\rho)}{\mathcal B_{\rm sync}(\rho)}=\frac{2\log(1-\rho^2/4)}{\log(1-\rho^2)} .
\]
The function $e_B$ is strictly decreasing on $(0,1)$, with $e_B(\rho)=\frac12-\frac3{16}\rho^2+O(\rho^4)$ as $\rho\to0$ and $e_B(\rho)\to0$ as $\rho\to1$.
\end{proposition}

\begin{proof}
\emph{HY test.} By scale invariance we may take $\sigma_1=\sigma_2=1$, so that $\theta_0=\rho$ and $A=B=1$. By Proposition~\ref{prop:LM} with $x=kn$ ($k>0$ small) and by Lemma~\ref{lem:LM} applied to $\RV_{1,n},\RV_{2,n}$, for every $\eps>0$ the probabilities $\Pp_\rho(|C_n-\rho|>\eps)$ and $\Pp_\rho(|\RV_{k,n}-1|>\eps)$ are bounded by $2e^{-k_\eps n}$, $k_\eps>0$; they are summable, so by the Borel--Cantelli lemma $C_n\to\rho$ and $\RV_{k,n}\to1$ almost surely, hence $\hat\rho_n\to m(\rho)=\rho$ almost surely. Under $H_0$, Proposition~\ref{prop:rho0} gives $-\frac1n\log\Pp_0(\hat\rho_n\ge t)\to f(t)=-\log(1-t^2/4)$ for every $t\in(0,2)$, and $f$ is continuous on $(0,2)\ni\rho$. Bahadur's theorem gives $\mathcal B_{\rm HY}(\rho)=2f(\rho)$.

\emph{Synchronous test.} The pairs $(U_i,U_i')$ are i.i.d.\ $N\big(0,\begin{psmallmatrix}1&\rho\\\rho&1\end{psmallmatrix}\big)$, so $r_n\to\rho$ almost surely by the strong law of large numbers. Under $H_0$, the triple $\frac1n\sum_i(U_iU_i',U_i^2,U_i'^2)$ satisfies Cram\'er's theorem in $\R^3$, with cumulant generating function $-\frac12\log\big[(1-2\theta_2)(1-2\theta_3)-\theta_1^2\big]$, and the argument of Theorem~\ref{thm:rholdp} and Proposition~\ref{prop:rho0} applies verbatim with the symbol $D_{\rm sync}^{r,\lambda}(s)=(1+s\lambda r)(1+sr/\lambda)-s^2$: it is increasing in $\frac12(\lambda+\lambda^{-1})$ for $s>0$, so $\lambda=1$ is optimal, and $s\mapsto\frac12\log[(1+sr)^2-s^2]$ is maximal at $s^*=r/(1-r^2)$, which is interior because $(1+sr)^2-s^2>0$ for $0\le s<1/(1-r)$ and $s^*<1/(1-r)$. This gives $f_{\rm sync}(t)=-\frac12\log(1-t^2)$ for $t\in(0,1)$, hence $\mathcal B_{\rm sync}(\rho)=-\log(1-\rho^2)$ (the classical value for the correlation coefficient of Gaussian pairs).

\emph{Monotonicity.} Put $u=\rho^2\in(0,1)$ and use $-\log(1-x)=\sum_{k\ge1}x^k/k$: $e_B=2f_1(u)/f_2(u)$ with $f_1(u)=\sum_k\alpha_ku^k$, $f_2(u)=\sum_k\beta_ku^k$, $\alpha_k=4^{-k}/k$, $\beta_k=1/k$. Then
\[
f_1'f_2-f_1f_2'=\sum_{j,k}(j-k)\alpha_j\beta_ku^{j+k-1}=\frac12\sum_{j,k}(j-k)\beta_j\beta_k\Big(\frac{\alpha_j}{\beta_j}-\frac{\alpha_k}{\beta_k}\Big)u^{j+k-1}<0,
\]
because $\alpha_k/\beta_k=4^{-k}$ is strictly decreasing, so each term with $j\ne k$ is negative. Hence $e_B$ is strictly decreasing in $u$. The expansion follows from $f_1(u)=\frac u4+\frac{u^2}{32}+O(u^3)$ and $f_2(u)=u+\frac{u^2}2+O(u^3)$, and $e_B\to0$ as $\rho\to1$ because $\mathcal B_{\rm HY}(1)=2\log\frac43<\infty$ while $\mathcal B_{\rm sync}(\rho)\to\infty$.
\end{proof}

\begin{remark}[Interpretation]\label{rem:bahadur}
(i) As $\rho\to0$, $e_B(\rho)\to\frac12$, which is the Pitman efficiency of the two tests, i.e.\ the ratio of the null asymptotic variances $1/V_\rho|_{\rho=0}=1/2$ (Theorem~\ref{thm:rhoclt}): for local alternatives, the asynchronous test needs twice as many observations. (ii) For distant alternatives the loss is larger. Numerically:
\begin{center}
\begin{tabular}{@{}lcccccc@{}}
\toprule
$\rho$ & $0.1$ & $0.3$ & $0.5$ & $0.7$ & $0.9$ & $0.95$\\
\midrule
$\mathcal B_{\rm HY}(\rho)$ & $0.0050$ & $0.0455$ & $0.1291$ & $0.2614$ & $0.4525$ & $0.5114$\\
$\mathcal B_{\rm sync}(\rho)$ & $0.0101$ & $0.0943$ & $0.2877$ & $0.6733$ & $1.6607$ & $2.3279$\\
$e_B(\rho)$ & $0.498$ & $0.483$ & $0.449$ & $0.388$ & $0.272$ & $0.220$\\
\bottomrule
\end{tabular}
\end{center}
The slope $\mathcal B_{\rm HY}$ stays bounded, by $2\log\frac43\approx0.575$, as $\rho\to1$, whereas $\mathcal B_{\rm sync}$ diverges. This mirrors Remark~\ref{rem:V1}: with a half-step lag, even perfect correlation cannot be detected without error, because $\hat\rho_n$ fluctuates at $\rho=1$ while $r_n\equiv1$. (iii) The comparison is between the HY test and an idealized synchronous test that would need data which are not available in the asynchronous setting; it quantifies the price of asynchronicity. Bahadur slopes for $H_0:\rho=\rho_0\ne0$ would require the null rate for $\rho_0\ne0$, which is available only through the bounds~\eqref{eq:rho-bracket} (exact under Conjecture~\ref{conj:lambda1}).
\end{remark}

\subsection{Monte Carlo illustration}\label{sec:MCcorr}

The simulation design is described in Appendix~\ref{app:MC}.

\begin{figure}[htbp]
\centering
\includegraphics[width=\textwidth]{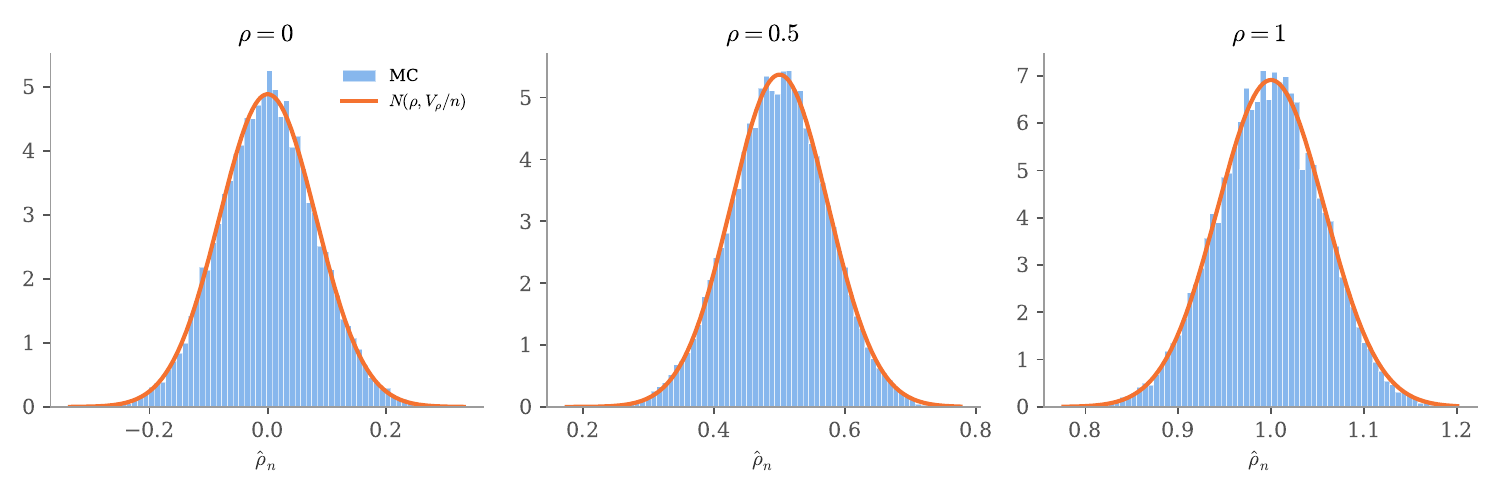}
\caption{Monte Carlo distribution of the HY correlation estimator $\hat\rho_n$ under the even--odd design ($n=300$, $20\,000$ replications). Blue histograms: simulated distribution. Orange curves: asymptotic Gaussian $N(\rho, V_\rho/n)$ with $V_\rho=2-\frac32\rho^2+\frac12\rho^4$. The empirical variances $n\Var(\hat\rho_n)$ are reported in Table~\ref{tab:MC}.}
\label{fig:mc_dist}
\end{figure}

\emph{Variance and distribution.} Simulating $\hat\rho_n$ ($n=300$, $20\,000$ replications) gives $n\Var(\hat\rho_n)=2.008,\ 1.671,\ 0.991$ for $\rho=0,\frac12,1$ against $V_\rho=2,\ 1.656,\ 1$ (Table~\ref{tab:MC}); the empirical distributions are compared with the Gaussian limit $N(\rho,V_\rho/n)$ in Figure~\ref{fig:mc_dist}. Unlike the synchronous correlation, $\hat\rho_n$ can exceed $1$ in absolute value (the bound of Proposition~\ref{prop:bound2} is $2$): over the replications at $\rho=1$ the maximum of $|\hat\rho_n|$ equals $1.20$.

\FloatBarrier

\begin{figure}[htbp]
\centering
\includegraphics[width=\textwidth]{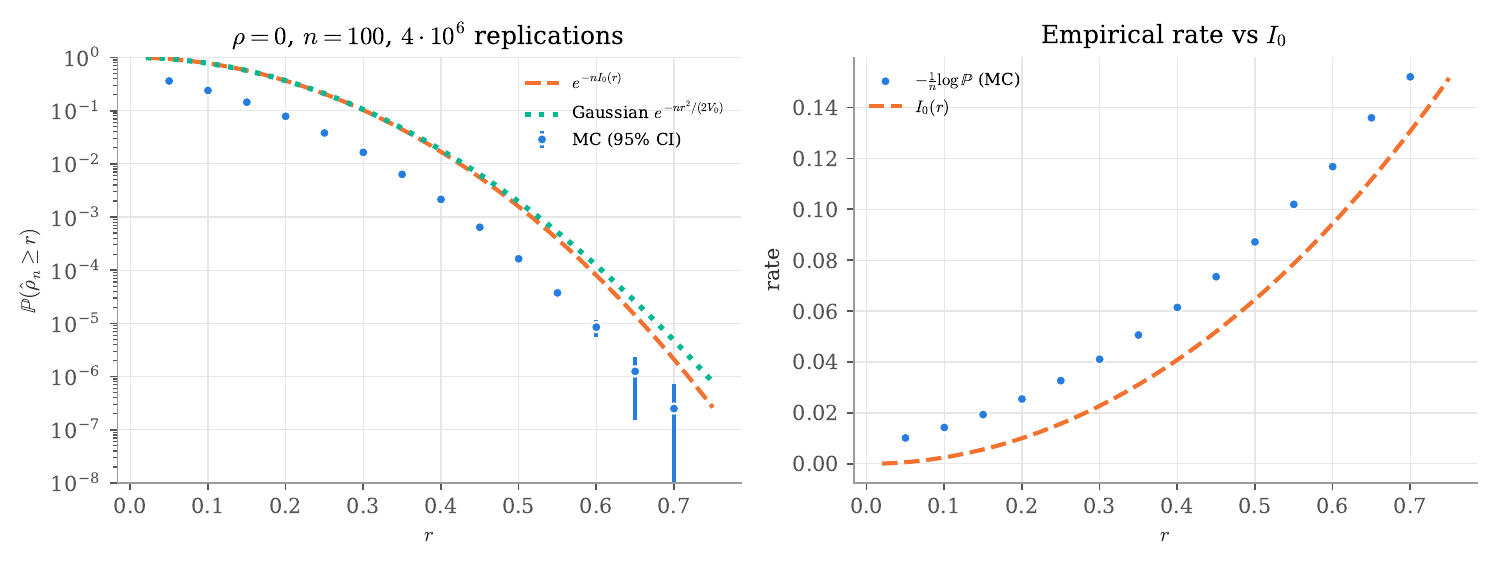}
\caption{Tail probabilities of $\hat\rho_n$ at $\rho=0$, $n=100$, based on $4\cdot10^6$ Monte Carlo replications. Left: $\Pp(\hat\rho_n\ge r)$ on a log scale (blue circles with $95\%$ confidence intervals: MC; orange dashed: $e^{-nI_0(r)}$; green dotted: Gaussian). Right: empirical rate $-\frac1n\log\Pp(\hat\rho_n\ge r)$ versus $I_0(r)=-\log(1-r^2/4)$. The gap at finite $n$ is close to $(\log n)/(2n)$ in $-\frac1n\log\Pp$, consistent with a polynomial prefactor of order $n^{-1/2}$ (not proved here); the points $r\ge0.65$ rest on fewer than $6$ occurrences.}
\label{fig:tail_probs}
\end{figure}

\emph{Tails at $\rho=0$.} Table~\ref{tab:tails} compares the Monte Carlo tail probabilities ($n=100$, $4\cdot10^6$ replications) with the rate $I_0$ of Proposition~\ref{prop:rho0}; see also Figure~\ref{fig:tail_probs}.
\begin{table}[htbp]
\centering
\caption{Tail probabilities of $\hat\rho_n$ at $\rho=0$, $n=100$, $4\cdot10^6$ replications (the entry for $r=0.6$ is based on $34$ occurrences).}\label{tab:tails}
\begin{tabular}{@{}lcccc@{}}
\toprule
$r$ & $0.3$ & $0.4$ & $0.5$ & $0.6$\\
\midrule
MC $\Pp(\hat\rho_n\ge r)$ & $1.645\cdot10^{-2}$ & $2.147\cdot10^{-3}$ & $1.64\cdot10^{-4}$ & $8.5\cdot10^{-6}$\\
$I_0(r)=-\log(1-r^2/4)$ & $0.0228$ & $0.0408$ & $0.0645$ & $0.0943$\\
$-\frac1n\log\Pp$ (MC) & $0.041$ & $0.061$ & $0.087$ & $0.117$\\
\bottomrule
\end{tabular}
\end{table}
\FloatBarrier

The difference between $-\frac1n\log\Pp$ and $I_0$ is close to $(\log n)/(2n)\approx0.023$, consistent with a polynomial prefactor of order $n^{-1/2}$ (not proved here).

\FloatBarrier

%=====================================================================
\section{Process-level moderate deviations}\label{sec:process}
%=====================================================================

Let $T_i=U_i(V_{i-1}+V_i)$, $\bar T_i=\E T_i$, $\theta_n(t):=\E C^n_t$, and for $t\in[0,1]$
\[
C^n_t=\frac1n\sum_{i\le\lfloor nt\rfloor}T_i,\qquad Y_n(t)=\frac{\sqrt n}{\beta_n}\big(C^n_t-\theta_n(t)\big),
\]
with $\beta_n\to\infty$, $\beta_n=o(\sqrt n)$; let $\hat Y_n$ be the piecewise-linear interpolation of $Y_n$ at the nodes $k/n$. Put $v(t)=\sigma_1(t)^2\sigma_2(t)^2(2+\frac32\rho(t)^2)$ and $\Psi(t)=\int_0^tv(u)\,\dd u$.

\begin{theorem}[Process-level MDP]\label{thm:process}
In the Gaussian setting with continuous deterministic coefficients, $(\hat Y_n)$ satisfies an LDP in $(C_0[0,1],\|\cdot\|_\infty)$ with speed $\beta_n^2$ and good rate function
\[
J(\gamma)=\frac12\int_0^1\frac{\dot\gamma(t)^2}{v(t)}\dd t\quad(\gamma\in AC,\ \gamma(0)=0),\qquad J(\gamma)=+\infty\ \text{otherwise.}
\]
Moreover $(Y_n)$ satisfies the same LDP in $D_0[0,1]$ with the uniform topology, with the usual convention of inner and outer probabilities (since $Y_n$ and $\hat Y_n$ are exponentially equivalent, see the end of the proof).
\end{theorem}

\begin{proof}[Proof of Theorem~\ref{thm:process}]
The proof proceeds in six steps (Steps~0--5), following the approach of \citet{Mogulskii1976}
adapted to the GQF structure of the HY estimator.

\medskip
\noindent\textbf{Step~0: Independent-sum decomposition.}
By Lemma~\ref{lem:indep}, $T_i=U_i(V_{i-1}+V_i)$ and $T_{i'}$ are independent when $|i-i'|\ge2$.
Consequently the sub-sums $S_{\rm odd}=\sum_{i\text{ odd}}(T_i-\bar T_i)$ and
$S_{\rm even}=\sum_{i\text{ even}}(T_i-\bar T_i)$ are each \emph{sums of independent centered variables}.
This independence structure underpins both the finite-dimensional LDP (Step~2) and exponential tightness (Step~3).

\medskip
\noindent\textbf{Step~1: Variance of block increments.}
For a partition $0=t_0<\dots<t_d=1$ put $Q_k=\sum_{i\in(nt_{k-1},\,nt_k]}(T_i-\bar T_i)$ (rounding the endpoints to integers changes $Q_k$ by $O(1)$ terms, which are negligible below) and $v_k=\int_{t_{k-1}}^{t_k}v(t)\dd t$. By Lemma~\ref{lem:indep} and Theorem~\ref{thm:var} (Steps~1--3 of its proof, with $\Var(T_i)+2\Cov(T_i,T_{i+1})=v(i/n)+o(1)$),
\begin{equation}\label{eq:varQk-process}
  \Var(Q_k) = n\,v_k + o(n),\qquad \Cov(Q_k,Q_{k'})=O(1)\ (k\ne k'),
\end{equation}
where the covariances between different blocks only involve the two boundary indices.

\medskip
\noindent\textbf{Step~2: Finite-dimensional LDP via Gärtner--Ellis.}
Fix times $0=t_0<\cdots<t_d=1$ and $\lambda\in\R^d$, and let $Q_k$ be as in Step~1 for this partition. Then $\Delta_kY_n:=Y_n(t_k)-Y_n(t_{k-1})=Q_k/(\beta_n\sqrt n)$. Set $\tau=\beta_n/\sqrt{n}\to0$, so that $\beta_n^2\sum_k\lambda_k\Delta_kY_n=\tau\sum_k\lambda_kQ_k$.
Applying Lemma~\ref{lem:quad} to $\sum_k\lambda_kQ_k$ (a centered GQF with operator norm bounded for $\lambda$ in a compact set):
\begin{equation}\label{eq:cgf-fd-process}
  \frac{1}{\beta_n^2}\log\E\!\left[\exp\!\left(\beta_n^2\sum_{k=1}^d\lambda_k\Delta_kY_n\right)\right]
  = \frac{\tau^2}{2\beta_n^2}\Var\!\left(\sum_{k=1}^d\lambda_kQ_k\right) + O\!\left(\frac{\beta_n}{\sqrt n}\right).
\end{equation}
By~\eqref{eq:varQk-process}, $\Var(\sum_k\lambda_kQ_k)=n\sum_k\lambda_k^2v_k+o(n)$, and $\tau^2/(2\beta_n^2)=1/(2n)$, so the right-hand side of~\eqref{eq:cgf-fd-process}
converges to $\frac{1}{2}\sum_{k=1}^d\lambda_k^2v_k$ as $n\to\infty$.
The limiting CGF is finite and steep; by the Gärtner--Ellis theorem, the increments $(\Delta_kY_n)_k$
satisfy an LDP at speed $\beta_n^2$ with rate
$I_d(x_1,\ldots,x_d)=\frac{1}{2}\sum_{k=1}^d x_k^2/v_k$.
This is the discretization of $J(\gamma)=\frac{1}{2}\int_0^1\dot\gamma(t)^2/v(t)\,\dd t$,
and the finite-dimensional projections of $J$ are consistent.

\medskip
\noindent\textbf{Step~3: Exponential tightness.}
Let $m\ge1$ and cut $\{1,\dots,n\}$ into $m$ consecutive blocks of $n/m$ indices (up to rounding). We show $\limsup_{n\to\infty}\frac{1}{\beta_n^2}\log\Pp(\varpi(\hat Y_n,1/m)>\varepsilon)\le-\frac{\varepsilon^2m}{64C_V}$,
where $\varpi(\cdot,\cdot)$ denotes the modulus of continuity and $C_V=\sup_i\Var(T_i)<\infty$.

Fix a block $k$ and a parity $p\in\{0,1\}$; let $\hat S_j=\sum_{i\le j,\,i\equiv p\pmod{2}}(T_i-\bar T_i)$
where $i$ runs through the block. By Lemma~\ref{lem:indep} the summands are independent and centered, with
$\log\E e^{\lambda(T_i-\bar T_i)}\le\frac{\lambda^2}{2}\Var(T_i)(1+C_0|\lambda|)$ (Lemma~\ref{lem:quad}, for $|\lambda|\le1/(4K)$),
so $(e^{\lambda\hat S_j})_j$ is a submartingale.
Doob's maximal inequality gives, with $N=n/(2m)$ summands and $x=\varepsilon \beta_n\sqrt{n}/8$:
\[
  \Pp\!\left(\max_{j}\hat S_j\ge x\right)
  \le \exp\!\left\{-\lambda x+\frac{\lambda^2}{2}NC_V(1+C_0\lambda)\right\}.
\]
Choosing $\lambda=x/(NC_V)=\frac{\varepsilon \beta_nm}{4C_V\sqrt{n}}\to0$, the exponent becomes
$-\frac{x^2}{2NC_V}(1+o(1))=-\frac{\varepsilon^2\beta_n^2m}{64C_V}(1+o(1))$.
Now, since $\hat Y_n$ is piecewise linear, its increments over a window of length $1/m$ are convex combinations of increments of $Y_n$ between nodes at distance at most $1/m+2/n$; for $n\ge2m$ such a pair of nodes meets at most three consecutive blocks. The corresponding increment of $Y_n$ is $(\beta_n\sqrt n)^{-1}$ times a sum of four partial sums, each of the form $\hat S^{\rm even}_j+\hat S^{\rm odd}_j$ (the part of the first block after the left node, written as a difference of two partial sums, the whole middle block, and the beginning of the last block), hence is bounded by $(\beta_n\sqrt n)^{-1}\cdot8\max|\hat S^p_j|$, the maximum being over the blocks and the two parities. Thus $\{\varpi(\hat Y_n,1/m)>\varepsilon\}$ implies that $\max_j|\hat S_j^p|\ge\varepsilon \beta_n\sqrt n/8=x$ for one of the $2m$ pairs (block, parity), and a union bound over these and the two signs gives
\[
  \Pp\bigl(\varpi(\hat Y_n,1/m)>\varepsilon\bigr)
  \le 4m\exp\!\left\{-\frac{\varepsilon^2\beta_n^2m}{64C_V}(1+o(1))\right\},
\]
so $\limsup_{n\to\infty}\frac{1}{\beta_n^2}\log\Pp(\varpi(\hat Y_n,1/m)>\varepsilon)\le-\frac{\varepsilon^2m}{64C_V}\to-\infty$
as $m\to\infty$. By the Arzelà--Ascoli theorem, exponential tightness follows.

\medskip
\noindent\textbf{Step~4: Goodness of the rate function $J$.}

\noindent\emph{Coercivity.} For $\gamma\in AC_0[0,1]$ with $J(\gamma)\le M$ and $v_{\max}:=\max_tv(t)$, Cauchy--Schwarz gives
$|\gamma(t)|\le\sqrt{t}\cdot\sqrt{\int_0^t\dot\gamma(u)^2\dd u}\le\sqrt{tv_{\max}\cdot2J(\gamma)}\le\sqrt{2v_{\max}M}$,
so $\|\gamma\|_\infty\le\sqrt{2v_{\max}M}$. Similarly $|\gamma(t)-\gamma(s)|\le\sqrt{2v_{\max}M|t-s|}$,
so $\{J\le M\}$ is uniformly bounded and equicontinuous in $C_0[0,1]$,
hence relatively compact by Arzelà--Ascoli.

\noindent\emph{Lower semicontinuity.} $J(\gamma)=\sup_{\rm partitions}I_d(\Delta\gamma)$ (this identity is proved in Step~5, independently of the present step)
is a supremum of continuous functions (the finite-dimensional projections are continuous in $\|\cdot\|_\infty$),
hence lower semicontinuous. Thus $J$ is a good rate function.

\medskip
\noindent\textbf{Step~5: Conclusion via Dawson--Gärtner.}
By the exponential equivalence established below, the finite-dimensional LDPs from Step~2 also hold for $\hat Y_n$. For an arbitrary finite set of times $0<s_1<\dots<s_k\le1$, the vector $(\hat Y_n(s_1),\dots,\hat Y_n(s_k))$ is the image of the increment vector of Step~2 for the partition $\{0,s_1,\dots,s_k,1\}$ under a continuous (linear) map, so by the contraction principle it satisfies an LDP at speed $\beta_n^2$ with rate $\inf\{I_d(x):\ \text{partial sums of }x\text{ equal }(y_1,\dots,y_k)\}$; these rates are the projections of $J$ (consistency). The Dawson--Gärtner theorem applied to these finite-dimensional LDPs yields an LDP in the topology of pointwise convergence \citep[Thm.~4.6.1]{DemboZeitouni1998}. Exponential tightness in the uniform topology from Step~3, together with \citet[Cor.~4.2.6]{DemboZeitouni1998}, upgrades it to an LDP on $(C_0[0,1],\|\cdot\|_\infty)$. Therefore $(\hat Y_n)$ satisfies an LDP in $C_0[0,1]$ with speed $\beta_n^2$ and
$J(\gamma)=\sup_{\rm partitions}I_d(\Delta\gamma)=\frac{1}{2}\int_0^1\dot\gamma(t)^2/v(t)\,\dd t$
on absolutely continuous paths and $+\infty$ otherwise. For a partition $\pi=\{t_i\}$, weighted Cauchy--Schwarz gives
\[
 \frac12\sum_i
 \frac{(\gamma(t_i)-\gamma(t_{i-1}))^2}
      {\int_{t_{i-1}}^{t_i}v(t)\,\dd t}
 \le
 \frac12\int_0^1\frac{\dot\gamma(t)^2}{v(t)}\,\dd t .
\]
Conversely, let $\gamma\in AC_0[0,1]$ with $J(\gamma)<\infty$ and put $f=\dot\gamma/v\in L^2(\nu)$, $\nu(\dd t)=v(t)\dd t$. For a partition $\pi$, let $\E_\pi$ be the conditional expectation in $L^2(\nu)$ onto functions that are constant on the cells of $\pi$; then $\E_\pi f=\big(\int_{t_{i-1}}^{t_i}f(u)v(u)\dd u\big)/\big(\int_{t_{i-1}}^{t_i}v(u)\dd u\big)$ on $(t_{i-1},t_i]$, and the left-hand side above equals $\frac12\int_0^1(\E_\pi f)^2\dd\nu$. Along the dyadic partitions, $\E_\pi f\to f$ in $L^2(\nu)$ by the martingale convergence theorem, so the supremum equals $\frac12\int_0^1f^2\dd\nu=J(\gamma)$ (if $J(\gamma)=\infty$, the same argument with $f$ truncated shows that the supremum is infinite). Finally, if $\gamma\in C_0[0,1]$ and $M:=\sup_\pi\frac12\sum_i(\Delta_i\gamma)^2/\nu(t_{i-1},t_i]<\infty$, the linear functional $\ell(g)=\sum_ig_i\Delta_i\gamma$, defined on step functions $g=\sum_ig_i\1_{(t_{i-1},t_i]}$, satisfies $|\ell(g)|\le\sqrt{2M}\,\|g\|_{L^2(\nu)}$ by Cauchy--Schwarz; it extends to $L^2(\nu)$ and the Riesz representation theorem gives $f\in L^2(\nu)$ with $\gamma(t)-\gamma(s)=\int_s^tf(u)v(u)\dd u$. Hence $\gamma$ is absolutely continuous with $\dot\gamma=fv$, and the supremum equals $J(\gamma)$; if $\gamma$ is not of this form the supremum, hence the rate, is $+\infty$.

\noindent\emph{Closeness to interpolation.}
$\sup_t|Y_n-\hat Y_n|\le\frac{\max_i|T_i-\bar T_i|}{\beta_n\sqrt{n}}$.
Since $|T_i-\bar T_i|$ is the absolute value of a centered Gaussian quadratic form,
$\Pp(|T_i-\bar T_i|\ge\eta \beta_n\sqrt{n})\le 2e^{-k_1\eta \beta_n\sqrt{n}}$,
so a union bound gives $\Pp(\sup_t|Y_n-\hat Y_n|\ge\eta)\le 2ne^{-k_1\eta \beta_n\sqrt{n}}\ll e^{-M\beta_n^2}$
for all $M>0$ (since $\beta_n=o(\sqrt n)$ implies $\beta_n\sqrt n\gg \beta_n^2$).
Hence $(Y_n)$ and $(\hat Y_n)$ are exponentially equivalent at speed $\beta_n^2$
(Lemma~\ref{lem:expeq}), so $(Y_n)$ satisfies the same LDP.
\end{proof}

\begin{corollary}[Functionals of the path]\label{cor:functionals}
Let $V=\Psi(1)$ and $x>0$. At speed $\beta_n^2$:
\begin{enumerate}[label=(\alph*),leftmargin=2em]
\item (Terminal value) The infimum of $J$ over $\{\gamma(1)=x\}$ is $x^2/(2V)$, attained at $\gamma^*(t)=x\Psi(t)/V$.
\item (Running maximum) $\Pp(\max_tY_n(t)\ge x)$ has rate $x^2/(2V)$ (same as the terminal value; the cheapest way to reach level $x$ is to reach it at the terminal time $t=1$).
\item (Time average) $\Pp(\int_0^1Y_n(t)\dd t\ge x)$ has rate $x^2/(2\sigma_F^2)$, $\sigma_F^2=\int_0^1(1-s)^2v(s)\dd s$.
\end{enumerate}
\end{corollary}

\begin{proof}[Proof of Corollary~\ref{cor:functionals}]
All three parts follow from the contraction principle (Theorem~4.2.1 of~\citealp{DemboZeitouni1998})
applied to the LDP for $\hat Y_n$ in $(C_0[0,1],\|\cdot\|_\infty)$, under which the three maps below are continuous; since each map is $1$-Lipschitz for $\|\cdot\|_\infty$, the corresponding functionals of $Y_n$ and $\hat Y_n$ are exponentially equivalent (end of the proof of Theorem~\ref{thm:process}), so the rates transfer to $Y_n$ (Lemma~\ref{lem:expeq}). In each case the infima over $\{\phi\ge x\}$ and $\{\phi>x\}$ coincide (the infimum is a continuous function of $x$), so the upper and lower bounds give the stated limits.

\textbf{Part~(a): Terminal value.}
The map $\phi_1:\gamma\mapsto\gamma(1)$ is continuous, so the contraction principle gives
rate $\inf\{J(\gamma):\gamma(1)=x\}$.
To identify the infimum, let $\gamma\in AC_0[0,1]$ with $\gamma(1)=x$.
By Cauchy--Schwarz:
\begin{align*}
  x^2 &= \Bigl(\int_0^1\dot\gamma(t)\,\dd t\Bigr)^2
  = \Bigl(\int_0^1\frac{\dot\gamma(t)}{\sqrt{v(t)}}\cdot\sqrt{v(t)}\,\dd t\Bigr)^2\\
  &\le \Bigl(\int_0^1\frac{\dot\gamma(t)^2}{v(t)}\,\dd t\Bigr)\Bigl(\int_0^1 v(t)\,\dd t\Bigr)
  = 2J(\gamma)\cdot V,
\end{align*}
Equality holds if and only if $\dot\gamma(t)=\alpha v(t)$ for some $\alpha>0$.
The constraint $\gamma(1)=x$ gives $\alpha=x/\int_0^1v(t)\dd t=x/V$, hence
$\gamma^*(t)=\frac{x}{V}\int_0^tv(s)\,\dd s=\frac{x\,\Psi(t)}{V}$
and $\inf J=x^2/(2V)$.

\textbf{Part~(b): Running maximum.}
The map $\phi_2:\gamma\mapsto\sup_{t\in[0,1]}\gamma(t)$ is continuous.
By the contraction principle, the rate is $\inf\{J(\gamma):\sup_t\gamma(t)\ge x\}$.
For any feasible path $\gamma$ with finite cost, let $t^*=\inf\{t:\gamma(t)=x\}$, which exists by continuity, and define $\tilde\gamma$ to equal $\gamma$ on $[0,t^*]$ and $x$ on $[t^*,1]$. Then $\tilde\gamma(1)=x$ and $J(\tilde\gamma)\le J(\gamma)$ (since the
flat part contributes zero to $\int_0^1\dot\gamma(t)^2/v(t)\,\dd t$). By part~(a),
$J(\tilde\gamma)\ge x^2/(2V)$, so $\inf_{\{\sup\gamma\ge x\}}J\ge x^2/(2V)$.
The lower bound is achieved by the path $\gamma^*$ of part~(a), which is nondecreasing
(since $\dot\gamma^*=xv/V>0$) and reaches $x$ at $t=1$.
Hence the infimum equals $x^2/(2V)$.

\textbf{Part~(c): Time average.}
The map $\phi_3:\gamma\mapsto\int_0^1\gamma(t)\,\dd t$ is continuous.
Integrating by parts (since $\gamma(0)=0$):
\[
  \int_0^1\gamma(t)\,\dd t = \int_0^1(1-t)\dot\gamma(t)\,\dd t.
\]
By Cauchy--Schwarz with weights $1/\sqrt{v(t)}$ and $(1-t)\sqrt{v(t)}$:
\[
  \Bigl(\int_0^1(1-t)\dot\gamma(t)\,\dd t\Bigr)^2
  \le \Bigl(\int_0^1\frac{\dot\gamma(t)^2}{v(t)}\,\dd t\Bigr)\Bigl(\int_0^1(1-t)^2v(t)\,\dd t\Bigr)
  = 2J(\gamma)\cdot\sigma_F^2,
\]
with equality iff $\dot\gamma(t)\propto(1-t)v(t)$.
Hence $\inf\{J(\gamma):\int_0^1\gamma(t)\dd t=x\}=x^2/(2\sigma_F^2)$ with
$\sigma_F^2=\int_0^1(1-t)^2v(t)\,\dd t$. \qed
\end{proof}

\begin{example}[Constant volatility]\label{ex:constpath}
For $\sigma_1=\sigma_2=1$, $\rho=0$: $v\equiv2$, $\Psi(t)=2t$, $\gamma^*(t)=xt$ (linear), $\sigma_F^2=\frac23$. The probability that the time-average of $Y_n$ exceeds $x$ has rate $\frac{3x^2}4$, whereas the terminal-value rate is $\frac{x^2}4$.
\end{example}

\begin{figure}[htbp]
\centering
\includegraphics[width=\textwidth]{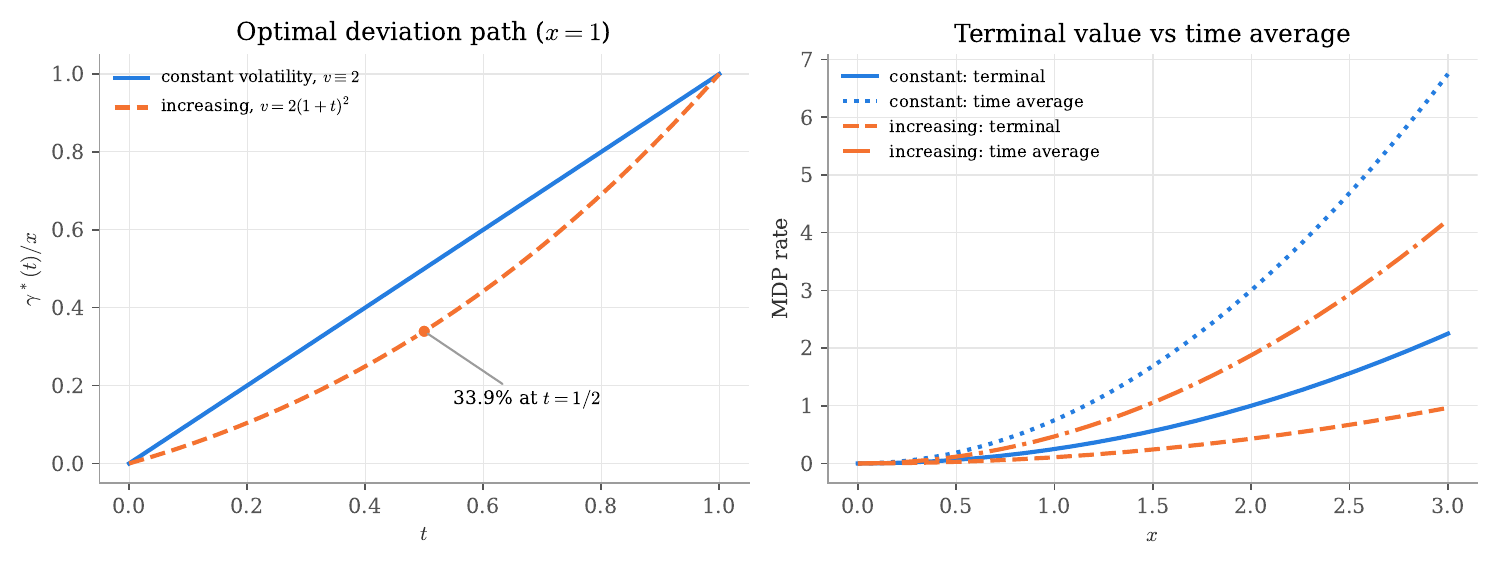}
\caption{Process-level MDP. Left: Optimal deviation path $\gamma^*(t)=x\,\Psi(t)/V$ for $x=1$. For constant volatility ($v\equiv2$, blue) the path is linear; for increasing volatility ($v=2(1+t)^2$, orange dashed) the deviation accumulates late---only $33.9\%$ of the final deviation is reached by $t=0.5$. Right: MDP rate $J(x)$ for the terminal value and time average, in both volatility regimes.}
\label{fig:process_level}
\end{figure}

\begin{example}[Increasing volatility]\label{ex:pathvol}
$\sigma_1^2=\sigma_2^2=1+t$, $\rho=0$: $v=2(1+t)^2$, $\Psi(t)=\frac23((1+t)^3-1)$, $V=\frac{14}3$,
$\gamma^*(t)=x\,\frac{(1+t)^3-1}7$. By $t=\frac12$ only $33.9\%$ of the final deviation has accumulated (against $50\%$ for constant volatility); see Figure~\ref{fig:process_level}. The time-average variance is $\sigma_F^2=\frac{16}{15}\approx1.067$.
\end{example}

%=====================================================================
\section{Robustness, extensions and open problems}\label{sec:beyond}
%=====================================================================

\subsection{Bounded drifts}\label{sec:drift}

\begin{proposition}[Bounded drift is exponentially negligible]\label{prop:drift}
Under Assumption~\ref{ass:basic} and in the even--odd design, let $X_k=M_k+\mathcal A_k$ with $M_k=\int_0^\cdot\sigma_k(s)\,\dd B_{k,s}$ and $\mathcal A_k(t)=\int_0^t\mu_k(s)\dd s$, where $\mu_k$ is progressively measurable with $|\mu_k|\le\bar m$ for some $\bar m>0$ (it may depend on the whole past of $(X_1,X_2)$), and let $C_n^{(0)}$ be the HY estimator computed from $(M_1,M_2)$. There are constants $k_0,C_0>0$ such that for all $n$ and all $\eta\ge C_0/\sqrt n$,
\[
\Pp(|C_n-C_n^{(0)}|>\eta)\le4\exp\{-k_0\,n^2\eta^2\}.
\]
Consequently:
\begin{enumerate}[label=(\alph*)]
\item \emph{(LDP)} $C_n$ and $C_n^{(0)}$ are exponentially equivalent at speed $n$, and $C_n$ satisfies the large deviation upper bound and the lower bound of Theorem~\ref{thm:LDP}(iii), with the same rate function $I$ (the full LDP if $\Lambda$ is steep).
\item \emph{(MDP)} For every $\beta_n\to\infty$ with $\beta_n=o(\sqrt n)$, $\frac{\sqrt n}{\beta_n}(C_n-\theta_0)$ satisfies the LDP of Theorem~\ref{thm:MDP}, with speed $\beta_n^2$ and rate function $x^2/(2V)$.
\end{enumerate}
\end{proposition}

\begin{proof}
Write $C_n=C_n^{(0)}+R_n^{(1)}+R_n^{(2)}+R_n^{(3)}$, where, summing over the overlapping pairs $(i,j)$,
\[
R_n^{(1)}=\sum_{i,j}\Delta_i\mathcal A_1\,\Delta_jM_2,\qquad
R_n^{(2)}=\sum_{i,j}\Delta_iM_1\,\Delta_j\mathcal A_2,\qquad
R_n^{(3)}=\sum_{i,j}\Delta_i\mathcal A_1\,\Delta_j\mathcal A_2 .
\]
Deterministically $|\Delta_i\mathcal A_1|,|\Delta_j\mathcal A_2|\le\bar m/n$. Put $\widetilde W_i=\Delta_{i-1}M_2+\Delta_iM_2$ (so that $\widetilde W_i=W_i/\sqrt n$ in the notation of Proposition~\ref{prop:HY}, with the same convention at the boundary), so that $R_n^{(1)}=\sum_i\Delta_i\mathcal A_1\widetilde W_i$ and, by Cauchy--Schwarz and $\sum_i\widetilde W_i^2\le2\sum_i((\Delta_{i-1}M_2)^2+(\Delta_iM_2)^2)\le4\RV^M_{2}$ with $\RV^M_k$ the realized variance of $M_k$,
\[
|R_n^{(1)}|\le\frac{\bar m}{n}\sqrt n\Bigl(\sum_i\widetilde W_i^2\Bigr)^{1/2}\le2\bar m\sqrt{\RV^M_2/n},\qquad\text{and likewise}\quad|R_n^{(2)}|\le2\bar m\sqrt{\RV^M_1/n}.
\]
There are $2n$ overlapping pairs, so $|R_n^{(3)}|\le2\bar m^2/n$. Let $C_0\ge\max\{8\bar m^2,\frac{32}3\bar m\overline\sigma\}$ and $\eta\ge C_0/\sqrt n$, so that $|R_n^{(3)}|\le\eta/4$. Then $\{|C_n-C_n^{(0)}|>\eta\}\subset\{\RV^M_k>\ell\text{ for some }k\}$ with $\ell=9\eta^2n/(256\bar m^2)$. (These bounds hold pathwise, whatever the adapted drift.)

\emph{Tail of $\RV^M_k$.} $\RV^M_k=\sum_jw_j\xi_j^2$ with independent standard normals (the increments of $M_k$ over the disjoint intervals of the grid are independent), $w_j\le\overline\sigma^2/n$ and $\sum_jw_j\le\overline\sigma^2$. For $s=n/(4\overline\sigma^2)$ one has $2sw_j\le\frac12$, and $-\frac12\log(1-y)\le y$ on $[0,\frac12]$, so $\log\E e^{s\RV^M_k}\le2s\sum_jw_j\le2s\overline\sigma^2$. Chernoff's inequality gives $\Pp(\RV^M_k>\ell)\le\exp\{-s(\ell-2\overline\sigma^2)\}\le\exp\{-n\ell/(8\overline\sigma^2)\}$ as soon as $\ell\ge4\overline\sigma^2$, which holds because $\ell\ge9C_0^2/(256\bar m^2)\ge4\overline\sigma^2$. Hence $\Pp(|C_n-C_n^{(0)}|>\eta)\le2\exp\{-9n^2\eta^2/(2048\,\bar m^2\overline\sigma^2)\}$.

\emph{Equivalence.} Fix $\eps>0$ and take $\eta=\eps$: for $n\ge(C_0/\eps)^2$ the bound $4e^{-k_0n^2\eps^2}$ is smaller than $e^{-Mn}$ for every $M>0$ and $n$ large, so $\limsup_n\frac1n\log\Pp(|C_n-C_n^{(0)}|>\eps)=-\infty$. The conclusion (a) follows from Lemma~\ref{lem:expeq} (its second part: exponential equivalence transfers the upper and lower bounds, and the full LDP when $\Lambda$ is steep, with the same rate function).

\emph{Moderate deviations (b).} Let $\eps>0$, $M>0$, and $\eta=\eps \beta_n/\sqrt n$. Since $\beta_n\to\infty$, $\eta\ge C_0/\sqrt n$ as soon as $\beta_n\ge C_0/\eps$, so
\[
\Pp\Bigl(\tfrac{\sqrt n}{\beta_n}|C_n-C_n^{(0)}|>\eps\Bigr)\le4\exp\{-k_0n^2\eta^2\}=4\exp\{-k_0\eps^2\,n\,\beta_n^2\}\le e^{-M\beta_n^2}
\]
for $n$ large, because $k_0\eps^2n-M\to\infty$ and $\beta_n\to\infty$. Hence $\frac{\sqrt n}{\beta_n}(C_n-\theta_0)$ and $\frac{\sqrt n}{\beta_n}(C_n^{(0)}-\theta_0)$ are exponentially equivalent at speed $\beta_n^2$ (Lemma~\ref{lem:expeq}), and the latter satisfies the LDP of Theorem~\ref{thm:MDP}. \qed
\end{proof}

%=====================================================================
\subsection{Lipschitz drifts}\label{sec:drift_lip}
%=====================================================================

\begin{remark}[Lipschitz drifts are not covered]\label{rem:lip}
For drifts of the form $\mu_k(t,X_k(t))$ with $\mu_k$ Lipschitz in $x$ and of linear growth, $|\mu_k(t,x)|\le\bar m(1+|x|)$, the argument of Proposition~\ref{prop:drift} does not apply, and we make no claim: in particular no large deviation principle at speed $n$ is claimed for such drifts. Exponential equivalence at speed $n$ would require $\Pp(|C_n-C_n^{(0)}|>\eps)\le e^{-Mn}$ for every $M$, whereas the event $\{\sup_t|X_k(t)|\ge k_1\sqrt n\}$, whose probability can be of order $e^{-k_2n}$, may contribute a term of order~$1$ to $C_n$ when the drift is linear, $\mu_k(x)=\lambda x$; the speed-$n$ rate function may therefore be modified.
\end{remark}

%=====================================================================
\subsection{Stochastic volatility}\label{sec:stochvol}

\begin{remark}[Heuristic]
If $\sigma_k$ are random but independent of $(B_1,B_2)$ with paths in a compact set of continuous functions, then conditionally on $\sigma$ the estimator is the Gaussian quadratic form studied here, and Laplace's principle suggests
$\displaystyle \lim_n\frac1n\log\Pp(C_n\ge x)=-\inf_{\sigma\in\operatorname{supp}(\sigma)}\inf_{y\ge x}I_\sigma(y).$
Making this rigorous requires continuity of the conditional tail cost and a uniform LDP over the compact set, which we do not check here.
\end{remark}

\subsection{Open problems}
\begin{enumerate}[label=(P\arabic*),leftmargin=2.5em]
\item A proof of Conjecture~\ref{conj:lambda1} (optimality of the symmetric multiplier $\lambda^*=1$ for $\rho\ne0$), for instance through quasi-convexity of $u\mapsto J_{r,e^u}$ (Remark~\ref{rem:lambda1}), together with a closed form for $I_\rho$ when $\rho\neq0$, and the corresponding Bahadur slopes for testing $\rho=\rho_0\ne0$.
\item Steepness of the joint cumulant function $\Lambda$ on $\partial\mathcal D_3$ (for constant as well as time-dependent coefficients), and the lower bound in non-steep cases.
\item A full proof of the LDP for locally periodic grids (Remark~\ref{rem:nonperiodic}(b)), and a speed-$n$ LDP under Lipschitz drifts (Remark~\ref{rem:lip}).
\item A speed-$n$ process-level LDP (Mogulskii-type) for the HY cumulative covariation under the even--odd design.
\item Deviation principles for noise-robust asynchronous covariance estimators \citep{ZhangMyklandAitSahalia2005,BNHLS2011,AitFanXiu2010,BibingerHautschMalecReiss2014}, in particular pre-averaged HY estimators.
\item Long-memory fractional Gaussian noise with $H>1/2$, whose spectral density is singular at the origin: $f_H(\omega)\sim C_H|\omega|^{1-2H}$ as $\omega\to0$ \citep{Sinai1976}.
\end{enumerate}

\FloatBarrier
%=====================================================================
\section{Conclusion}\label{sec:conclusion}
%=====================================================================

We have developed a deviation theory for the Hayashi--Yoshida estimator and the associated correlation estimator in the even--odd design, organized as follows.

\emph{(I) The covariation estimator.} For the even--odd design, the estimator is exactly a banded Gaussian quadratic form; its mean, variance, CLT, MDP, and LDP follow from cumulant calculus and the Szeg\H{o}--Widom theory of block Toeplitz matrices. The symbol determinant $D_t(\theta,\omega)=(1-\theta \sigma_1\sigma_2\rho q)^2-2\sigma_1^2\sigma_2^2\theta^2q$ yields the domain $(\theta_-,\theta_+)$, closed-form cumulant generating functions, and a steepness criterion that can fail in natural time-dependent examples. These results rely on the bounded gaps of the design; under Poisson sampling, a single long gap changes the picture completely, see the companion paper \citet{DY_B}.

\emph{(II) Joint deviations.} For $(C_n,\RV_1,\RV_2)$, the joint symbol determinant~\eqref{eq:jointD} gives the joint cumulant function, the covariance matrix $\Sigma_\infty$, and the joint large deviation upper bound and lower bound at exposed points (the full LDP under steepness of the joint cumulant function, which is left open).

\emph{(III) The HY correlation estimator.} The CLT and the MDP for $\hat\rho_n$ follow from the joint results by the delta method. The tails are bracketed by a minimax formula: the upper bound $\inf_{\lambda>0}J_{r,\lambda}$ always, the lower bound $J_{r,1}$ under an interiority condition, and the two coincide if the symmetric multiplier $\lambda=1$ is optimal (Conjecture~\ref{conj:lambda1}, proved for $\rho=0$ and supported numerically otherwise). For the lower tail, interiority suffices. For uncorrelated assets the tail rate is exactly $I_0(r)=-\log(1-r^2/4)$, twice the synchronous rate evaluated at $r/2$; consequently the Bahadur efficiency of the HY test of $\rho=0$ relative to the synchronous test equals $2\log(1-\rho^2/4)/\log(1-\rho^2)$, which decreases from the Pitman value $\frac12$ at $\rho\to0$ to $0$ as $\rho\to1$.

\emph{(IV) Process-level MDP.} The MDP for $t\mapsto C^n_t$ follows from an odd/even independence decomposition and Doob's maximal inequality, with rate function $\frac12\int_0^1\dot\gamma(t)^2/v(t)\,\dd t$.

\emph{Robustness.} Bounded adapted drifts are exponentially negligible at speed $n$ (Proposition~\ref{prop:drift}), so that the speed-$n$ deviation bounds (and the full LDP under steepness) and the MDP of $C_n$ in the even--odd design hold with the same rate functions; the joint, correlation and process-level results are not treated with drift. Lipschitz drifts are not covered, and no LDP is claimed for them (Remark~\ref{rem:lip}).

%=====================================================================
\appendix
\section{Proofs of auxiliary lemmas}\label{app:proofs}
%=====================================================================

\begin{proof}[Proof of Lemma~\ref{lem:quad}]
\emph{Laplace transform.} Write $Z=R\gv$ with $\gv\sim N(0,I)$, so that $Q:=Z^{\mathsf T}HZ=\gv^{\mathsf T}G\gv$ with $G=R^{\mathsf T}HR$ symmetric. Diagonalizing $G=O\,\mathrm{diag}(\mu_k)O^{\mathsf T}$ with $O$ orthogonal gives $Q\overset d=\sum_k\mu_k\xi_k^2$ with $\xi_k$ i.i.d.\ $N(0,1)$. For $\xi\sim N(0,1)$, $\E e^{s\xi^2}=(1-2s)^{-1/2}$ if $2s<1$ and $+\infty$ otherwise (complete the square: $e^{s x^2-x^2/2}=e^{-x^2(1-2s)/2}$). By independence, $\E e^{\theta Q}=\prod_k(1-2\theta\mu_k)^{-1/2}=\det(I-2\theta G)^{-1/2}$ if $2\theta\mu_k<1$ for all $k$, and $+\infty$ otherwise. Since $\det(I-XY)=\det(I-YX)$ (Sylvester), $\det(I-2\theta R^{\mathsf T}HR)=\det(I-2\theta HRR^{\mathsf T})=\det(I-2\theta H\Sigma)=\det(I-2\theta\Sigma H)$.

\emph{Cumulant bound.} Let $f(u)=-\frac12\log(1-2u)=\sum_{m\ge1}(2u)^m/(2m)=u+u^2+\sum_{m\ge3}(2u)^m/(2m)$. For $|2u|\le\frac12$, $\bigl|\sum_{m\ge3}(2u)^m/(2m)\bigr|\le\frac{(2|u|)^3}6\sum_{j\ge0}2^{-j}=\frac83|u|^3$. If $|\theta|\le1/(4K_0)$ then $|2\theta\mu_k|\le\frac12$ for all $k$, and since $\Var Q=2\sum_k\mu_k^2$,
\[
\begin{split}\Bigl|\log\E e^{\theta(Q-\E Q)}-\tfrac{\theta^2}2\Var Q\Bigr|&=\Bigl|\sum_k\bigl[f(\theta\mu_k)-\theta\mu_k-\theta^2\mu_k^2\bigr]\Bigr|\\&\le\tfrac83|\theta|^3\sum_k|\mu_k|^3\le\tfrac83K_0|\theta|^3\sum_k\mu_k^2=\tfrac43K_0|\theta|^3\Var Q.\end{split}\qquad\qed
\]
\end{proof}

\begin{proof}[Proof of Lemma~\ref{lem:cum}]
For $|2\theta|\|G\|<1$, with $Q\overset d=\sum_k\mu_k\xi_k^2$,
\[
\log\E e^{\theta Q}=-\tfrac12\sum_k\log(1-2\theta\mu_k)=\sum_{m\ge1}\frac{(2\theta)^m}{2m}\sum_k\mu_k^m=\sum_{m\ge1}\frac{(2\theta)^m}{2m}\tr(G^m),
\]
the interchange of sums being justified by absolute convergence ($|2\theta\mu_k|\le2|\theta|\|G\|<1$ and the number of terms $k$ is finite). By cyclicity of the trace, $\tr(G^m)=\tr((R^{\mathsf T}HR)^m)=\tr((HRR^{\mathsf T})^m)=\tr((H\Sigma)^m)=\tr((\Sigma H)^m)$. Reading off the coefficient of $\theta^m/m!$, the $m$-th cumulant is $\kappa_m=2^{m-1}(m-1)!\,\tr((\Sigma H)^m)$; in particular $\E Q=\tr(\Sigma H)$ and $\Var Q=\kappa_2=2\tr((\Sigma H)^2)=2\sum_k\mu_k^2$. \qed
\end{proof}

\begin{proof}[Proof of Lemma~\ref{lem:decouple}]
Let $\mathbf M_0=\mathrm{diag}(M_1,\dots,M_m)$ be the block-diagonal part of $M$ and $E=M-\mathbf M_0$. \emph{Upper bound.} $M>0$, so Fischer's inequality gives $\det M\le\prod_k\det M_k$. \emph{Lower bound.} Since $\eps I\le M\le KI$, the diagonal blocks satisfy $\eps I\le M_k\le KI$, hence $\eps I\le\mathbf M_0\le KI$. Put $F=\mathbf M_0^{-1/2}E\mathbf M_0^{-1/2}$, so that $\mathbf M_0^{-1/2}M\mathbf M_0^{-1/2}=I+F$ and $\det M=\det\mathbf M_0\cdot\det(I+F)$. The matrix $E$ consists of the $m-1$ off-diagonal coupling pairs $\begin{pmatrix}0&C_k\\C_k^*&0\end{pmatrix}$, each of rank $\le2r$, so $\operatorname{rank}F\le\operatorname{rank}E\le2(m-1)r=:r'$. Therefore $I+F$ has eigenvalue $1$ with multiplicity at least $N-r'$. The remaining eigenvalues are those of the positive matrix $\mathbf M_0^{-1/2}M\mathbf M_0^{-1/2}$, and for every unit vector $v$, $v^*\mathbf M_0^{-1/2}M\mathbf M_0^{-1/2}v\ge\eps|\mathbf M_0^{-1/2}v|^2\ge\eps/K$. Hence $\det(I+F)\ge(\eps/K)^{r'}$, i.e.\ $\log\det M\ge\sum_k\log\det M_k-2(m-1)r\log(K/\eps)$. \qed
\end{proof}

%=====================================================================
\section{Monte Carlo design and results}\label{app:MC}
%=====================================================================

\emph{Algorithm.} Constant coefficients $\sigma_1=\sigma_2=1$. For each replication: build the two (deterministic) grids of the even--odd design; form the pieces; draw independent standard normals $z_1,z_2$ per piece and set $\dd X_1=\sqrt{|h|}z_1$, $\dd X_2=\sqrt{|h|}(\rho z_1+\sqrt{1-\rho^2}z_2)$; aggregate; compute $C_n$, $\RV_{1,n},\RV_{2,n}$ and $\hat\rho_n$. Python/NumPy with fixed seeds; the code is available from the authors on request. The variance experiments of Table~\ref{tab:MC} and Figure~\ref{fig:mc_dist} use $n=300$ and $20\,000$ replications for each $\rho$ and report $n\widehat{\Var}$ (the maximum of $|\hat\rho_n|$ quoted in Section~\ref{sec:MCcorr} is taken over the replications at $\rho=1$). The tail probabilities of Table~\ref{tab:tails} and Figure~\ref{fig:tail_probs} use $n=100$, $\rho=0$ and $4\times10^6$ replications. Random seeds and the scripts producing all tables and figures are available from the authors.

\begin{table}[htbp]
\centering
\caption{Monte Carlo check of asymptotic variances: $n=300$, $20\,000$ replications.}\label{tab:MC}
\begin{tabular}{@{}lccc@{}}
\toprule
& $\rho=0$ & $\rho=0.5$ & $\rho=1$\\
\midrule
$C_n$, $n\Var$, MC & $2.006$ & $2.379$ & $3.517$\\
$C_n$, theory $V$ & $2$ & $2.375$ & $3.5$\\
$\hat\rho_n$, $n\Var$, MC & $2.008$ & $1.671$ & $0.991$\\
$\hat\rho_n$, theory $V_\rho$ & $2$ & $1.656$ & $1$\\
\bottomrule
\end{tabular}
\end{table}

\section*{Acknowledgements}
Sen Yang spent a research stay at the Laboratoire de Math\'ematiques Blaise Pascal (LMBP) from October 2024 to July 2025, during which part of the work presented in this paper was carried out. He wishes to express his sincere gratitude to the LMBP for its warm welcome, its hospitality and the excellent working conditions provided to him. He also thanks the laboratory for enabling him to attend the Saint-Flour Probability Summer School, a particularly enriching scientific experience.

%=====================================================================

\end{document}